\documentclass[11pt,a4paper]{article}
\pdfoutput=1

\usepackage[utf8]{inputenc}
\usepackage[T1]{fontenc}
\usepackage[english]{babel}
\usepackage{microtype}
\usepackage{amsmath}
\usepackage{amsfonts}
\usepackage{amssymb}
\usepackage{amsthm}
\usepackage{amscd}
\usepackage{latexsym}
\usepackage{thmtools}
	\makeatletter
	\renewcommand\thmt@autorefsetup{%
	  \ifthmt@isnumbered
	  \fi
	}
	\makeatother
\usepackage{mathtools} 
\usepackage{lmodern}
\usepackage{stmaryrd}
\usepackage{MnSymbol}
\usepackage{extarrows} 

\usepackage{hyperref}
\hypersetup{
    colorlinks=true,
    linkcolor=blue,
    urlcolor=RoyalBlue,
    citecolor=ForestGreen
    }
    
\usepackage[noabbrev,capitalize,nameinlink]{cleveref}
\crefname{prop}{Proposition}{Propositions}
\crefname{fact}{Fact}{Facts}
\crefdefaultlabelformat{#2\textup{#1}#3}
\crefname{thm}{Theorem}{Theorems}
\crefname{lem}{Lemma}{Lemmas}
\crefname{ex}{Example}{Examples}
\crefname{rem}{Remark}{Remarks}
\crefname{defn}{Definition}{Definitions}
\crefname{cor}{Corollary}{Corollaries}
\crefname{equation}{}{}

\usepackage[titles]{tocloft} 
\usepackage[shortlabels]{enumitem} 
\setlist[enumerate,1]{label={\upshape\alph*)}}
\setlist[enumerate,2]{label={\upshape\roman*)}}

\usepackage{xfrac}
\usepackage{graphicx}
\usepackage[dvipsnames]{xcolor} 
\usepackage{slashed}
\usepackage[autostyle=true]{csquotes}
\usepackage[all,cmtip]{xy}
\usepackage{tikz-cd}
\usepackage{cancel} 
\usepackage{xparse}

\usepackage[a4paper,
            top=2.5cm,
            bottom=2.5cm,
            left=3.0cm,
            right=3.0cm]{geometry}

\usepackage[citestyle=alphabetic,
            bibstyle=alphabetic,
            backend=bibtex,
            url=true,
            doi=false,
            isbn=false,
            giveninits=true]{biblatex}

\bibliography{Bibliography_coarse_lim1_pairing}
\AtEveryBibitem{%
  \ifentrytype{article}{
    \clearfield{url}%
    \clearfield{urldate}%
  }{}
  \ifentrytype{book}{
    \clearfield{url}%
    \clearfield{urldate}%
  }{}
  \ifentrytype{incollection}{
    \clearfield{url}%
    \clearfield{urldate}%
  }{}
} 

\declaretheorem[name=Theorem,numberwithin=section]{thm}
\declaretheorem[name=Lemma,numberlike=thm]{lem}
\declaretheorem[name=Corollary,numberlike=thm]{cor}
\declaretheorem[name=Proposition,numberlike=thm]{prop}

\declaretheorem[name=Definition,numberlike=thm,style=definition,qed=\(\lozenge\)]{defn}
\declaretheorem[name=Example,numberlike=thm,style=definition,qed=\(\lozenge\)]{ex}

\declaretheorem[name=Remark,numberlike=thm,style=definition,qed=\(\lozenge\)]{rem}

\newcommand{\N}{\mathbb{N}}

\newcommand{\Z}{\mathbb{Z}}

\newcommand{\Q}{\mathbb{Q}}

\newcommand{\R}{\mathbb{R}}

\newcommand{\C}{\mathbb{C}}
\newcommand{\IC}{\mathbb{C}}

\newcommand{\cP}{\mathcal{P}}

\newcommand{\cA}{\mathcal{A}}

\newcommand{\cK}{\mathcal{K}}
\newcommand{\cB}{\mathcal{B}}
\newcommand{\cQ}{\mathcal{Q}}
\newcommand{\cM}{\mathcal{M}}
\newcommand{\cH}{\mathcal{H}}

\newcommand{\supp}{\mathrm{supp}}
\newcommand{\lf}{\mathrm{lf}}

\newcommand{\dist}{\mathrm{dist}}

\DeclareMathOperator{\im}{im}
\newcommand{\id}{\mathrm{id}}

\DeclareMathOperator{\diam}{diam}
\DeclareMathOperator{\Var}{\operatorname{Var}}

\DeclareMathOperator{\asdim}{asdim}

\DeclareMathOperator{\Ad}{Ad}

\newcommand{\pt}{\mathrm{pt}}

\newcommand{\KX}{\mathrm{KX}}
\newcommand{\SX}{\mathrm{SX}}

\NewDocumentCommand{\blank}{}{{-}}

\numberwithin{equation}{section} 

\author{Alexander Engel\thanks{Institut f{\"u}r Mathematik und Informatik, Universit{\"a}t Greifswald, Walther-Rathenau-Str.\,47, 17489~Greifs\-wald, Germany, 
\href{mailto:alexander.engel@uni-greifswald.de}{alexander.engel@uni-greifswald.de}}
}

\title{\vspace*{-2ex}$\lim^1$-Pairings between coarse co-assembly and assembly}

\begin{document}

\maketitle

\begin{abstract}
We construct $\varprojlim^1$-pairings between coarse $K$-homology and the $\varprojlim^1$-subgroup of coarse $K$-theory, taking values in $\prod_{m \in \N} \Q / \bigoplus_{m \in \N} \Q$, and prove that they extend to the $K$-theory of the Roe algebra whenever the pairing class lies in the image of the coarse co-assembly map by Emerson--Meyer. Using these pairings together with a dual ghost homomorphism on the reduced stable Higson corona, we dualize the recent bounded-geometry counterexample to the coarse Novikov conjecture to obtain a uniformly discrete metric space of bounded geometry for which the coarse co-assembly map fails to be rationally surjective. Finally, we analyze Higson's surjectivity counterexample in this framework and establish structural obstructions to dualizing it via $\varprojlim^1$-pairings.
\end{abstract}

\setcounter{tocdepth}{2}
\tableofcontents




\section{Introduction}
\label{sec:introduction}

Large-scale index theory connects the coarse geometry of non-compact metric spaces to the $K$-theory of operator algebras via higher index invariants. The subject originated in Roe's index theorem for open manifolds \cite{Roe1988,Roe1988II} and was placed on a systematic foundation in \cite{Roe1993} (see also \cite{Roe1996,Roe2003,WillettYu2020}). To any proper metric space $X$, Roe associated the $C^*$-algebra $C^*(X)$ of locally compact, finite-propagation operators---now called the \emph{Roe algebra}---whose $K$-theory serves as the receptacle for higher indices of elliptic operators. Combined with Higson's operator-algebraic formulation of analytic $K$-homology via Paschke duality \cite{Paschke1981,Higson1995,HigsonRoe2000}, this led Higson and Roe \cite{HigsonRoe1995} to formulate the \emph{coarse Baum--Connes conjecture}, which asserts that for a proper metric space $X$ of bounded geometry, the coarse assembly map
\begin{equation*}
    \mu_X \colon \KX_*(X) \longrightarrow K_*(C^*(X))
\end{equation*}
from coarse $K$-homology to the $K$-theory of the Roe algebra is an isomorphism.

The coarse Baum--Connes conjecture---and in particular its rational injectivity part, the \emph{coarse Novikov conjecture}---has deep geometric and topological consequences, including the Novikov conjecture on higher signatures and the non-existence of metrics of positive scalar curvature on uniformly contractible manifolds \cite{Roe1996,Yu1998,WillettYu2020}. Moreover, when $X$ is the underlying metric space of a finitely generated discrete group $G$, Yu \cite{Yu1995BC} proved that the coarse Baum--Connes conjecture for $G$ is equivalent to the classical Baum--Connes conjecture \cite{BaumConnesHigson1994} for $G$ with coefficients in $\ell^\infty(G,\mathcal{K})$. In two papers, Yu established the coarse Baum--Connes conjecture first for all proper metric spaces of finite asymptotic dimension \cite{Yu1998}, and subsequently for all bounded-geometry spaces admitting a coarse embedding into a Hilbert space \cite{Yu2000} (see also \cite{SkandalisTuYu2002} for a groupoid approach).

On the other hand, the coarse Baum--Connes conjecture does not hold in full generality for bounded-geometry spaces. The first counterexamples to surjectivity of $\mu_X$ were constructed by Higson \cite{Higson1999} (and published in expanded form by Higson, Lafforgue, and Skandalis \cite{HigsonLafforgueSkandalis2002}) on box spaces $X_\Gamma$ of residually finite Kazhdan Property~(T) groups~$\Gamma$. The obstruction is given by the Kazhdan projection, which is well known not to lie in the image of the maximal Baum--Connes assembly map for Property~(T) groups, and is detected on $K_0(C^*(X_\Gamma))$ by two asymptotic trace functionals $\tau_0, \tau_1 \colon K_0(C^*(X_\Gamma)) \to \prod_{m \in \N} \R / \bigoplus_{m \in \N} \R$. This mechanism was later developed into a comprehensive theory for (weak) expander graphs of large girth and Gromov monster groups by Willett and Yu \cite{WillettYu2012,WillettYu2012II} (see also \cite{OyonoOyonoYu2009}). More recently, Kitsios, Schick, and Vigolo \cite{KitsiosSchickVigolo2025} constructed a new class of surjectivity counterexamples using unified warped cones, remarkably exhibiting an obstruction in odd rather than even degree.

In contrast to surjectivity, the rational injectivity of $\mu_X$ for bounded-geometry spaces remained open for decades (non-bounded-geometry counterexamples having been known since \cite{Yu1998} and \cite{DranishnikovFerryWeinberger2003}\footnote{Though note that in \cite{DranishnikovFerryWeinberger2003} it is the coarsification map $K^\lf_* \to \KX_*$ that is not (rationally) injective, whereas the coarse assembly map itself is.}). Very recently, a counterexample to the rational coarse Novikov conjecture for a bounded-geometry box space of finite connected graphs was constructed by OpenAI \cite{OpenAI2026}. Two companion preprints by OpenAI also claim to disprove rational injectivity of the maximal coarse assembly map \cite{OpenAI2026Maximal} and of the coefficient-free reduced Baum--Connes assembly map for torsion-free discrete groups \cite{OpenAI2026BC}. The author has not yet read these two companion manuscripts and therefore cannot comment on their validity; however, reading \cite{OpenAI2026} directly motivated the present work, namely to dualize its construction to the \emph{coarse co-assembly map}.

Introduced by Emerson and Meyer \cite{EmersonMeyerDualizing,EmersonMeyerDescent,EmersonMeyerCoassembly}, the coarse co-assembly map
\begin{equation*}
    \mu_X^* \colon K_{*+1}(\mathfrak{c}^{\mathrm{red}}(X)) \longrightarrow \KX^*(X)
\end{equation*}
maps the $K$-theory of the (reduced) stable Higson corona $\mathfrak{c}^{\mathrm{red}}(X)$ to the coarse $K$-theory $\KX^*(X)$ of $X$. It is dual to $\mu_X$ via a canonical integer-valued pairing between $K_*(C^*(X))$ and $K_{*+1}(\mathfrak{c}^{\mathrm{red}}(X))$, so surjectivity of $\mu_X^*$ implies rational injectivity of $\mu_X$ on uniformly contractible spaces of bounded geometry \cite[Corollary~6.2]{EmersonMeyerDualizing}. Beyond coarse assembly itself, the stable Higson corona and compactification yield slant products and numerical secondary invariants on the entire Higson--Roe analytic surgery exact sequence and its analytic structure group, as developed by Engel, Wulff, and Zeidler \cite{EngelWulffZeidler2021} and Wulff and Zeidler \cite{WulffZeidler2025}.

The primary goal of this paper is to dualize the counterexample of \cite{OpenAI2026} and establish the first bounded-geometry counterexample to rational surjectivity of the coarse co-assembly map.

\begin{thm}[\protect\cref{thm:coassembly_not_surjective}]
\label{thm:main_coassembly_counterexample}
Let $X$ be the uniformly discrete metric space of bounded geometry constructed in \cite{OpenAI2026}. There is an infinite-order class $\lambda \in \KX^0(X)$ such that for every non-zero integer $k \in \Z \setminus \{0\}$, the multiple $k \lambda$ does not lie in the image of the coarse co-assembly map $\mu_X^* \colon K_1(\mathfrak{c}^{\mathrm{red}}(X)) \to \KX^0(X)$, i.e., $\mu_X^*$ fails to be surjective both integrally and rationally.
\end{thm}

A fundamental obstacle to dualizing \cite{OpenAI2026} is that the classical Emerson--Meyer pairing vanishes identically on box spaces \cite[Proposition~6.3]{EmersonMeyerDualizing}, and more generally by \cref{lem:classical_kx_pairing_vanishes_on_lim1} the canonical pairing $\KX_*(X) \times \KX^*(X) \to \Z$ vanishes on the $\varprojlim^1$-subgroup $\varprojlim_{n \in \N}^1 K^{*+1}(P_n(Z)) \subseteq \KX^*(X)$ arising in Phillips's Milnor exact sequence \cite{Phillips1989}. The main new technical ingredient of this paper is the construction of a $\varprojlim^1$-pairing taking values in $\prod_{m \in \N} \Q / \bigoplus_{m \in \N} \Q$ that detects precisely this $\varprojlim^1$-part of coarse $K$-theory, together with an extension criterion across the coarse assembly map.

\begin{thm}[\cref{thm:general_lim1_coarse_pairing} and \cref{thm:extension_of_lim1_pairing_to_roe}]
\label{thm:main_lim1_pairing}
Let $X$ be a proper metric space of bounded geometry with a net $Z \subseteq X$.
\begin{enumerate}
    \item Every element $[a] \in \varprojlim_{n \in \N}^1 K^{*+1}(P_n(Z)) \subseteq \KX^*(X)$ induces (after fixing auxiliary rational subspace decompositions) a group homomorphism
    \begin{equation*}
        \langle \blank, [a] \rangle_{\lim^1} \colon \KX_{*+1}(X) \longrightarrow \frac{\prod_{m \in \N} \Q}{\bigoplus_{m \in \N} \Q}.
    \end{equation*}
    \item If $[a]$ has a preimage for the coarse co-assembly map $\mu_X^* \colon K_{*+1}(\mathfrak{c}^{\mathrm{red}}(X)) \to \KX^*(X)$, then $\langle \blank, [a] \rangle_{\lim^1}$ vanishes on $\ker(\mu_X)$ and gives a group homomorphism
    \begin{equation*}
        \varphi_{[a]} \colon K_{*+1}(C^*(X)) \longrightarrow \frac{\prod_{m \in \N} \Q}{\bigoplus_{m \in \N} \Q}
    \end{equation*}
    satisfying $\varphi_{[a]}(\mu_X(x)) = \langle x, [a] \rangle_{\lim^1}$ for all $x \in \KX_{*+1}(X)$.\footnote{The construction of $\varphi_{[a]}$ is abstract and it is unclear what it does outside of $\im(\mu_X)$, see \cref{rem:non_constructive_hom_extension}.}
\end{enumerate}
\end{thm}

In addition to proving \cref{thm:main_coassembly_counterexample}, we show that the fiber-averaging mechanism of \cite[Section~5]{OpenAI2026} dually induces a ``ghost'' $\ast$-homomorphism $\Psi^* \colon \mathfrak{c}^{\mathrm{red}}(X) \to \mathfrak{c}^{\mathrm{red}}(D)$ on the stable Higson coronas with no underlying coarse map $D \to X$ (notation as in loc.\,cit.).

Finally, we also investigate whether Higson's surjectivity counterexample \cite{Higson1999} on $X_\Gamma$ can be dualized via our $\varprojlim^1$-pairings to produce a counterexample to rational injectivity of $\mu_{X_\Gamma}^*$. The common restriction $\tau_{0,1} \coloneqq \tau_0 \circ \mu_{X_\Gamma} = \tau_1 \circ \mu_{X_\Gamma}$ of Higson's two functionals to $\KX_0(X_\Gamma)$ is indeed recovered by a $\varprojlim^1$-pairing with a single class $\lambda_0 \in \KX^1(X_\Gamma)$ pulled back from a well-spaced ray $R$. While \cref{thm:main_lim1_pairing} yields only an abstract extension to $K_0(C^*(X_\Gamma))$ whose behavior outside $\im(\mu_{X_\Gamma})$ is undetermined, an explicit computation of the coarse Emerson--Meyer and Higson--Roe exact sequences on $R$ yields both a canonical corona lift $\theta_0 \in K_0(\mathfrak{c}^{\mathrm{red}}(X_\Gamma))$ of $\lambda_0$ and an explicit extension of the $\varprojlim^1$-pairing to $K_0(C^*(X_\Gamma))$---and in fact to the quasi-local Roe algebra $K_0(C^*_{\mathrm{ql}}(X_\Gamma))$---that coincides everywhere with $\tau_0$. By contrast, $\tau_1$ does not factor through $R$, and we prove a general structural obstruction on box spaces showing that the difference $\tau_0 - \tau_1$ cannot arise from a $\varprojlim^1$-pairing on the coarse structure group and that $\ker(\mu_{X_\Gamma}^*)$ lies entirely outside of the $\varprojlim^1$-part of $K_0(\overline{\mathfrak{c}}^{\mathrm{red}}(\cP_{X_\Gamma}))$. This leads to two open questions discussed in the \cref{subsec:open_problems_higson}, concerning rational injectivity of $\mu_{X_\Gamma}^*$ and the persistence of Higson's counterexample in $K_0(C^*_{\mathrm{ql}}(X_\Gamma))$.

The paper is organized as follows. In \cref{sec:preliminaries}, we review the stable Higson corona, the coarse Higson--Roe and Emerson--Meyer exact sequences, their three mutually compatible duality pairings, and the relation to (strongly) quasi-local Roe algebras (including an explicit counterexample showing that bounded geometry is needed for the stable pairing). \cref{sec:lim1_coarse_pairing} develops the general algebraic $\varprojlim^1$-representation, constructs the $\varprojlim^1$-pairings for $\KX_*$ and $\SX_*$, and proves \cref{thm:main_lim1_pairing}. In the \cref{sec:counterexample_coassembly}, we construct the dual ghost homomorphism on $\mathfrak{c}^{\mathrm{red}}$ and prove the \cref{thm:main_coassembly_counterexample}. Finally, in \cref{sec:higson_counterexample_analysis} we analyze Higson's counterexample in terms of $\varprojlim^1$-pairings and formulate the resulting open problems.

\paragraph{Disclosure of AI use.}
All the mathematical questions, main ideas, and proof strategies in this article originated from the author. He used Google's Gemini to produce the \LaTeX{} exposition, check intermediate steps, and explore edge cases and counterexamples (including the non-bounded-geometry commutator example in \cref{rem:bounded_geometry_necessary} and the obstructions in \cref{subsec:obstructions_box_spaces}). All mathematical statements, proofs, and text were verified and revised by the author.

\section{The stable Higson corona and the coarse pairings}
\label{sec:preliminaries}

In this section, we will collect the necessary background from coarse geometry and higher index theory. We recall the definitions of the reduced stable Higson compactification and corona, the coarse Higson--Roe exact sequence and its dual---the coarse Emerson--Meyer exact sequence---as well as the three canonical duality pairings between them, following Emerson--Meyer \cite{EmersonMeyerDualizing,EmersonMeyerDescent,EmersonMeyerCoassembly}, Engel--Wulff--Zeidler \cite{EngelWulffZeidler2021}, and Wulff--Zeidler \cite{WulffZeidler2025}. We conclude in \cref{subsec:quasilocal_overview} with an overview of quasi-local and strongly quasi-local Roe algebras, explaining how the Roe algebra pairing behaves under these generalizations and why bounded geometry is indispensable in the stable setting. For more comprehensive expositions of coarse geometry and analytic $K$-homology, we refer the reader to \cite{Roe1996,Roe2003,HigsonRoe2000,WillettYu2020}.

\subsection{Proper metric spaces and the stable Higson corona}
\label{subsec:stable_higson_corona}

Let $(X, d)$ be a non-empty metric space. For a point $x \in X$ and a radius $R \ge 0$, we denote by $B_R(x) \coloneqq \{y \in X \colon d(x,y) \le R\}$ the closed $R$-ball around $x$, and for a subset $A \subseteq X$ we write $U_R(A) \coloneqq \{x \in X \colon \dist(x, A) \le R\}$ for its closed $R$-neighborhood.

\begin{defn}
\label{defn:proper_bounded_geometry}
Let $(X, d)$ be a metric space.
\begin{enumerate}
    \item The space $(X, d)$ is \emph{proper} if every closed and bounded subset of $X$ is compact.
    \item A subset $Z \subseteq X$ is a \emph{net} if there exist $r, s > 0$ such that $d(z, z') \ge r$ for all distinct $z, z' \in Z$ and $\bigcup_{z \in Z} B_s(z) = X$. Every proper metric space admits a countable net $Z \subseteq X$, and the inclusion $Z \hookrightarrow X$ is a coarse equivalence (cf.\ \cite[Lemma~2.4]{EmersonMeyerDualizing}).
    \item A discrete metric space $(Z, d)$ has \emph{bounded geometry} if $N_Z(R) \coloneqq \sup_{z \in Z} \lvert B_R(z) \rvert < \infty$ for every $R \ge 0$. A proper metric space $(X, d)$ has \emph{bounded geometry} if it admits a net $Z \subseteq X$ of bounded geometry.\qedhere
\end{enumerate}
\end{defn}

\begin{defn}[\protect{\cite[Definition~3.1]{EmersonMeyerDualizing}}]
\label{defn:vanishing_variation}
Let $(X, d_X)$ be a proper metric space and $(Y, d_Y)$ be a metric space. For a Borel map $f \colon X \to Y$ and $R \ge 0$, the \emph{$R$-variation} of $f$ is defined by
\begin{equation*}
    (\Var_R f)(x) \coloneqq \sup \{ d_Y(f(x), f(y)) \colon y \in B_R(x) \}.
\end{equation*}
We will say that $f$ has \emph{vanishing variation} if $\Var_R f$ vanishes at infinity for every $R \ge 0$, meaning that for every $\varepsilon > 0$ and $R \ge 0$ there exists a bounded subset $K \subseteq X$ such that $(\Var_R f)(x) < \varepsilon$ for all $x \in X \setminus K$.
\end{defn}

Scalar-valued bounded continuous functions of vanishing variation define the classical (unstable) Higson compactification $\eta X$ and its corona $\partial_\eta X \coloneqq \eta X \setminus X$, which originated in Higson's work on relative $K$-homology and extension theory \cite{Higson1990,Higson1995} and were systematically developed in the context of coarse geometry by Roe \cite[Section~5]{Roe1993} (see also \cite{Roe1996,Roe2003}). To obtain a corona $C^*$-algebra with better $K$-theoretic properties---in particular, one whose $K$-theory vanishes on flasque spaces such as $[0, \infty)$ and is closely tied to the Dirac--dual-Dirac method---Emerson and Meyer \cite{EmersonMeyerDualizing,EmersonMeyerDescent} replaced scalar-valued functions by operator-valued ones.

Fix a separable, infinite-dimensional Hilbert space $V$, and denote by $\cK \coloneqq \cK(V)$ the $C^*$-algebra of compact operators on $V$ and by $\cB(V) \cong \cM(\cK)$ the $C^*$-algebra of bounded linear operators on $V$. Throughout this paper, we work exclusively with the reduced versions of the stable Higson compactification and corona introduced in \cite[Definition~5.4]{EmersonMeyerDualizing}, which automatically absorb the contribution of constant functions in $K$-theory (see \cite[Proposition~5.5]{EmersonMeyerDualizing}) and behave uniformly even on bounded spaces.

\begin{defn}[\protect{\cite[Definition~5.4]{EmersonMeyerDualizing}}]
\label{defn:stable_higson_corona}
Let $(X, d)$ be any proper metric space. The \emph{(reduced) stable Higson compactification} $\overline{\mathfrak{c}}^{\mathrm{red}}(X)$ is the $C^*$-algebra of all bounded, continuous functions $f \colon X \to \cB(V)$ of vanishing variation such that
\begin{equation*}
    f(x) - f(y) \in \cK(V) \quad \forall x, y \in X.
\end{equation*}
Since $C_0(X, \cK)$ is a closed two-sided ideal in $\overline{\mathfrak{c}}^{\mathrm{red}}(X)$, the \emph{(reduced) stable Higson corona} of $X$ is defined as the quotient $C^*$-algebra
\begin{equation*}
    \mathfrak{c}^{\mathrm{red}}(X) \coloneqq \overline{\mathfrak{c}}^{\mathrm{red}}(X) / C_0(X, \cK).\qedhere
\end{equation*}
\end{defn}

A major advantage of the stable Higson corona over Roe algebras is its strict functoriality already on the level of $C^*$-algebras:

\begin{prop}[\protect{\cite[Section~3]{EmersonMeyerDualizing}}]
\label{prop:functoriality_corona}
The assignment $X \mapsto \overline{\mathfrak{c}}^{\mathrm{red}}(X)$ is contravariantly functorial under continuous coarse maps, while $X \mapsto \mathfrak{c}^{\mathrm{red}}(X)$ is contravariantly functorial under arbitrary coarse maps, with close coarse maps inducing the exact same $\ast$-homomorphism. In particular, for any net $Z \subseteq X$, the inclusion $Z \hookrightarrow X$ induces a canonical $\ast$-isomorphism $\mathfrak{c}^{\mathrm{red}}(X) \stackrel{\cong}{\longrightarrow} \mathfrak{c}^{\mathrm{red}}(Z)$.
\end{prop}

\subsection{Rips complexes, \texorpdfstring{$\sigma$}{sigma}-spaces, and the coarse exact sequences}
\label{subsec:coarse_coassembly}

Let $(X, d)$ be a proper metric space of bounded geometry and fix a net $Z \subseteq X$. For each scale $n \in \N$, the \emph{Rips complex} $P_n(Z)$ is the simplicial complex of finitely supported probability measures $\mu$ on $Z$ with $\diam(\supp(\mu)) \le n$. Because $Z$ has bounded geometry, each $P_n(Z)$ is a locally finite, uniformly finite-dimensional simplicial complex. We equip the increasing sequence $P_0(Z) \subseteq P_1(Z) \subseteq \cdots$ with proper metrics of continuously bounded geometry (\cref{defn:cont_bounded_geom}) such that all the inclusions $i_{n,m} \colon P_n(Z) \hookrightarrow P_m(Z)$ ($n \le m$) are continuous coarse equivalences, turning $\cP_Z \coloneqq \bigcup_{n \in \N} P_n(Z)$ into a $\sigma$-metric space in the sense of \cite[Section~2]{EmersonMeyerDualizing} and \cite[Definition~6.1]{WulffZeidler2025} (see also \cite{Wulff2016,Wulff2022}); and such that the metric on $P_0(Z) = Z$ coincides with the one induced from the inclusion $Z \hookrightarrow X$.

Passing to function algebras over the directed system $(P_n(Z))_{n \in \N}$ yields projective systems of $C^*$-algebras with surjective restriction maps, whose projective limits in the category of $\sigma$-$C^*$-algebras \cite{Phillips1989} are denoted by
\begin{equation*}
    C_0(\cP_Z, \cK) \coloneqq \varprojlim_{n \in \N} C_0(P_n(Z), \cK) \quad \text{and} \quad \overline{\mathfrak{c}}^{\mathrm{red}}(\cP_Z) \coloneqq \varprojlim_{n \in \N} \overline{\mathfrak{c}}^{\mathrm{red}}(P_n(Z)).
\end{equation*}

\begin{lem}[\protect{\cite[Lemma~3.12]{EmersonMeyerDualizing}}]
\label{lem:sigma_cstar_exact_seq}
The coarse equivalences $Z = P_0(Z) \hookrightarrow P_n(Z)$ and $Z \hookrightarrow X$ induce a canonical $\ast$-isomorphism $\varprojlim_{n \in \N} \mathfrak{c}^{\mathrm{red}}(P_n(Z)) \cong \mathfrak{c}^{\mathrm{red}}(X)$, and there exists a short exact sequence of $\sigma$-$C^*$-algebras
\begin{equation}
\label{eq:coassembly_ses}
    0 \longrightarrow C_0(\cP_Z, \cK) \stackrel{\iota}{\longrightarrow} \overline{\mathfrak{c}}^{\mathrm{red}}(\cP_Z) \stackrel{\pi}{\longrightarrow} \mathfrak{c}^{\mathrm{red}}(X) \longrightarrow 0.
\end{equation}
\end{lem}

Applying Phillips's representable $K$-theory for $\sigma$-$C^*$-algebras \cite{Phillips1989} to \eqref{eq:coassembly_ses} yields the \emph{coarse Emerson--Meyer exact sequence} ($* \in \Z/2\Z$):
\begin{equation}
\label{eq:dual_higson_roe_seq}
    \cdots \longrightarrow K_{*+1}(\mathfrak{c}^{\mathrm{red}}(X)) \stackrel{\mu_X^*}{\longrightarrow} \KX^*(X) \stackrel{\iota_*}{\longrightarrow} K_*(\overline{\mathfrak{c}}^{\mathrm{red}}(\cP_Z)) \stackrel{\pi_*}{\longrightarrow} K_*(\mathfrak{c}^{\mathrm{red}}(X)) \longrightarrow \cdots
\end{equation}

\begin{defn}[\protect{\cite[Definitions~4.3 and 4.6]{EmersonMeyerDualizing}}]
\label{defn:coarse_k_theory_and_coassembly}
In the coarse Emerson--Meyer exact sequence \eqref{eq:dual_higson_roe_seq}, the group $\KX^*(X) \coloneqq K_*(C_0(\cP_Z, \cK))$ is the \emph{coarse $K$-theory} of $X$, and the connecting homomorphism $\mu_X^* \colon K_{*+1}(\mathfrak{c}^{\mathrm{red}}(X)) \to \KX^*(X)$ is the \emph{coarse co-assembly map}. Up to canonical isomorphism, both are independent of the choice of the net $Z \subseteq X$.
\end{defn}

\begin{rem}[\protect{\cite[Remark~4.5]{EmersonMeyerDualizing}, \cite[Section~6]{WulffZeidler2025}}]
\label{rem:milnor_lim1_kx}
Identifying $K_*(C_0(P_n(Z), \cK))$ with the compactly supported $K$-theory $K^*(P_n(Z))$, the groups $\KX^*(X)$ and $K_*(\overline{\mathfrak{c}}^{\mathrm{red}}(\cP_Z))$ fit into natural Milnor $\varprojlim^1$-short exact sequences:
\begin{align}
    0 \longrightarrow \varprojlim_{n \in \N}\nolimits^1 K^{*+1}(P_n(Z)) \longrightarrow &\KX^*(X) \stackrel{q}{\longrightarrow} \varprojlim_{n \in \N} K^*(P_n(Z)) \longrightarrow 0, \label{eq:milnor_seq_coarse_k} \\
    0 \longrightarrow \varprojlim_{n \in \N}\nolimits^1 K_{*+1}(\overline{\mathfrak{c}}^{\mathrm{red}}(P_n(Z))) \longrightarrow &K_*(\overline{\mathfrak{c}}^{\mathrm{red}}(\cP_Z)) \longrightarrow \varprojlim_{n \in \N} K_*(\overline{\mathfrak{c}}^{\mathrm{red}}(P_n(Z))) \longrightarrow 0, \label{eq:milnor_seq_higson_comp}
\end{align}
cf.~\cite[Theorem~3.2]{Phillips1989}.
\end{rem}

The coarse Emerson--Meyer sequence \eqref{eq:dual_higson_roe_seq} is dual to the coarse Higson--Roe analytic surgery exact sequence, whose construction we now recall. For any proper metric space $Y$ equipped with a fixed ample $Y$-module $(\cH_Y, \rho_Y)$ (i.e., a non-degenerate $\ast$-representation $\rho_Y \colon C_0(Y) \to \cB(\cH_Y)$ such that $\rho_Y(f) \in \cK(\cH_Y)$ implies $f = 0$), the \emph{Roe algebra} $C^*(Y)$ is the norm closure in $\cB(\cH_Y)$ of the $\ast$-algebra $\C[Y]$ of locally compact, finite propagation operators \cite{Roe1993,HigsonRoe2000,WillettYu2020}. Following Yu \cite{Yu1997}, the \emph{localization algebra} $C_L^*(Y)$ is the $C^*$-subalgebra of $C_b([1, \infty), C^*(Y))$ generated by bounded, uniformly continuous paths $L \colon [1, \infty) \to C^*(Y)$ of finite propagation such that $\operatorname{prop}(L(t)) \to 0$ as $t \to \infty$, and $C_{L,0}^*(Y) \coloneqq \{L \in C_L^*(Y) \colon L(1) = 0\}$. The $K$-theory $K_*(C_L^*(Y))$ is canonically isomorphic to the locally finite $K$-homology $K_*(Y)$ \cite{QiaoRoe2010}, while
\[
S_*(Y) \coloneqq K_*(C_{L,0}^*(Y))
\]
is the \emph{analytic structure group} of $Y$. Evaluation at $t = 1$ yields the short exact sequence 
\[
0 \to C_{L,0}^*(Y) \to C_L^*(Y) \stackrel{\mathrm{ev}_1}{\longrightarrow} C^*(Y) \to 0.
\]

Applying this construction to the Rips complexes $P_n(Z)$ and passing to inductive limits as in \cite[Definition~6.6]{WulffZeidler2025}, we define the \emph{coarse $K$-homology} and the \emph{coarse analytic structure group} of $X$ by
\begin{equation*}
    \KX_*(X) \coloneqq \varinjlim_{n \in \N} K_*(P_n(Z)) \quad \text{and} \quad \SX_*(X) \coloneqq \varinjlim_{n \in \N} S_*(P_n(Z)).
\end{equation*}
Since $Z \hookrightarrow P_n(Z) \hookrightarrow X$ are coarse equivalences, we have
\[
\varinjlim_{n \in \N} K_*(C^*(P_n(Z))) \cong K_*(C^*(X)),
\]
and passing to the inductive limit of the Higson--Roe sequences for $P_n(Z)$ \cite{HigsonRoe2005I,HigsonRoe2005II,HigsonRoe2005III} yields the \emph{coarse Higson--Roe exact sequence}
\begin{equation}
\label{eq:coarse_higson_roe_seq}
    \cdots \longrightarrow K_{*+1}(C^*(X)) \stackrel{\partial}{\longrightarrow} \SX_*(X) \stackrel{c}{\longrightarrow} \KX_*(X) \stackrel{\mu_X}{\longrightarrow} K_*(C^*(X)) \longrightarrow \cdots
\end{equation}
where $\mu_X$ is the coarse Baum--Connes assembly map \cite{HigsonRoe1995,HigsonRoe2000,WillettYu2020}.

\subsection{The three coarse duality pairings and their compatibility}
\label{subsec:three_pairings}

The terms of the coarse Higson--Roe sequence \eqref{eq:coarse_higson_roe_seq} pair with the corresponding terms of the coarse Emerson--Meyer exact sequence \eqref{eq:dual_higson_roe_seq}. In the framework of \cite{EngelWulffZeidler2021,WulffZeidler2025}, all three pairings arise as specializations of slant products over a product of spaces $X_1 \times X_2$ to the case where $X_1 = \{\pt\}$ is a single point (identifying $K_0(C^*(\{\pt\})) = \Z$).

Let $Y$ be a proper metric space with ample $Y$-module $(\cH_Y, \rho_Y)$, and set $\widetilde{\cH}_Y \coloneqq \cH_Y \otimes V$ for a separable Hilbert space $V$. The tensor product of $\rho_Y$ with the canonical representation of $\cK = \cK(V)$ on $V$ extends to a strictly continuous representation $\tilde{\rho}_Y \colon \cM(C_0(Y, \cK)) \to \cB(\widetilde{\cH}_Y)$, which restricts to $\overline{\mathfrak{c}}^{\mathrm{red}}(Y)$, while operators $S \in \cB(\cH_Y)$ act on $\widetilde{\cH}_Y$ via $\tau(S) \coloneqq S \otimes \id_V$.

\begin{defn}[\protect{\cite[Definition~3.1]{WulffZeidler2025}}]
\label{defn:cont_bounded_geom}
The metric space $Y$ has \emph{continuously bounded geometry} if for every $r, R > 0$ there exist a constant $K_{r, R} > 0$ and a subset $\hat{Y}_r \subseteq Y$ with $Y = \bigcup_{\hat{y} \in \hat{Y}_r} B_r(\hat{y})$ such that $\#(\hat{Y}_r \cap B_R(y)) \le K_{r, R}$ for all $y \in Y$, and $\limsup_{r \to 0} K_{r, \alpha r} < \infty$ for every $\alpha > 0$.
\end{defn}

Every locally finite, uniformly finite-dimensional simplicial complex---and hence every Rips complex $P_n(Z)$ of a discrete metric space $Z$ of bounded geometry---admits a proper metric of continuously bounded geometry compatible with its coarse structure.

We now summarize the three coarse pairings for a proper metric space $X$ of bounded geometry with net $Z \subseteq X$:
\begin{enumerate}
    \item \emph{Coarse $K$-homology with coarse $K$-theory:}
    
    At each scale $n \in \N$, the canonical index pairing $\langle \blank, \blank \rangle_n \colon K_*(P_n(Z)) \times K^*(P_n(Z)) \to \Z$ satisfies $\langle (i_{n,m})_*(x_n), y_m \rangle_m = \langle x_n, i_{n,m}^*(y_m) \rangle_n$ for $n \le m$, and thus induces the pairing
    \begin{equation}
    \label{eq:kx_pairing}
        \langle \blank, \blank \rangle_{\KX} \colon \KX_*(X) \times \KX^*(X) \longrightarrow \Z, \quad \langle [x_n], w \rangle_{\KX} \coloneqq \langle x_n, q_n(w) \rangle_n,
    \end{equation}
    where $q_n \colon \KX^*(X) \to K^*(P_n(Z))$ is the evaluation map from \eqref{eq:milnor_seq_coarse_k}.

    \item \emph{Roe algebra with the stable Higson corona:}
    
    Since $Z$ has bounded geometry, for every $S \in C^*(Z)$ and $f \in \overline{\mathfrak{c}}^{\mathrm{red}}(Z)$, the commutator $[\tau(S), \tilde{\rho}_Z(f)]$ lies in $C^*(\{\pt\}; \widetilde{\cH}_Z) = \cK(\widetilde{\cH}_Z)$; and if $f \in C_0(Z, \cK)$, then the product $\tau(S)\tilde{\rho}_Z(f) \in \cK(\widetilde{\cH}_Z)$ by \cite[Theorem~6.1]{EmersonMeyerDualizing} or \cite[Lemma~3.3]{WulffZeidler2025}. Thus
\[
S \otimes [f] \mapsto [\tau(S) \tilde{\rho}_Z(f)], \quad C^*(X) \otimes_{\max} \mathfrak{c}^{\mathrm{red}}(X) \to \cB(\widetilde{\cH}_Z) / \cK(\widetilde{\cH}_Z)
\]
is a $\ast$-homomorphism (equivalently, a map $\mathfrak{c}^{\mathrm{red}}(X) \to \mathfrak{D}_{\mathrm{red}}(C^*(X))$ into the reduced Paschke dual \cite[Chapter~5]{HigsonRoe2000}). Composing the external $K$-theory product with the Fredholm index boundary map $K_1(\cB(\widetilde{\cH}_Z) / \cK(\widetilde{\cH}_Z)) \stackrel{\partial}{\longrightarrow} K_0(\cK(\widetilde{\cH}_Z)) = \Z$ yields the Emerson--Meyer pairing \cite[Definition~3.4]{WulffZeidler2025}:
    \begin{equation}
    \label{eq:roe_corona_pairing}
        \langle \blank, \blank \rangle \colon K_*(C^*(X)) \times K_{*+1}(\mathfrak{c}^{\mathrm{red}}(X)) \longrightarrow \Z.
    \end{equation}

    \item \emph{Coarse structure group with the stable Higson compactification:}
    
    On each Rips complex $Y = P_n(Z)$ (equipped with a metric of continuously bounded geometry), let $E_L^*(\{\pt\})$ be the $C^*$-algebra of bounded, uniformly continuous paths $[1, \infty) \to \cB(\widetilde{\cH}_Y)$, and $E_{L,0}^*(\{\pt\})$ be the ideal of paths vanishing at $t = 1$. Then by \cite[Lemmas~3.5 and 3.7]{WulffZeidler2025}, for any $T = (T_t)_{t \in [1, \infty)} \in C_{L,0}^*(Y)$ and $f \in \overline{\mathfrak{c}}^{\mathrm{red}}(Y)$, the path $t \mapsto [\tau(T_t), \tilde{\rho}_Y(f)]$ lies in $C_0((1, \infty), \cK(\widetilde{\cH}_Y))$, inducing a $\ast$-homomorphism
    \begin{equation*}
        \overline{\Upsilon}_{L,0} \colon C_{L,0}^*(Y) \otimes_{\max} \overline{\mathfrak{c}}^{\mathrm{red}}(Y) \longrightarrow E_{L,0}^*(\{\pt\}) / C_0((1, \infty), \cK(\widetilde{\cH}_Y)).
    \end{equation*}
    Following \cite[Definition~3.8]{WulffZeidler2025}, composing the external product on $K$-theory with $(\overline{\Upsilon}_{L,0})_*$, the boundary map $\partial \colon K_0(E_{L,0}^*(\{\pt\}) / C_0((1, \infty), \cK)) \to K_1(C_0((1, \infty), \cK))$, and the suspension isomorphism $K_1(C_0((1, \infty), \cK)) \cong K_0(\cK) = \Z$ yields a pairing $S_*(P_n(Z)) \times K_*(\overline{\mathfrak{c}}^{\mathrm{red}}(P_n(Z))) \to \Z$. By naturality \cite[Lemma~3.9 and Section~6]{WulffZeidler2025}, these pairings assemble across $n \in \N$ to the coarse structure group pairing
    \begin{equation}
    \label{eq:sx_higson_pairing}
        \langle \blank, \blank \rangle_{\SX} \colon \SX_*(X) \times K_*(\overline{\mathfrak{c}}^{\mathrm{red}}(\cP_Z)) \longrightarrow \Z.
    \end{equation}
\end{enumerate}

The fundamental property of the three pairings \eqref{eq:kx_pairing}, \eqref{eq:roe_corona_pairing}, and \eqref{eq:sx_higson_pairing} is their mutual compatibility with the maps in the coarse Higson--Roe exact sequence \eqref{eq:coarse_higson_roe_seq} and the coarse Emerson--Meyer exact sequence \eqref{eq:dual_higson_roe_seq}:

\begin{thm}[\protect{\cite[Theorem~6.1]{EmersonMeyerDualizing}, \cite[Lemmas~3.10, 3.11 and Section~6]{WulffZeidler2025}}]
\label{thm:duality_pairing}
Let $(X, d)$ be a proper metric space of bounded geometry with net $Z \subseteq X$. For every $* \in \Z/2\Z$, the pairings \eqref{eq:kx_pairing}, \eqref{eq:roe_corona_pairing}, and \eqref{eq:sx_higson_pairing} satisfy the following adjointness relations (up to signs depending only on the degree $*$):
\begin{enumerate}
    \item For all $x \in \KX_*(X)$ and $y \in K_{*+1}(\mathfrak{c}^{\mathrm{red}}(X))$,
    \begin{equation}
    \label{eq:duality_formula}
        \langle \mu_X(x), y \rangle = \langle x, \mu_X^*(y) \rangle_{\KX}.
    \end{equation}
    \item For all $s \in \SX_*(X)$ and $w \in \KX^*(X)$,
    \begin{equation}
    \label{eq:duality_sx_kx}
        \langle c(s), w \rangle_{\KX} = \langle s, \iota_*(w) \rangle_{\SX}.
    \end{equation}
    \item For all $a \in K_{*+1}(C^*(X))$ and $\bar{y} \in K_*(\overline{\mathfrak{c}}^{\mathrm{red}}(\cP_Z))$,
    \begin{equation}
    \label{eq:duality_roe_sx}
        \langle \partial(a), \bar{y} \rangle_{\SX} = \pm \langle a, \pi_*(\bar{y}) \rangle.
    \end{equation}
\end{enumerate}
\end{thm}

\subsection{Overview of quasi-local and strongly quasi-local extensions}
\label{subsec:quasilocal_overview}

We conclude this section by briefly reviewing how the pairing \eqref{eq:roe_corona_pairing} relates to quasi-local and strongly quasi-local operator algebras, and by illustrating why bounded geometry is indispensable when pairing with the stable Higson corona.

Let $(X, d)$ be a proper metric space with net $Z \subseteq X$, and realize operators on the ample module $\cH_Z \coloneqq \ell^2(Z; W)$, where $W$ is a separable, infinite-dimensional Hilbert space. For $A \subseteq Z$, let $\chi_A \in \cB(\cH_Z)$ denote the multiplication projection onto $\ell^2(A; W)$, and for $g \colon Z \to \cB(V)$, let $M_g \in \cB(\cH_Z \otimes V)$ denote the diagonal multiplication operator.

Quasi-local operators were originally introduced by Roe in \cite{Roe1988} (see also \cite{Roe1996}) as a natural setting for higher index theory of elliptic operators on open manifolds, and have since been extensively studied in connection with uniform pseudodifferential operators \cite{Engel2018}, Property~A \cite{SpakulaZhang2020}, expander graphs \cite{Ozawa2025,LiZhangZhu2026}, and commutator characterizations \cite{SpakulaTikuisis2019,BaoChenZhang2023,ChenGaoZhang2024}.

\begin{defn}
\label{defn:ample_module_roe_quasilocal}
Let $T \in \cB(\cH_Z)$ be a locally compact operator (i.e., $\chi_{\{z\}} T, T \chi_{\{z\}} \in \cK(\cH_Z)$ for all $z \in Z$).
\begin{enumerate}
    \item Following \cite{Roe1988}, $T$ is \emph{quasi-local} if for every $\varepsilon > 0$ there exists $R \ge 0$ such that $\lVert \chi_A T \chi_B \rVert < \varepsilon$ whenever $\dist(A, B) > R$. The $C^*$-algebra of locally compact, quasi-local operators on $\cH_Z$ is the \emph{quasi-local Roe algebra} $C^*_{\mathrm{ql}}(X)$.
    \item Following \cite[Definition~3.4]{BaoChenZhang2023}, $T$ is \emph{strongly quasi-local} if for every $\varepsilon > 0$ there exist $\delta > 0$ and $R \ge 0$ such that $\lVert [M_g, T \otimes \id_V] \rVert < \varepsilon$ for every function $g \colon Z \to \cK(V)$ with $\lVert g \rVert_\infty \le 1$ and $\sup_{z \in Z} (\Var_R g)(z) \le \delta$. The $C^*$-algebra of locally compact, strongly quasi-local operators on $\cH_Z$ is the \emph{strongly quasi-local Roe algebra} $C^*_{\mathrm{sq}}(X)$.\qedhere
\end{enumerate}
\end{defn}

Recall from \cref{subsec:stable_higson_corona} that the (unstable) Higson compactification $\eta X$ is the maximal ideal space of the $C^*$-algebra $C(\eta X)$ of bounded, continuous, $\IC$-valued functions of vanishing variation on $X$, the Higson corona is $\partial_\eta X \coloneqq \eta X \setminus X$, and hence $C(\partial_\eta X) = C(\eta X) / C_0(X)$ \cite{Higson1990,Roe1993}. Tensoring with $\cK = \cK(V)$ yields a canonical embedding
\[
C(\partial_\eta X, \cK) \cong C(\partial_\eta X) \otimes \cK \hookrightarrow \mathfrak{c}^{\mathrm{red}}(X),
\]
whose image consists of classes represented by functions $X \to \cK$ with relatively compact range \cite[Section~3]{EmersonMeyerDualizing}.

While strong quasi-locality was originally introduced in \cite{BaoChenZhang2023} as an intermediate condition ensuring $[M_f, T \otimes \id_V] \in \cK(\cH_Z \otimes V)$ for all $f \in \overline{\mathfrak{c}}^{\mathrm{red}}(Z)$, recent work of Fu, Li, and Zhang \cite{FuLiZhang2026} establishes that under bounded geometry it coincides unconditionally with norm approximability by finite-propagation operators.

\begin{thm}[\protect{\cite[Theorem~2.8]{SpakulaTikuisis2019}, \cite[Theorems~A \& D]{FuLiZhang2026}}]
\label{thm:quasilocal_pairings_overview}
Let $(X, d)$ be a proper metric space.
\begin{enumerate}
    \item \emph{(Strongly quasi-local and quasi-local Roe algebras under bounded geometry):}
    
    If $X$ has bounded geometry, then
    \begin{equation*}
        C^*(X) = C^*_{\mathrm{sq}}(X) \subseteq C^*_{\mathrm{ql}}(X),
    \end{equation*}
    and the inclusion $C^*(X) \subseteq C^*_{\mathrm{ql}}(X)$ is an equality if and only if $X$ has Property~A (see also \cite{SpakulaZhang2020,Ozawa2025}).
    \item \emph{(Quasi-local extension for the unstable Higson corona without bounded geometry):}
    
    For an \emph{arbitrary} proper metric space $X$ (without assuming bounded geometry), we have $C^*(X) \subseteq C^*_{\mathrm{ql}}(X)$, and a locally compact operator $T \in \cB(\cH_Z)$ lies in $C^*_{\mathrm{ql}}(X)$ if and only if $[M_h, T] \in \cK(\cH_Z)$ for all $h \in C(\eta Z)$ (and hence $[M_f, T \otimes \id_V] \in \cK(\cH_Z \otimes V)$ for all $f \in C(\eta Z, \cK)$).
    
    Hence, on the $K$-theory of the Higson corona $K_{*+1}(C(\partial_\eta X)) \cong K_{*+1}(C(\partial_\eta X, \cK))$, the pairing \eqref{eq:roe_corona_pairing} extends unconditionally to the quasi-local Roe algebra:
    \begin{equation*}
        \langle \blank, \blank \rangle_{\mathrm{ql}} \colon K_*(C^*_{\mathrm{ql}}(X)) \times K_{*+1}(C(\partial_\eta X)) \longrightarrow \Z.
    \end{equation*}
\end{enumerate}
\end{thm}

The reason that part b) of \cref{thm:quasilocal_pairings_overview} holds without bounded geometry is that any $f \in C(\eta Z, \cK)$ has a precompact range in $\cK$, which can be partitioned into a finite number of $\varepsilon$-balls independent of the geometry of $Z$. In contrast, a function in $\overline{\mathfrak{c}}^{\mathrm{red}}(Z)$ need not have precompact range modulo $\C \id_V$. Without bounded geometry, even finite-propagation operators in $\C[Z] \subseteq C^*(X)$ can fail to commute modulo compact operators with $\overline{\mathfrak{c}}^{\mathrm{red}}(Z)$ (showing that the bounded geometry hypothesis is needed in \cite[Theorem~6.1]{EmersonMeyerDualizing}), as the following counterexample demonstrates.

\begin{ex}[Failure of commutator compactness without bounded geometry]
\label{rem:bounded_geometry_necessary}
Let $Z \coloneqq \bigsqcup_{n=1}^\infty Q_n$ be a coarse disjoint union of the discrete $n$-dimensional Hamming cubes $Q_n \coloneqq \{0, 1\}^n$, equipped with the Hamming metric $d_H(x, y) \coloneqq \sum_{i=1}^n \lvert x_i - y_i \rvert$ on each $Q_n$ and with $\dist(Q_n, Q_m) \to \infty$ as $n + m \to \infty$ ($n \neq m$). Then $Z$ is a discrete proper metric space, but does not have bounded geometry since $\lvert B_1(x) \rvert = n + 1$ for $x \in Q_n$.

For each $n \in \N$, set $d_n \coloneqq 2^{\lfloor n/2 \rfloor}$ and choose $d_n$-dimensional subspaces $W_n \subseteq W$ and $V_n \subseteq V$ with fixed orthonormal bases $(b_k)_{k=1}^{d_n}$ identifying $W_n \cong V_n \cong \C^{d_n}$. Let $e_1, \dots, e_n \in \cB(\C^{d_n})$ be self-adjoint unitaries generating a representation of the complex Clifford algebra $\mathrm{Cl}_n$, i.e., $e_i e_j + e_j e_i = 2 \delta_{ij} \id$, and let $\overline{e_i} \in \cB(\C^{d_n})$ denote the entrywise complex conjugate of $e_i$ in the basis $(b_k)_{k=1}^{d_n}$. Since each $e_i$ is self-adjoint, $\overline{e_i} = e_i^T$ is also a self-adjoint unitary and satisfies $\overline{e_i}\overline{e_j} + \overline{e_j}\overline{e_i} = 2 \delta_{ij} \id$.

Define $f \colon Z \to \cK(V)$ on $x = (x_1, \dots, x_n) \in Q_n$ by
\begin{equation*}
    f(x) \coloneqq \frac{1}{\sqrt{n}} \sum_{j=1}^n (-1)^{x_j} \overline{e_j} \in \cB(V_n) \subseteq \cK(V).
\end{equation*}
By the Clifford relations, $f(x)$ is self-adjoint with $f(x)^2 = \id_{V_n}$, so $\lVert f(x) \rVert = 1$ for all $x \in Z$. Moreover, for any $x, y \in Q_n$, we have $(f(x) - f(y))^2 = \frac{4 d_H(x, y)}{n} \id_{V_n}$, whence
\begin{equation*}
    \lVert f(x) - f(y) \rVert = 2 \sqrt{\frac{d_H(x, y)}{n}} \le 2 \sqrt{\frac{R}{n}} \xrightarrow{n \to \infty} 0
\end{equation*}
whenever $d_H(x, y) \le R$. Thus $f$ has vanishing variation and defines an element $f \in \overline{\mathfrak{c}}^{\mathrm{red}}(Z)$.

On the other hand, for each $i \in \{1, \dots, n\}$, let $S_i \in \cB(\ell^2(Q_n))$ be the unitary shift flipping the $i$-th bit of $x \in Q_n$, and let $D_i \in \cB(\ell^2(Q_n))$ be the diagonal operator $(D_i \xi)(x) \coloneqq (-1)^{x_i} \xi(x)$. Since $D_i S_i = -S_i D_i$, the operator $A_i \coloneqq \mathrm{i} D_i S_i$ is self-adjoint with $A_i^2 = \id$ and commutes with $A_j$ for $i, j \in \{1, \dots, n\}$. Define $T_n \in \cB(\ell^2(Q_n) \otimes W_n) \subseteq \cB(\ell^2(Q_n; W))$ by
\begin{equation*}
    T_n \coloneqq \frac{1}{\sqrt{n}} \sum_{i=1}^n A_i \otimes e_i.
\end{equation*}
Then $T_n$ is self-adjoint, has finite rank and propagation $1$, and by the Clifford relations for $e_i$ together with $[A_i, A_j] = 0$ satisfies $T_n^2 = \id_{\ell^2(Q_n) \otimes W_n}$ and hence $\lVert T_n \rVert = 1$. Therefore, $T \coloneqq \bigoplus_{n=1}^\infty T_n \in \C[Z] \subseteq C^*(Z)$ is a locally compact operator of propagation $1$ and norm $1$.

Now we compute the commutator $[M_f, T \otimes \id_V]$ on $\ell^2(Q_n) \otimes W_n \otimes V_n$. For $i \neq j$, the operators $D_j$ and $A_i$ act on distinct coordinates of $Q_n$ and thus commute, while for $i = j$ we have $[D_i, \mathrm{i} D_i S_i] = \mathrm{i} D_i^2 S_i - \mathrm{i} D_i S_i D_i = 2\mathrm{i} S_i$. Consequently,
\begin{equation*}
    [M_{f|_{Q_n}}, T_n \otimes \id_V] = \frac{1}{n} \sum_{i, j = 1}^n [D_j, A_i] \otimes e_i \otimes \overline{e_j} = \frac{2\mathrm{i}}{n} \sum_{i=1}^n S_i \otimes e_i \otimes \overline{e_i}.
\end{equation*}
Consider the unit vector $\eta_n \coloneqq d_n^{-1/2} \sum_{k=1}^{d_n} b_k \otimes b_k \in W_n \otimes V_n$. For every $i \in \{1, \dots, n\}$, using $e_i e_i^* = \id_{W_n}$, we compute
\begin{equation*}
    (e_i \otimes \overline{e_i})\eta_n = \frac{1}{\sqrt{d_n}} \sum_{a, c = 1}^{d_n} \Biggl(\sum_{k=1}^{d_n} (e_i)_{a k} \overline{(e_i)_{c k}}\Biggr) b_a \otimes b_c = \frac{1}{\sqrt{d_n}} \sum_{a, c = 1}^{d_n} (e_i e_i^*)_{a c} \, b_a \otimes b_c = \eta_n.
\end{equation*}
Letting $\mathbf{1}_{Q_n} \in \ell^2(Q_n)$ be the normalized constant function (so $S_i \mathbf{1}_{Q_n} = \mathbf{1}_{Q_n}$), we obtain
\begin{equation*}
    [M_{f|_{Q_n}}, T_n \otimes \id_V](\mathbf{1}_{Q_n} \otimes \eta_n) = 2\mathrm{i} (\mathbf{1}_{Q_n} \otimes \eta_n).
\end{equation*}
Hence $\lVert [M_{f|_{Q_n}}, T_n \otimes \id_V] \rVert = 2$ for every $n \in \N$, which implies that the block-diagonal operator $[M_f, T \otimes \id_V]$ does not belong to $\cK(\cH_Z \otimes V)$.
\end{ex}

\section{\texorpdfstring{$\varprojlim^1$}{lim1}-Pairings and their extension to the Roe algebra}
\label{sec:lim1_coarse_pairing}

We construct $\varprojlim^1$-pairings between coarse $K$-homology and the $\varprojlim^1$-subgroup of coarse $K$-theory, as well as between the coarse analytic structure group and the $\varprojlim^1$-subgroup of the $K$-theory of the stable Higson compactification, taking values in an infinite direct product modulo direct sum of copies of $\Q$. We prove that these two pairings are compatible under the maps in the coarse Higson--Roe exact sequence and the coarse Emerson--Meyer exact sequence, and deduce that whenever an element in the $\varprojlim^1$-subgroup of coarse $K$-theory lies in the image of the coarse co-assembly map, the $\varprojlim^1$-pairing defined by it extends to the $K$-theory of the Roe algebra.

\subsection{Motivation: box spaces and expanding circles}
\label{subsec:vanishing_and_circles_example}

Let $(X_m, d_m)_{m \in \N}$ be a sequence of non-empty finite metric spaces. A \emph{coarse disjoint union} (or \emph{box space}) $X = \bigsqcup_{m=1}^\infty X_m$ is the set-theoretic disjoint union equipped with a metric $d$ restricting to $d_m$ on each $X_m$ such that $\dist(X_m, X_{m'}) \to \infty$ as $m + m' \to \infty$ ($m \neq m'$). Box spaces of finite quotients of residually finite groups have been studied extensively in coarse geometry \cite{KhukhroValette2017,KhukhroValette2020}, in particular because they readily produce bounded-geometry sequences of expander graphs and hence serve as a primary source of counterexamples to the coarse Baum--Connes conjecture \cite{Higson1999,HigsonLafforgueSkandalis2002,WillettYu2012,ArzhantsevaGuentnerSpakula2012}. Related spaces built from infinite families of finite-diameter pieces of growing size also play a prominent role in coarse topology, such as Yu's non-bounded-geometry counterexample to injectivity of the coarse assembly map built from spheres of increasing dimension and radius \cite[Section~8, Proposition~8.1]{Yu1998}, and the balloon spaces of Hanke, Kotschick, Roe, and Schick \cite{HankeKotschickRoeSchick2008}.

As shown by Emerson and Meyer, the classical pairing between the Roe algebra and the stable Higson corona vanishes identically on coarse disjoint unions of finite metric spaces.

\begin{prop}[\protect{\cite[Proposition~6.3]{EmersonMeyerDualizing}}]
\label{prop:box_space_pairing_vanishes}
Let $(X_m, d_m)_{m \in \N}$ be a sequence of non-empty finite metric spaces such that $X = \bigsqcup_{m=1}^\infty X_m$ has bounded geometry. Then the pairing
\begin{equation*}
    \langle \blank, \blank \rangle \colon K_*(C^*(X)) \times K_{*+1}(\mathfrak{c}^{\mathrm{red}}(X)) \longrightarrow \Z
\end{equation*}
of \eqref{eq:roe_corona_pairing} is the zero map.
\end{prop}

Despite the vanishing of the integer-valued pairing in \cref{prop:box_space_pairing_vanishes}, non-trivial coarse $K$-homology classes on box spaces can be detected by a componentwise pairing with the $\varprojlim^1$-term of coarse $K$-theory, as the following example illustrates.

\begin{ex}[Expanding discretized circles]
\label{ex:expanding_circles_intro}
Let $X \coloneqq \bigsqcup_{m=1}^\infty S_m$ be a coarse disjoint union of discrete cycle graphs $S_m$ equipped with the shortest-path metric, where both the circumferences of $S_m$ and the distances $\dist(S_m, S_{m'})$ ($m \neq m'$) grow sufficiently fast with~$m$. At a given Rips scale $n \in \N$, distinct components $S_m$ and $S_{m'}$ for $m, m' > n$ do not interact, while the smaller circles $S_m$ have diameter at most $n$ so that their Rips complexes are full simplices (hence contractible), and the larger circles $S_m$ have Rips complexes homotopy equivalent to thick circles $S^1$. 
Passing to a suitable cofinal sequence of scales, we may assume that for each $n \ge 1$, the first $n$ circles merge into a single contractible component $B_n \simeq \pt$, while the remaining circles stay separated and have Rips complexes homotopy equivalent to $S^1$:
\begin{equation*}
    P_n(X) = B_n \sqcup \bigsqcup_{m = n+1}^\infty P_n(S_m) \quad \text{with} \quad B_n \simeq \pt \quad \text{and} \quad P_n(S_m) \simeq S^1 \text{ for } m > n,
\end{equation*}
where for $m > n + 1$ the inclusion $P_n(S_m) \hookrightarrow P_{n+1}(S_m)$ is a homotopy equivalence.

Because locally finite $K$-homology converts disjoint unions of compact spaces into direct products, we have $K_1(P_n(X)) \cong \prod_{m = n+1}^\infty \Z$ (where the $m$-th factor $\Z$ corresponds to $K_1(P_n(S_m))$), and the transition map $K_1(P_n(X)) \to K_1(P_{n+1}(X))$ forgets the $(n+1)$-st coordinate. Passing to the inductive limit yields
\begin{equation}
\label{eq:kx1_circles}
    \KX_1(X) = \varinjlim_{n \in \N} K_1(P_n(X)) \cong \frac{\prod_{m=1}^\infty \Z}{\bigoplus_{m=1}^\infty \Z}.
\end{equation}
Dually, compactly supported $K$-theory converts the disjoint union into a direct sum, giving $K^1(P_n(X)) \cong \bigoplus_{m = n+1}^\infty \Z$, where the pullback map $i_{n, n+1}^* \colon K^1(P_{n+1}(X)) \to K^1(P_n(X))$ is the tail inclusion. As we will prove in generality in \cref{thm:lim1_quotient_representation} (see \cref{ex:expanding_circles_lim1_revisited}), this yields a canonical isomorphism
\begin{equation}
\label{eq:lim1_k1_circles}
    \varprojlim_{n \in \N}\nolimits^1 K^1(P_n(X)) \cong \frac{\prod_{m=1}^\infty \Z}{\bigoplus_{m=1}^\infty \Z}
\end{equation}
in which the $m$-th factor $\Z$ corresponds precisely to $K^1(P_1(S_m))$ of the $m$-th subspace $S_m$ of the box space. Through the Milnor $\varprojlim^1$-sequence~\eqref{eq:milnor_seq_coarse_k}, the group in~\eqref{eq:lim1_k1_circles} embeds as a subgroup of $\KX^0(X)$ (in fact, $\varprojlim_{n \in \N} K^0(P_n(X)) = 0$ by the \cref{thm:no_go_box_space_sx_pairing}.a), and therefore $\KX^0(X) = \varprojlim_{n \in \N}^1 K^1(P_n(X))$, though we only need the $\varprojlim^1$-subgroup here). Because the factors in~\eqref{eq:kx1_circles} and~\eqref{eq:lim1_k1_circles} both correspond componentwise to the individual circles $S_m$, we obtain a natural, non-degenerate componentwise pairing
\begin{equation}
\label{eq:adhoc_circles_pairing}
    \KX_1(X) \times \varprojlim_{n \in \N}\nolimits^1 K^1(P_n(X)) \longrightarrow \frac{\prod_{m=1}^\infty \Z}{\bigoplus_{m=1}^\infty \Z}, \quad \bigl([(x_m)_{m \in \N}], [(y_m)_{m \in \N}]\bigr) \longmapsto [(x_m y_m)_{m \in \N}],
\end{equation}
which detects every non-zero element $x = [(x_m)_{m \in \N}] \in \KX_1(X)$ by pairing it with the class $y = [(1)_{m \in \N}] \in \varprojlim_{n \in \N}^1 K^1(P_n(X))$.
\end{ex}

\begin{prop}
\label{prop:circles_assembly_coassembly_iso}
For the space $X = \bigsqcup_{m=1}^\infty S_m$ of \cref{ex:expanding_circles_intro}, both the coarse assembly map $\mu_X \colon \KX_*(X) \to K_*(C^*(X))$ and coarse co-assembly map $\mu_X^* \colon K_{*+1}(\mathfrak{c}^{\mathrm{red}}(X)) \to \KX^*(X)$ are isomorphisms.
\end{prop}

\begin{proof}
By construction, $X$ is a discrete metric space of bounded geometry with asymptotic dimension $\asdim(X) = 1 < \infty$ (and in particular embeds uniformly into a Hilbert space). Therefore the coarse assembly map $\mu_X$ is an isomorphism by Yu's theorem for spaces of finite asymptotic dimension \cite[Theorem~7.1]{Yu1998} (and more generally for spaces uniformly embeddable into a Hilbert space \cite[Theorem~1.1]{Yu2000}).

For the coarse co-assembly map $\mu_X^*$ (which is known to be an isomorphism in many geometric settings by Emerson and Meyer \cite{EmersonMeyerDualizing,EmersonMeyerDescent,EmersonMeyerCoassembly}, including scalable spaces and groups uniformly embeddable into a Hilbert space), we decompose each circle $S_m$ into two overlapping semicircular arcs $S_m = A_m \cup B_m$ meeting in two antipodal points, yielding a coarsely excisive decomposition $X = A \cup B$ with $A \coloneqq \bigsqcup_{m=1}^\infty A_m$ and $B \coloneqq \bigsqcup_{m=1}^\infty B_m$. The intersection $A \cap B$ is coarsely equivalent to a well-spaced ray $R$, for which $\mu_R^*$ is an isomorphism by \cite[Example~6.5]{EmersonMeyerDualizing}. Contracting each interval $A_m$ (and similarly each $B_m$) linearly to its midpoint defines a homotopy of weakly vanishing variation \cite[Definition~8.5]{EmersonMeyerDualizing} to a well-spaced ray, which extends to the Rips complexes and implies by \cite[Proposition~8.6 and Theorem~7.3]{EmersonMeyerDualizing} that $K_*(\overline{\mathfrak{c}}^{\mathrm{red}}(\cP_A)) \cong K_*(\overline{\mathfrak{c}}^{\mathrm{red}}(\cP_R)) = 0$ and likewise $K_*(\overline{\mathfrak{c}}^{\mathrm{red}}(\cP_B)) = 0$. We conclude that $\mu_A^*$ and $\mu_B^*$ are isomorphisms by \eqref{eq:dual_higson_roe_seq}. Using the Mayer--Vietoris sequence for the stable Higson corona \cite[Section~3]{Willett2013} together with the Five Lemma concludes that $\mu_X^*$ is an isomorphism.
\end{proof}

The reason the classical pairings of \cref{thm:duality_pairing} vanishes on $X = \bigsqcup_{m=1}^\infty S_m$ despite $\mu_X$ and $\mu_X^*$ being isomorphisms is explained by the following general observation.

\begin{lem}
\label{lem:classical_kx_pairing_vanishes_on_lim1}
Let $(X, d)$ be a proper metric space of bounded geometry and $Z \subseteq X$ be a net. Then the pairings
\[
\langle \blank, \blank \rangle_{\KX} \colon \KX_*(X) \times \KX^*(X) \to \Z \quad \text{and} \quad \langle \blank, \blank \rangle_{\SX} \colon \SX_*(X) \times K_*(\overline{\mathfrak{c}}^{\mathrm{red}}(\cP_Z)) \to \Z
\]
of \eqref{eq:kx_pairing} and \eqref{eq:sx_higson_pairing}, resp., vanish on
\[
\KX_*(X) \times {\varprojlim_{n \in \N}}^1 K^{*+1}(P_n(Z)) \quad \text{and} \quad \SX_*(X) \times {\varprojlim_{n \in \N}}^1 K_{*+1}(\overline{\mathfrak{c}}^{\mathrm{red}}(P_n(Z))),\text{ resp.}
\]

In particular, if $y \in K_{*+1}(\mathfrak{c}^{\mathrm{red}}(X))$ satisfies $\mu_X^*(y) \in \varprojlim_{n \in \N}^1 K^{*+1}(P_n(Z)) \subseteq \KX^*(X)$, then $\langle \mu_X(x), y \rangle = 0$ for all $x \in \KX_*(X)$.
\end{lem}

\begin{proof}
By definition, the pairings $\langle \blank, \blank \rangle_{\KX}$ and $\langle \blank, \blank \rangle_{\SX}$ are evaluated at finite Rips scales $P_{k_0}(Z)$ and therefore factor through the homomorphisms $\KX^*(X) \twoheadrightarrow \varprojlim_{n \in \N} K^*(P_n(Z))$ and $K_*(\overline{\mathfrak{c}}^{\mathrm{red}}(\cP_Z)) \twoheadrightarrow \varprojlim_{n \in \N} K_*(\overline{\mathfrak{c}}^{\mathrm{red}}(P_n(Z)))$. By exactness of the Milnor sequences \eqref{eq:milnor_seq_coarse_k} and \eqref{eq:milnor_seq_higson_comp}, the $\varprojlim^1$-subgroups are precisely the kernels of these homomorphisms, so the pairings vanish on them. The final claim follows from the relation $\langle \mu_X(x), y \rangle = \langle x, \mu_X^*(y) \rangle_{\KX}$ of \cref{thm:duality_pairing}.a).
\end{proof}

\subsection{Explicit computation of \texorpdfstring{$\varprojlim^1$}{lim1} for inverse systems of abelian groups}
\label{subsec:general_lim1_computation}

We establish an explicit quotient representation of the first derived functor $\varprojlim^1$ of an inverse system of abelian groups; for general background on $\varprojlim^1$ and its algebraic properties, we refer to \cite{Milnor1962,Jensen1972,Weibel1994,Schochet2003}.

Let $(A_n, \varphi_n)_{n \in \N}$ be an inverse system of abelian groups:
\begin{equation*}
    \cdots \longrightarrow A_{n+1} \stackrel{\varphi_n}{\longrightarrow} A_n \stackrel{\varphi_{n-1}}{\longrightarrow} \cdots \longrightarrow A_{k_0} \longrightarrow \cdots \longrightarrow A_0.
\end{equation*}
Fix a base index $k_0 \in \N$. Recall that $\varprojlim_{n \ge k_0}^1 A_n$ is the cokernel of the shift-difference map \cite[Section~3.5]{Weibel1994}
\begin{equation*}
    \Delta_{k_0} \colon \prod_{n \ge k_0} A_n \longrightarrow \prod_{n \ge k_0} A_n, \quad (x_n)_{n \ge k_0} \longmapsto \bigl(x_n - \varphi_n(x_{n+1})\bigr)_{n \ge k_0},
\end{equation*}
and write $[a] \coloneqq [(a_{k_0}, a_{k_0+1}, \dots)] \in \varprojlim_{n \ge k_0}^1 A_n$. For each $i \ge k_0$, we define $f_i \colon A_i \to A_{k_0}$ by $f_{k_0} \coloneqq \id_{A_{k_0}}$ and $f_i \coloneqq \varphi_{k_0} \circ \cdots \circ \varphi_{i-1}$ for $i > k_0$. Since $f_{i+1} = f_i \circ \varphi_i$, the image subgroups $f_n(A_n) \subseteq A_{k_0}$ form a decreasing filtration. We associate to $k_0$ three inverse systems:
\begin{enumerate}
    \item The constant inverse system $(C_n)_{n > k_0}$ with $C_n \coloneqq A_{k_0}$ and identity transition maps, so that $\varprojlim_{n > k_0} C_n = A_{k_0}$.
    \item The quotient inverse system $(Q_n, \pi_n)_{n > k_0}$ with $Q_n \coloneqq C_n / f_n(A_n)$ and the canonical quotient projections $\pi_n \colon Q_{n+1} \to Q_n$.
    \item The kernel inverse system $(K_n, \varphi_n\vert{}_{K_{n+1}})_{n \ge k_0}$ with $K_n \coloneqq \ker(f_n \colon A_n \to A_{k_0})$.
\end{enumerate}
The quotient maps $p_n \colon C_n \to Q_n$ induce $p_* \colon \varprojlim_{n > k_0} C_n \to \varprojlim_{n > k_0} Q_n$, and we will denote the cokernel $\bigl(\varprojlim_{n > k_0} Q_n\bigr) / \im(p_*)$ by $\bigl(\varprojlim_{n > k_0} Q_n\bigr) / \bigl(\varprojlim_{n > k_0} C_n\bigr)$.

The following description of the $\varprojlim^1 A_n$ in terms of the completion of the decreasing image filtration $(f_n(A_n))_{n > k_0}$ in $A_{k_0}$ is a classical consequence of the six-term $\varprojlim$--$\varprojlim^1$ exact sequence applied to the short exact sequences of inverse systems $0 \to K_n \to A_n \to f_n(A_n) \to 0$ and $0 \to f_n(A_n) \to C_n \to Q_n \to 0$; see, for example, \cite[Section~3.5]{Weibel1994} and \cite[Sections~1--2]{Boardman1999} (as well as \cite{Jensen1972,Schochet2003}). We record it here with its explicit representative-level formula~\eqref{eq:lim1_map_formula}, since we will require the concrete lifting construction and its compatibility with changes of the base index $k_0$ in the subsequent sections.

\begin{thm}
\label{thm:lim1_quotient_representation}
Let $(A_n, \varphi_n)_{n \in \N}$ be an inverse system of abelian groups and fix $k_0 \in \N$.
\begin{enumerate}
    \item The assignment sending $a = (a_n)_{n \ge k_0} \in \prod_{n \ge k_0} A_n$ to the sequence $q = (q_n)_{n > k_0}$ given by
    \begin{equation}
    \label{eq:lim1_map_formula}
        q_n \coloneqq -\sum_{i = k_0}^{n-1} f_i(a_i) + f_n(A_n) \in Q_n \quad \forall n > k_0
    \end{equation}
    descends to a well-defined group homomorphism
    \begin{equation*}
        \Phi_{k_0} \colon \varprojlim_{n \ge k_0}\nolimits^1 A_n \longrightarrow \frac{\varprojlim_{n > k_0} Q_n}{\varprojlim_{n > k_0} C_n}.
    \end{equation*}
    \item The homomorphism $\Phi_{k_0}$ is surjective.
    \item We have
    \[
    	\ker(\Phi_{k_0}) = \im\bigl(\iota_{K, *} \colon \varprojlim_{n \ge k_0}\nolimits^1 K_n \to \varprojlim_{n \ge k_0}\nolimits^1 A_n\bigr).
    \]
    In particular, $\Phi_{k_0}$ is injective if $\varprojlim_{n \ge k_0}^1 K_n = 0$ (e.g., if $(K_n)_{n \ge k_0}$ satisfies the Mittag-Leffler condition \cite[Proposition~3.5.7]{Weibel1994}).
\end{enumerate}
\end{thm}

\begin{proof}
a) Set $\tilde{q}_n \coloneqq -\sum_{i = k_0}^{n-1} f_i(a_i) \in C_n$ for $n > k_0$. Since $\tilde{q}_{n+1} - \tilde{q}_n = -f_n(a_n) \in f_n(A_n)$, we have $\pi_n(q_{n+1}) = q_n$, so $(q_n)_{n > k_0} \in \varprojlim_{n > k_0} Q_n$. If $a_i = x_i - \varphi_i(x_{i+1})$ for all $i \ge k_0$, the relation $f_i \circ \varphi_i = f_{i+1}$ yields the telescoping sum
\begin{equation*}
    \tilde{q}_n = -\sum_{i = k_0}^{n-1} \bigl(f_i(x_i) - f_{i+1}(x_{i+1})\bigr) = -x_{k_0} + f_n(x_n),
\end{equation*}
so $q_n = -x_{k_0} + f_n(A_n) \in Q_n$ is the image of the constant element $-x_{k_0} \in \varprojlim_{n > k_0} C_n$. Thus $\Phi_{k_0}$ is well-defined.

b) Let $[q] \in \bigl(\varprojlim_{n > k_0} Q_n\bigr) / \bigl(\varprojlim_{n > k_0} C_n\bigr)$ be represented by $(q_n)_{n > k_0} \in \varprojlim_{n > k_0} Q_n$. For each $n > k_0$, we choose a lift $c_n \in C_n$ of $q_n$ modulo $f_n(A_n)$. Because $\pi_n(q_{n+1}) = q_n$, we have $c_n - c_{n+1} \in f_n(A_n)$ for all $n > k_0$. Choose $a_n \in A_n$ with $f_n(a_n) = c_n - c_{n+1}$ for $n > k_0$, and set $a_{k_0} \coloneqq -c_{k_0+1} \in A_{k_0}$. Then for every $n > k_0$,
\begin{equation*}
    -\sum_{i = k_0}^{n-1} f_i(a_i) = c_{k_0+1} - \sum_{i = k_0+1}^{n-1} (c_i - c_{i+1}) = c_n \equiv q_n \pmod{f_n(A_n)},
\end{equation*}
so $\Phi_{k_0}([a]) = [q]$, proving surjectivity.

c) Clearly $\Phi_{k_0} \circ \iota_{K, *} = 0$ since $f_i(K_i) = 0$. Conversely, suppose $\Phi_{k_0}([a]) = 0$. Setting $\tilde{q}_{k_0} \coloneqq 0$ and $\tilde{q}_n \coloneqq -\sum_{i = k_0}^{n-1} f_i(a_i)$ for all $n > k_0$, there exists $z \in A_{k_0} = \varprojlim_{n > k_0} C_n$ such that $\tilde{q}_n - z \in f_n(A_n)$ for all $n \ge k_0$. Choose $b_n \in A_n$ such that $f_n(b_n) = \tilde{q}_n - z$ for all $n \ge k_0$. Then for every $n \ge k_0$,
\begin{equation*}
    f_n\bigl(b_n - \varphi_n(b_{n+1})\bigr) = (\tilde{q}_n - z) - (\tilde{q}_{n+1} - z) = \tilde{q}_n - \tilde{q}_{n+1} = f_n(a_n).
\end{equation*}
Hence $a_n = \bigl(b_n - \varphi_n(b_{n+1})\bigr) + k_n$ with $k_n \in K_n = \ker(f_n)$, which shows $[a] = \iota_{K, *}([k])$. In particular, if $\varprojlim_{n \ge k_0}^1 K_n = 0$, then there exist $h_n \in K_n$ with $k_n = h_n - \varphi_n(h_{n+1})$, and setting $x_n \coloneqq b_n + h_n \in A_n$ gives $a_n = x_n - \varphi_n(x_{n+1})$, so $[a] = 0$.
\end{proof}

To record the dependence on the base index, we write $f_{n, k} \colon A_n \to A_k$, $C_n^{(k)} \coloneqq A_k$, and $Q_n^{(k)} \coloneqq A_k / f_{n, k}(A_n)$ for $n > k$.

\begin{prop}
\label{prop:change_of_k0_lim1}
For any $k_1 > k_0 \ge 0$, the truncation map $\tau_{k_0, k_1} \colon \varprojlim_{n \ge k_0}^1 A_n \to \varprojlim_{n \ge k_1}^1 A_n$ is an isomorphism, and the transition map $f_{k_1, k_0} \colon A_{k_1} \to A_{k_0}$ induces a surjective homomorphism $\Psi_{k_1, k_0}$ making the following diagram commute:
\begin{equation}
\label{eq:change_of_k0_diagram}
\begin{tikzcd}[column sep=large]
    \varprojlim_{n \ge k_0}\nolimits^1 A_n \arrow[r, "\Phi_{k_0}"] \arrow[d, "\tau_{k_0, k_1}"', "\cong"] & \dfrac{\varprojlim_{n > k_0} Q_n^{(k_0)}}{\varprojlim_{n > k_0} C_n^{(k_0)}} \\
    \varprojlim_{n \ge k_1}\nolimits^1 A_n \arrow[r, "\Phi_{k_1}"] & \dfrac{\varprojlim_{n > k_1} Q_n^{(k_1)}}{\varprojlim_{n > k_1} C_n^{(k_1)}} \arrow[u, "\Psi_{k_1, k_0}"']
\end{tikzcd}
\end{equation}
If $\varprojlim_{n \ge k}^1 \ker(f_{n, k}) = 0$ for $k \in \{k_0, k_1\}$, then $\Psi_{k_1, k_0}$ is an isomorphism.
\end{prop}

\begin{proof}
It is immediate that $\tau_{k_0, k_1}$ is an isomorphism. Since $f_{k_1, k_0}(f_{n, k_1}(A_n)) = f_{n, k_0}(A_n)$ for every $n > k_1$, $f_{k_1, k_0}$ descends to $Q_n^{(k_1)} \to Q_n^{(k_0)}$ and induces $\Psi_{k_1, k_0}$. For $[a] \in \varprojlim_{n \ge k_0}^1 A_n$ and an $n > k_1$, applying $f_{k_1, k_0}$ to $-\sum_{i = k_1}^{n-1} f_{i, k_1}(a_i)$ yields $-\sum_{i = k_1}^{n-1} f_{i, k_0}(a_i)$, which differs from $-\sum_{i = k_0}^{n-1} f_{i, k_0}(a_i)$ by the constant element $\sum_{i = k_0}^{k_1-1} f_{i, k_0}(a_i) \in A_{k_0} = \varprojlim_{n > k_0} C_n^{(k_0)}$. Hence \eqref{eq:change_of_k0_diagram} commutes, and the remaining claims follow from \cref{thm:lim1_quotient_representation}.
\end{proof}

\begin{ex}[Expanding circles via \cref{thm:lim1_quotient_representation}]
\label{ex:expanding_circles_lim1_revisited}
For $A_n = K^1(P_n(X)) = \bigoplus_{m = n+1}^\infty \Z$ in \cref{ex:expanding_circles_intro}, the map $f_n \colon A_n \hookrightarrow A_{k_0} = \bigoplus_{m = k_0+1}^\infty \Z$ is the canonical inclusion. Thus $K_n = 0$, $Q_n^{(k_0)} \cong \bigoplus_{m = k_0+1}^n \Z$, and \cref{thm:lim1_quotient_representation} yields the isomorphism
\begin{equation*}
    \Phi_{k_0} \colon \varprojlim_{n \ge k_0}\nolimits^1 K^1(P_n(X)) \stackrel{\cong}{\longrightarrow} \frac{\prod_{m = k_0+1}^\infty \Z}{\bigoplus_{m = k_0+1}^\infty \Z}.
\end{equation*}
For $k_1 > k_0$, the map $\Psi_{k_1, k_0}$ of \cref{prop:change_of_k0_lim1} is the canonical isomorphism identifying $\prod_{m > k_1} \Z / \bigoplus_{m > k_1} \Z$ with $\prod_{m > k_0} \Z / \bigoplus_{m > k_0} \Z$.
\end{ex}

\subsection{Construction of the general \texorpdfstring{$\varprojlim^1$}{lim1}-pairing}
\label{subsec:general_lim1_pairing_construction}

Let $(X, d)$ be a proper metric space of bounded geometry with net $Z \subseteq X$. Fix a scale $k_0 \in \N$ and set $A_n \coloneqq K^{*+1}(P_n(Z))$ for $n \ge k_0$ with iterated pullback maps $f_{n, k_0} \coloneqq i_{k_0, n}^* \colon A_n \to A_{k_0}$. Since index pairings vanish on torsion, we tensor with $\Q$ and consider the decreasing filtration of $\Q$-linear subspaces
\begin{equation*}
    V_{k_0} \coloneqq A_{k_0} \otimes_\Z \Q = F_{k_0}^{(k_0)} \supseteq F_{k_0+1}^{(k_0)} \supseteq \cdots \supseteq F_n^{(k_0)} \supseteq \cdots, \quad \text{where } F_n^{(k_0)} \coloneqq f_{n, k_0}(A_n) \otimes_\Z \Q,
\end{equation*}
with intersection $F_\infty^{(k_0)} \coloneqq \bigcap_{n \ge k_0} F_n^{(k_0)}$. When $k_0$ is fixed, we will drop the superscript $(k_0)$. Since $P_{k_0}(Z)$ is a countable simplicial complex, $V_{k_0}$ has countable dimension over $\Q$, so a standard linear algebra exhaustion argument yields the following decomposition.

\begin{lem}
\label{lem:exhaustive_complement_decomposition}
For each $k_0 \in \N$, there exists a sequence of $\Q$-linear subspaces $(W_n^{(k_0)})_{n > k_0}$ of $V_{k_0}$ such that $F_{n-1}^{(k_0)} = F_n^{(k_0)} \oplus W_n^{(k_0)}$ for all $n > k_0$, and
\begin{equation}
\label{eq:exhaustive_decomposition_vk0}
    C_n^{(k_0)} \otimes_\Z \Q = V_{k_0} = \Biggl(\bigoplus_{m = k_0+1}^n W_m^{(k_0)}\Biggr) \oplus F_n^{(k_0)} = \Biggl(\bigoplus_{m = k_0+1}^\infty W_m^{(k_0)}\Biggr) \oplus F_\infty^{(k_0)}.
\end{equation}
Moreover, since $f_{k_1, k_0} \otimes \id_\Q \colon V_{k_1} \to V_{k_0}$ maps $F_n^{(k_1)}$ surjectively onto $F_n^{(k_0)}$ for all $n \ge k_1 > k_0$, the sequences $(W_n^{(k_0)})_{n > k_0}$ can be chosen inductively in $k_0 \in \N$ so that
\[
	(f_{k_1, k_0} \otimes \id_\Q)(W_m^{(k_1)}) = W_m^{(k_0)}
\]
for all $m > k_1 > k_0$.
\end{lem}

\begin{cor}
\label{cor:rationalized_lim1_quotient}
A choice of subspaces $(W_n)_{n > k_0}$ as in \cref{lem:exhaustive_complement_decomposition} induces isomorphisms $Q_n \otimes_\Z \Q \cong \bigoplus_{m = k_0+1}^n W_m$ for all $n > k_0$ and a canonical homomorphism
\begin{equation}
\label{eq:theta_k0_map}
    \Theta_{k_0} \colon \frac{\varprojlim_{n > k_0} Q_n}{\varprojlim_{n > k_0} C_n} \longrightarrow \frac{\varprojlim_{n > k_0} (Q_n \otimes_\Z \Q)}{\im\bigl(\varprojlim_{n > k_0} (C_n \otimes_\Z \Q)\bigr)} \stackrel{\cong}{\longrightarrow} \frac{\prod_{m = k_0+1}^\infty W_m}{\bigoplus_{m = k_0+1}^\infty W_m}.
\end{equation}
\end{cor}

\begin{proof}
Exactness of $\blank \otimes_\Z \Q$ gives us $Q_n \otimes_\Z \Q \cong V_{k_0} / F_n \cong \bigoplus_{m = k_0+1}^n W_m$, under which the transition maps drop the last summand, therefore $\varprojlim_{n > k_0} (Q_n \otimes_\Z \Q) \cong \prod_{m = k_0+1}^\infty W_m$. On the other hand, because $(C_n \otimes_\Z \Q)_{n > k_0}$ is the constant inverse system with value $V_{k_0}$, we have $\varprojlim_{n > k_0} (C_n \otimes_\Z \Q) = V_{k_0}$. By the exhaustive decomposition \eqref{eq:exhaustive_decomposition_vk0}, every vector $v \in V_{k_0}$ is a finite sum $v = \sum_{m = k_0+1}^N w_m + f_\infty$ with $w_m \in W_m$ and $f_\infty \in F_\infty$. Because $F_\infty \subseteq F_n$ for all $n > k_0$, the component $f_\infty$ maps to zero in every $Q_n \otimes_\Z \Q$, while $\sum_{m = k_0+1}^N w_m$ maps to the finitely supported tuple $(w_{k_0+1}, \dots, w_N, 0, 0, \dots)$ in $\prod_{m = k_0+1}^\infty W_m$. Hence the image of $\varprojlim_{n > k_0} (C_n \otimes_\Z \Q)$ inside $\prod_{m = k_0+1}^\infty W_m$ is precisely $\bigoplus_{m = k_0+1}^\infty W_m$.
\end{proof}

For $x_{k_0} \in K_{*+1}(P_{k_0}(Z))$, let $\langle x_{k_0}, \blank \rangle_{k_0, \Q} \colon V_{k_0} \to \Q$ be the $\Q$-linear extension of the index pairing $\langle x_{k_0}, \blank \rangle_{k_0} \colon A_{k_0} \to \Z$. Note that for every $k_0 \in \N$, omitting the first $k_0$ coordinates induces a canonical isomorphism
\begin{equation*}
    \frac{\prod_{m = k_0+1}^\infty \Q}{\bigoplus_{m = k_0+1}^\infty \Q} \cong \frac{\prod_{m \in \N} \Q}{\bigoplus_{m \in \N} \Q}.
\end{equation*}

\begin{thm}[The $\varprojlim^1$-coarse pairing]
\label{thm:general_lim1_coarse_pairing}
Let $(X, d)$ be a proper metric space of bounded geometry with net $Z \subseteq X$, and fix a compatible system of subspace decompositions $(W_m^{(k_0)})_{m > k_0}$ as in \cref{lem:exhaustive_complement_decomposition}.
\begin{enumerate}
    \item For $x_{k_0} \in K_{*+1}(P_{k_0}(Z))$, componentwise evaluation of $\langle x_{k_0}, \blank \rangle_{k_0, \Q}$ on $\prod_{m = k_0+1}^\infty W_m^{(k_0)}$ defines a group homomorphism
    \begin{equation}
    \label{eq:lim1_pairing_definition}
        \langle x_{k_0}, \blank \rangle_{\lim^1} \colon \varprojlim_{n \in \N}\nolimits^1 K^{*+1}(P_n(Z)) \longrightarrow \frac{\prod_{m \in \N} \Q}{\bigoplus_{m \in \N} \Q}
    \end{equation}
    via the composition $\bigl(\prod_{m > k_0} \langle x_{k_0}, \blank \rangle_{k_0, \Q}\bigr) \circ \Theta_{k_0} \circ \Phi_{k_0} \circ \tau_{0, k_0}$.
    \item \emph{(Independence of $k_0$):} For any $k_1 > k_0$ and $x_{k_1} \coloneqq (i_{k_0, k_1})_*(x_{k_0}) \in K_{*+1}(P_{k_1}(Z))$, we have $\langle x_{k_1}, [a] \rangle_{\lim^1} = \langle x_{k_0}, [a] \rangle_{\lim^1}$ for every $[a] \in \varprojlim_{n \in \N}^1 K^{*+1}(P_n(Z))$. Consequently, \eqref{eq:lim1_pairing_definition} passes to the inductive limit over $k_0 \in \N$ to define a bilinear pairing
    \begin{equation}
    \label{eq:global_kx_lim1_pairing}
        \langle \blank, \blank \rangle_{\lim^1} \colon \KX_{*+1}(X) \times \varprojlim_{n \in \N}\nolimits^1 K^{*+1}(P_n(Z)) \longrightarrow \frac{\prod_{m \in \N} \Q}{\bigoplus_{m \in \N} \Q}.
    \end{equation}
    \item \emph{(Realization via surjectivity):} Given $x = [x_{k_0}] \in \KX_{*+1}(X)$ and $c^{(m)} \in f_{m-1, k_0}(A_{m-1})$ (for $m > k_0$) with $c^{(m)} \otimes 1 \in W_m^{(k_0)}$, there exists $[a] \in \varprojlim_{n \in \N}^1 K^{*+1}(P_n(Z))$ such that
    \begin{equation*}
        \langle x, [a] \rangle_{\lim^1} = \Bigl[\bigl(\langle x_{k_0}, c^{(m)} \rangle_{k_0}\bigr)_{m > k_0}\Bigr] \in \frac{\prod_{m \in \N} \Q}{\bigoplus_{m \in \N} \Q}.
    \end{equation*}
\end{enumerate}
\end{thm}

\begin{proof}
Part a) is immediate, because $\langle x_{k_0}, \blank \rangle_{k_0, \Q}$ maps $\bigoplus_{m > k_0} W_m^{(k_0)}$ into $\bigoplus_{m > k_0} \Q$. Part b) follows from \cref{prop:change_of_k0_lim1}, the compatibility $(f_{k_1, k_0} \otimes \id_\Q)(W_m^{(k_1)}) = W_m^{(k_0)}$ for $m > k_1$, and the naturality of the index pairing $\langle (i_{k_0, k_1})_*(x_{k_0}), w_m \rangle_{k_1, \Q} = \langle x_{k_0}, (f_{k_1, k_0} \otimes \id_\Q)(w_m) \rangle_{k_0, \Q}$ for $w_m \in W_m^{(k_1)}$, noting that the finitely many coordinates $k_0 < m \le k_1$ lie in $\bigoplus_{m \in \N} \Q$.

To prove part c), we set $c_n \coloneqq \sum_{m = k_0+1}^n c^{(m)} \in C_n^{(k_0)}$ and $q_n \coloneqq c_n + f_{n, k_0}(A_n) \in Q_n^{(k_0)}$. Since $c_n - c_{n+1} = -c^{(n+1)} \in f_{n, k_0}(A_n)$, get $(q_n)_{n > k_0} \in \varprojlim_{n > k_0} Q_n^{(k_0)}$ with $\Theta_{k_0}([q]) = [(c^{(m)} \otimes 1)_{m > k_0}]$. Lifting $[q]$ to $[a] \in \varprojlim_{n \in \N}^1 K^{*+1}(P_n(Z))$ via surjectivity of $\Phi_{k_0}$ yields the claim.
\end{proof}

\begin{ex}[Expanding circles as a special case]
\label{ex:expanding_circles_general_pairing_revisited}
In \cref{ex:expanding_circles_intro} with $k_0 = 1$, we have $V_1 = \bigoplus_{m=2}^\infty \Q$ and $F_n = \bigoplus_{m = n+1}^\infty \Q$, so $W_m \coloneqq K^1(P_1(S_m)) \otimes_\Z \Q \cong \Q$ satisfies $F_{m-1} = F_m \oplus W_m$. Choosing $c^{(m)} \coloneqq y_m e^{(m)} \in K^1(P_1(S_m))$ where $e^{(m)}$ is the dual generator to $[S^1_m]$, \cref{thm:general_lim1_coarse_pairing}.c) lifts $(c^{(m)})_{m > 1}$ to $[a] \in \varprojlim_{n \in \N}^1 K^1(P_n(X))$ with $\langle x, [a] \rangle_{\lim^1} = [(x_m y_m)_{m > 1}]$, realizing the ad hoc pairing \eqref{eq:adhoc_circles_pairing} rationally as our $\varprojlim^1$-pairing.
\end{ex}

\subsection{A \texorpdfstring{$\varprojlim^1$}{lim1}-pairing for the coarse structure group and compatibility}
\label{subsec:sx_lim1_pairing_and_compatibility}

In complete analogy with the \cref{subsec:general_lim1_pairing_construction}, we will now construct a $\varprojlim^1$-pairing between the coarse analytic structure group $\SX_{*+1}(X) = \varinjlim_{n \in \N} S_{*+1}(P_n(Z))$ and the $\varprojlim^1$-subgroup $\varprojlim_{n \in \N}^1 K_{*+1}(\overline{\mathfrak{c}}^{\mathrm{red}}(P_n(Z))) \subseteq K_*(\overline{\mathfrak{c}}^{\mathrm{red}}(\cP_Z))$ from the Milnor exact sequence \eqref{eq:milnor_seq_higson_comp}, and establish its compatibility with the pairing \eqref{eq:global_kx_lim1_pairing}.

For every $n \in \N$, set $\overline{A}_n \coloneqq K_{*+1}(\overline{\mathfrak{c}}^{\mathrm{red}}(P_n(Z)))$. For $n \ge k_0$, let $\overline{f}_{n, k_0} \coloneqq i_{k_0, n}^* \colon \overline{A}_n \to \overline{A}_{k_0}$ be the iterated restriction map, and define $\overline{C}_n^{(k_0)} \coloneqq \overline{A}_{k_0}$ and $\overline{Q}_n^{(k_0)} \coloneqq \overline{A}_{k_0} / \overline{f}_{n, k_0}(\overline{A}_n)$ for $n > k_0$. Tensoring with $\Q$ gives the $\Q$-vector space $\overline{V}_{k_0} \coloneqq \overline{A}_{k_0} \otimes_\Z \Q$ and the decreasing filtration of subspaces
\begin{equation*}
    \overline{V}_{k_0} = \overline{F}_{k_0}^{(k_0)} \supseteq \overline{F}_{k_0+1}^{(k_0)} \supseteq \cdots \supseteq \overline{F}_n^{(k_0)} \supseteq \cdots, \quad \text{where } \overline{F}_n^{(k_0)} \coloneqq \overline{f}_{n, k_0}(\overline{A}_n) \otimes_\Z \Q,
\end{equation*}
with intersection $\overline{F}_\infty^{(k_0)} \coloneqq \bigcap_{n \ge k_0} \overline{F}_n^{(k_0)}$.

The ideal inclusions $\iota_n \colon C_0(P_n(Z), \cK) \hookrightarrow \overline{\mathfrak{c}}^{\mathrm{red}}(P_n(Z))$ induce the morphism of inverse systems $\iota_{n, *} \colon A_n \to \overline{A}_n$ satisfying $\overline{f}_{n, k_0} \circ \iota_{n, *} = \iota_{k_0, *} \circ f_{n, k_0}$ for all $n \ge k_0$. By naturality of Phillips's Milnor $\varprojlim^1$-sequence \cite[Theorem~3.2]{Phillips1989}, the map $\iota_* \colon \KX^*(X) \to K_*(\overline{\mathfrak{c}}^{\mathrm{red}}(\cP_Z))$ in the coarse Emerson--Meyer exact sequence \eqref{eq:dual_higson_roe_seq} restricts on the $\varprojlim^1$-subgroups to the homomorphism
\begin{equation*}
    \iota_{\lim^1} \colon \varprojlim_{n \in \N}\nolimits^1 K^{*+1}(P_n(Z)) \longrightarrow \varprojlim_{n \in \N}\nolimits^1 K_{*+1}(\overline{\mathfrak{c}}^{\mathrm{red}}(P_n(Z)))
\end{equation*}
induced by $(\iota_{n, *})_{n \in \N}$. To compare the two $\varprojlim^1$-pairings, we need to choose the complement decompositions $(W_m^{(k_0)})_{m > k_0}$ of $V_{k_0}$ and $(\overline{W}_m^{(k_0)})_{m > k_0}$ of $\overline{V}_{k_0}$ compatibly under the $\Q$-linear map
\begin{equation*}
    I_{k_0} \coloneqq \iota_{k_0, *} \otimes \id_\Q \colon V_{k_0} \longrightarrow \overline{V}_{k_0}.
\end{equation*}
The following lemma guarantees that such compatible decompositions always exist.

\begin{lem}[Compatible subspace decompositions]
\label{lem:compatible_subspace_decompositions}
Fix $k_0 \in \N$. For every $n \ge k_0$, the homomorphism $\iota_{k_0, *} \colon A_{k_0} \to \overline{A}_{k_0}$ satisfies
\begin{equation}
\label{eq:pullback_filtration_equality}
    \ker(\iota_{k_0, *}) \subseteq f_{n, k_0}(A_n) \quad \text{and} \quad \iota_{k_0, *}^{-1}\bigl(\overline{f}_{n, k_0}(\overline{A}_n)\bigr) = f_{n, k_0}(A_n).
\end{equation}
Consequently, $\ker(I_{k_0}) \subseteq F_\infty^{(k_0)}$ and $I_{k_0}^{-1}(\overline{F}_n^{(k_0)}) = F_n^{(k_0)}$ for every $n \ge k_0$. Thus, given any decomposition $(W_m^{(k_0)})_{m > k_0}$ of $V_{k_0}$ as in \cref{lem:exhaustive_complement_decomposition}, the map $I_{k_0}$ is injective on $\bigoplus_{m > k_0} W_m^{(k_0)}$ and there exists an exhaustive decomposition $(\overline{W}_m^{(k_0)})_{m > k_0}$ of $\overline{V}_{k_0}$ with $\overline{F}_{n-1}^{(k_0)} = \overline{F}_n^{(k_0)} \oplus \overline{W}_n^{(k_0)}$ and $\overline{V}_{k_0} = \bigl(\bigoplus_{m > k_0} \overline{W}_m^{(k_0)}\bigr) \oplus \overline{F}_\infty^{(k_0)}$ such that
\begin{equation}
\label{eq:compatible_subspaces_inclusion}
    I_{k_0}(W_m^{(k_0)}) \subseteq \overline{W}_m^{(k_0)} \quad \forall m > k_0.
\end{equation}
\end{lem}

\begin{proof}
For each $n \ge k_0$, the inclusion $i_{k_0, n} \colon P_{k_0}(Z) \hookrightarrow P_n(Z)$ is a continuous coarse equivalence and induces a commutative ladder of six-term exact sequences in $K$-theory:
\begin{equation*}
\begin{tikzcd}
    K_{*+2}(\mathfrak{c}^{\mathrm{red}}(P_n(Z))) \arrow[r, "\partial_n"] \arrow[d, "\gamma_{n, *}"', "\cong"] & A_n \arrow[r, "\iota_{n, *}"] \arrow[d, "f_{n, k_0}"] & \overline{A}_n \arrow[r, "\pi_{n, *}"] \arrow[d, "\overline{f}_{n, k_0}"] & K_{*+1}(\mathfrak{c}^{\mathrm{red}}(P_n(Z))) \arrow[d, "\gamma_{n, *}", "\cong"'] \\
    K_{*+2}(\mathfrak{c}^{\mathrm{red}}(P_{k_0}(Z))) \arrow[r, "\partial_{k_0}"] & A_{k_0} \arrow[r, "\iota_{k_0, *}"] & \overline{A}_{k_0} \arrow[r, "\pi_{k_0, *}"] & K_{*+1}(\mathfrak{c}^{\mathrm{red}}(P_{k_0}(Z)))
\end{tikzcd}
\end{equation*}
where the outer vertical maps $\gamma_{n, *}$ are isomorphisms by \cref{prop:functoriality_corona}. Surjectivity of the left map $\gamma_{n, *}$ gives $\ker(\iota_{k_0, *}) = \im(\partial_{k_0}) = f_{n, k_0}(\im(\partial_n)) \subseteq f_{n, k_0}(A_n)$. Next, suppose $v \in A_{k_0}$ satisfies $\iota_{k_0, *}(v) = \overline{f}_{n, k_0}(\bar{a}_n)$ for some $\bar{a}_n \in \overline{A}_n$. Then
\[
	\gamma_{n, *}(\pi_{n, *}(\bar{a}_n)) = \pi_{k_0, *}(\overline{f}_{n, k_0}(\bar{a}_n)) = \pi_{k_0, *}(\iota_{k_0, *}(v)) = 0.
\]
Since the right map $\gamma_{n, *}$ is injective, $\pi_{n, *}(\bar{a}_n) = 0$, so $\bar{a}_n = \iota_{n, *}(a_n)$ for some $a_n \in A_n$. Then $v - f_{n, k_0}(a_n) \in \ker(\iota_{k_0, *}) \subseteq f_{n, k_0}(A_n)$, whence $v \in f_{n, k_0}(A_n)$, proving \eqref{eq:pullback_filtration_equality}.

Tensoring with the flat $\Z$-module $\Q$ yields $\ker(I_{k_0}) \subseteq F_n^{(k_0)}$ and $I_{k_0}^{-1}(\overline{F}_n^{(k_0)}) = F_n^{(k_0)}$ for all $n \ge k_0$. Since $W_n^{(k_0)} \subseteq F_{n-1}^{(k_0)}$ satisfies $W_n^{(k_0)} \cap F_n^{(k_0)} = \{0\}$, we obtain $I_{k_0}(W_n^{(k_0)}) \subseteq \overline{F}_{n-1}^{(k_0)}$ and $I_{k_0}(W_n^{(k_0)}) \cap \overline{F}_n^{(k_0)} = \{0\}$. We may therefore choose $\overline{W}_n^{(k_0)}$ in the exhaustion construction of \cref{lem:exhaustive_complement_decomposition} for $\overline{V}_{k_0}$ to be a complement of $\overline{F}_n^{(k_0)}$ in $\overline{F}_{n-1}^{(k_0)}$ containing $I_{k_0}(W_n^{(k_0)})$.
\end{proof}

Fix compatible decompositions $(W_m^{(k_0)})_{m > k_0}$ and $(\overline{W}_m^{(k_0)})_{m > k_0}$ as in \cref{lem:compatible_subspace_decompositions}. For $s \in \SX_{*+1}(X)$ represented at scale $k_0 \in \N$ by $s_{k_0} \in S_{*+1}(P_{k_0}(Z))$, let $\langle s_{k_0}, \blank \rangle_{\SX, k_0, \Q} \colon \overline{V}_{k_0} \to \Q$ be the $\Q$-linear extension of the structure group pairing $S_{*+1}(P_{k_0}(Z)) \times \overline{A}_{k_0} \to \Z$ from \cref{subsec:three_pairings}. Exactly as in \cref{thm:general_lim1_coarse_pairing}, componentwise evaluation of $\langle s_{k_0}, \blank \rangle_{\SX, k_0, \Q}$ on $\prod_{m > k_0} \overline{W}_m^{(k_0)}$ defines the $\varprojlim^1$-pairing for the coarse structure group:
\begin{align}
\mathclap{
\langle s_{k_0}, \blank \rangle_{\SX, \lim^1} \coloneqq \Bigl(\prod_{m > k_0} \langle s_{k_0}, \blank \rangle_{\SX, k_0, \Q}\Bigr) \circ \overline{\Theta}_{k_0} \circ \overline{\Phi}_{k_0} \circ \overline{\tau}_{0, k_0} \colon \varprojlim_{n \in \N}\nolimits^1 K_{*+1}(\overline{\mathfrak{c}}^{\mathrm{red}}(P_n(Z))) \longrightarrow \frac{\prod_{m \in \N} \Q}{\bigoplus_{m \in \N} \Q}.
}\notag\\
\label{eq:sx_lim1_pairing_def}
\end{align}

\begin{thm}[Compatibility of the $\varprojlim^1$-pairings]
\label{thm:compatibility_of_lim1_pairings}
Let $(X, d)$ be a proper metric space of bounded geometry with a net $Z \subseteq X$, and let $(W_m^{(k_0)})_{m > k_0}$ and $(\overline{W}_m^{(k_0)})_{m > k_0}$ be chosen compatibly as in \cref{lem:compatible_subspace_decompositions}.

Then for every $s \in \SX_{*+1}(X)$ (represented at scale $k_0$ by $s_{k_0} \in S_{*+1}(P_{k_0}(Z))$) and every $[a] \in \varprojlim_{n \in \N}^1 K^{*+1}(P_n(Z))$, we have
\begin{equation}
\label{eq:compatibility_lim1_pairings}
    \langle c(s), [a] \rangle_{\lim^1} = \bigl\langle s_{k_0}, \iota_{\lim^1}([a]) \bigr\rangle_{\SX, \lim^1} \text{ in } \frac{\prod_{m \in \N} \Q}{\bigoplus_{m \in \N} \Q}.
\end{equation}
\end{thm}

\begin{proof}
Because $\overline{f}_{i, k_0} \circ \iota_{i, *} = \iota_{k_0, *} \circ f_{i, k_0}$ for all $i \ge k_0$, the homomorphism $\iota_{k_0, *} \colon A_{k_0} \to \overline{A}_{k_0}$ induces a map $\hat{\iota}_{k_0}$ on the inverse limit quotients such that $\overline{\Phi}_{k_0} \circ \iota_{\lim^1} \circ \tau_{0, k_0} = \hat{\iota}_{k_0} \circ \Phi_{k_0} \circ \tau_{0, k_0}$. Moreover, because $I_{k_0}(W_m^{(k_0)}) \subseteq \overline{W}_m^{(k_0)}$ for all $m > k_0$ by \eqref{eq:compatible_subspaces_inclusion} and $I_{k_0}(F_n^{(k_0)}) \subseteq \overline{F}_n^{(k_0)}$, the following diagram commutes:
\begin{equation*}
\begin{tikzcd}[column sep=large]
    \varprojlim_{n \in \N}\nolimits^1 K^{*+1}(P_n(Z)) \arrow[r, "\Phi_{k_0} \circ \tau_{0, k_0}"] \arrow[d, "\iota_{\lim^1}"'] & \dfrac{\varprojlim_{n > k_0} Q_n^{(k_0)}}{\varprojlim_{n > k_0} C_n^{(k_0)}} \arrow[r, "\Theta_{k_0}"] \arrow[d, "\hat{\iota}_{k_0}"] & \dfrac{\prod_{m > k_0} W_m^{(k_0)}}{\bigoplus_{m > k_0} W_m^{(k_0)}} \arrow[d, "\prod I_{k_0}|_{W_m^{(k_0)}}"] \\
    \varprojlim_{n \in \N}\nolimits^1 K_{*+1}(\overline{\mathfrak{c}}^{\mathrm{red}}(P_n(Z))) \arrow[r, "\overline{\Phi}_{k_0} \circ \overline{\tau}_{0, k_0}"] & \dfrac{\varprojlim_{n > k_0} \overline{Q}_n^{(k_0)}}{\varprojlim_{n > k_0} \overline{C}_n^{(k_0)}} \arrow[r, "\overline{\Theta}_{k_0}"] & \dfrac{\prod_{m > k_0} \overline{W}_m^{(k_0)}}{\bigoplus_{m > k_0} \overline{W}_m^{(k_0)}}
\end{tikzcd}
\end{equation*}
The class $c(s) \in \KX_{*+1}(X)$ is represented at scale $k_0$ by $c(s_{k_0}) \in K_{*+1}(P_{k_0}(Z))$. By the compatibility of the scale-$k_0$ pairings (\cref{thm:duality_pairing}.b) at scale $k_0$, i.e., \cite[Lemma~3.11]{WulffZeidler2025}), we have
\begin{equation*}
    \langle c(s_{k_0}), w_m \rangle_{k_0, \Q} = \langle s_{k_0}, I_{k_0}(w_m) \rangle_{\SX, k_0, \Q}
\end{equation*}
for every $w_m \in W_m^{(k_0)}$ and $m > k_0$. Combining this identity with the commutative diagram above immediately yields \eqref{eq:compatibility_lim1_pairings}.
\end{proof}

\subsection{Extension of the \texorpdfstring{$\varprojlim^1$}{lim1}-pairing to the Roe algebra}
\label{subsec:extension_to_roe_algebra}

We now prove the main result of this section: if a class $[a] \in \varprojlim_{n \in \N}^1 K^{*+1}(P_n(Z)) \subseteq \KX^*(X)$ has a preimage under the coarse co-assembly map $\mu_X^* \colon K_{*+1}(\mathfrak{c}^{\mathrm{red}}(X)) \to \KX^*(X)$---or equivalently, vanishes under the next map $\iota_* \colon \KX^*(X) \to K_*(\overline{\mathfrak{c}}^{\mathrm{red}}(\cP_Z))$ in the coarse Emerson--Meyer exact sequence \eqref{eq:dual_higson_roe_seq}---then the $\varprojlim^1$-pairing with $[a]$ extends from $\KX_{*+1}(X)$ across the coarse assembly map $\mu_X$ to the $K$-theory of the Roe algebra $K_{*+1}(C^*(X))$.

\begin{thm}
\label{thm:extension_of_lim1_pairing_to_roe}
Let $(X, d)$ be a proper metric space of bounded geometry with net $Z \subseteq X$, and fix a compatible system of subspace decompositions $(W_m^{(k_0)})_{m > k_0}$ as in the \cref{lem:exhaustive_complement_decomposition}. Suppose $[a] \in \varprojlim_{n \in \N}^1 K^{*+1}(P_n(Z)) \subseteq \KX^*(X)$ lies in $\ker\bigl(\iota_* \colon \KX^*(X) \to K_*(\overline{\mathfrak{c}}^{\mathrm{red}}(\cP_Z))\bigr)$.
\begin{enumerate}
    \item The homomorphism $\langle \blank, [a] \rangle_{\lim^1} \colon \KX_{*+1}(X) \to \prod_{m \in \N} \Q / \bigoplus_{m \in \N} \Q$ vanishes identically on $\im\bigl(c \colon \SX_{*+1}(X) \to \KX_{*+1}(X)\bigr) = \ker(\mu_X)$.
    \item There exists a group homomorphism
    \begin{equation*}
        \varphi_{[a]} \colon K_{*+1}(C^*(X)) \longrightarrow \frac{\prod_{m \in \N} \Q}{\bigoplus_{m \in \N} \Q}
    \end{equation*}
    extending the $\varprojlim^1$-pairing with $[a]$ across the coarse assembly map $\mu_X \colon \KX_{*+1}(X) \to K_{*+1}(C^*(X))$, in the sense that
    \begin{equation}
    \label{eq:extended_roe_lim1_pairing}
        \varphi_{[a]}\bigl(\mu_X(x)\bigr) = \langle x, [a] \rangle_{\lim^1} \quad \forall x \in \KX_{*+1}(X).
    \end{equation}
    Moreover, $\varphi_{[a]}$ is uniquely determined on $\im(\mu_X) \subseteq K_{*+1}(C^*(X))$ (and is unique on all of $K_{*+1}(C^*(X))$ whenever $\mu_X$ is rationally surjective).
\end{enumerate}
\end{thm}

\begin{proof}
By the naturality of the Milnor $\varprojlim^1$-sequences \eqref{eq:milnor_seq_coarse_k} and \eqref{eq:milnor_seq_higson_comp}, we have a commutative diagram with injective vertical arrows:
\begin{equation*}
\begin{tikzcd}
    \varprojlim_{n \in \N}\nolimits^1 K^{*+1}(P_n(Z)) \arrow[r, "\iota_{\lim^1}"] \arrow[d, hook] & \varprojlim_{n \in \N}\nolimits^1 K_{*+1}(\overline{\mathfrak{c}}^{\mathrm{red}}(P_n(Z))) \arrow[d, hook] \\
    \KX^*(X) \arrow[r, "\iota_*"] & K_*(\overline{\mathfrak{c}}^{\mathrm{red}}(\cP_Z))
\end{tikzcd}
\end{equation*}
Since $\iota_*([a]) = 0$ in $K_*(\overline{\mathfrak{c}}^{\mathrm{red}}(\cP_Z))$ and the right vertical arrow is injective, it follows that
\begin{equation*}
    \iota_{\lim^1}([a]) = 0 \quad \text{in } \varprojlim_{n \in \N}\nolimits^1 K_{*+1}(\overline{\mathfrak{c}}^{\mathrm{red}}(P_n(Z))).
\end{equation*}
Let $s \in \SX_{*+1}(X)$ and choose a scale $k_0 \in \N$ at which $s$ is represented by $s_{k_0} \in S_{*+1}(P_{k_0}(Z))$. Choosing a compatible decomposition $(\overline{W}_m^{(k_0)})_{m > k_0}$ of $\overline{V}_{k_0}$ via \cref{lem:compatible_subspace_decompositions} and applying \cref{thm:compatibility_of_lim1_pairings} yields
\begin{equation*}
    \langle c(s), [a] \rangle_{\lim^1} = \bigl\langle s_{k_0}, \iota_{\lim^1}([a]) \bigr\rangle_{\SX, \lim^1} = \langle s_{k_0}, 0 \rangle_{\SX, \lim^1} = 0,
\end{equation*}
which proves part a).

To prove part b), set $\cQ \coloneqq \bigl(\prod_{m \in \N} \Q\bigr) / \bigl(\bigoplus_{m \in \N} \Q\bigr)$. Because $\cQ$ is a $\Q$-vector space, it is a divisible abelian group and hence an injective $\Z$-module. Consequently, the contravariant functor $\operatorname{Hom}_\Z(\blank, \cQ)$ is exact on the category of abelian groups. Applying $\operatorname{Hom}_\Z(\blank, \cQ)$ to the segment
\begin{equation*}
    \SX_{*+1}(X) \stackrel{c}{\longrightarrow} \KX_{*+1}(X) \stackrel{\mu_X}{\longrightarrow} K_{*+1}(C^*(X))
\end{equation*}
of the coarse Higson--Roe exact sequence \eqref{eq:coarse_higson_roe_seq} produces the exact sequence
\begin{equation*}
    \operatorname{Hom}_\Z\bigl(K_{*+1}(C^*(X)), \cQ\bigr) \stackrel{\mu_X^*}{\longrightarrow} \operatorname{Hom}_\Z\bigl(\KX_{*+1}(X), \cQ\bigr) \stackrel{c^*}{\longrightarrow} \operatorname{Hom}_\Z\bigl(\SX_{*+1}(X), \cQ\bigr).
\end{equation*}
By part a), the homomorphism $\langle \blank, [a] \rangle_{\lim^1} \in \operatorname{Hom}_\Z(\KX_{*+1}(X), \cQ)$ satisfies
\[
	c^*\bigl(\langle \blank, [a] \rangle_{\lim^1}\bigr) = \langle c(\blank), [a] \rangle_{\lim^1} = 0.
\]
By exactness, there exists $\varphi_{[a]} \in \operatorname{Hom}_\Z(K_{*+1}(C^*(X)), \cQ)$ such that $\mu_X^*(\varphi_{[a]}) = \langle \blank, [a] \rangle_{\lim^1}$, which is precisely \eqref{eq:extended_roe_lim1_pairing}. Finally, two extensions differ by a homomorphism vanishing on $\im(\mu_X)$, and since $\cQ$ is torsion-free, any homomorphism into $\cQ$ vanishing on $\im(\mu_X)$ also vanishes on the rational saturation of $\im(\mu_X)$.
\end{proof}

\begin{rem}[Non-constructiveness and exhaustion of $\operatorname{Hom}_\Z(K_{*+1}(C^*(X)), \cQ)$]
\label{rem:non_constructive_hom_extension}
Note that \cref{thm:extension_of_lim1_pairing_to_roe}.b) produces the extended functional
\[
	\varphi_{[a]} \colon K_{*+1}(C^*(X)) \to \cQ = \prod_{m \in \N} \Q / \bigoplus_{m \in \N} \Q
\]
non-constructively by lifting $\langle \blank, [a] \rangle_{\lim^1}$ along the exact $\operatorname{Hom}_\Z(\blank, \cQ)$-sequence, rather than constructing a direct operator-algebraic pairing on $K_{*+1}(C^*(X))$ from a chosen preimage $y \in K_{*+1}(\mathfrak{c}^{\mathrm{red}}(X))$ of $[a]$ under $\mu_X^*$. In particular, when $\mu_X$ is not rationally surjective, the extension $\varphi_{[a]}$ is not unique, and it is not known in general how much of the group $\operatorname{Hom}_\Z(K_{*+1}(C^*(X)), \cQ)$ is exhausted by functionals arising from $\varprojlim^1$-pairings. We will return to this issue in \cref{sec:higson_counterexample_analysis}, where we analyze Higson's surjectivity counterexample and encounter an explicit functional ($\tau_1$, or equivalently the difference $\tau_0 - \tau_1$) that does not arise from a $\varprojlim^1$-pairing.
\end{rem}

\begin{ex}[Non-degenerate Roe algebra $\varprojlim^1$-pairing on expanding circles]
\label{ex:expanding_circles_roe_extension}
Let $X = \bigsqcup_{m=1}^\infty S_m$ be the coarse disjoint union of expanding discretized circles from the \cref{ex:expanding_circles_intro}. By the \cref{prop:circles_assembly_coassembly_iso}, both $\mu_X^* \colon K_1(\mathfrak{c}^{\mathrm{red}}(X)) \to \KX^0(X) = \varprojlim_{n \in \N}^1 K^1(P_n(X))$ and $\mu_X \colon \KX_1(X) \to K_1(C^*(X))$ are isomorphisms. Hence, every class $y \in K_1(\mathfrak{c}^{\mathrm{red}}(X))$ maps under $\mu_X^*$ to an element $[a] \coloneqq \mu_X^*(y) \in \varprojlim_{n \in \N}^1 K^1(P_n(X))$ satisfying $\iota_*([a]) = \iota_*(\mu_X^*(y)) = 0$, and \cref{thm:extension_of_lim1_pairing_to_roe} yields a unique, canonical bilinear pairing
\begin{equation*}
    \langle \blank, \blank \rangle_{\lim^1} \colon K_1(C^*(X)) \times K_1(\mathfrak{c}^{\mathrm{red}}(X)) \longrightarrow \frac{\prod_{m \in \N} \Q}{\bigoplus_{m \in \N} \Q}, \quad \langle \mu_X(x), y \rangle_{\lim^1} \coloneqq \langle x, \mu_X^*(y) \rangle_{\lim^1},
\end{equation*}
which is non-degenerate on $(K_1(C^*(X)) \otimes_\Z \Q) \times (K_1(\mathfrak{c}^{\mathrm{red}}(X)) \otimes_\Z \Q)$ by \cref{ex:expanding_circles_general_pairing_revisited}, even though the classical Emerson--Meyer pairing $\langle \blank, \blank \rangle \colon K_1(C^*(X)) \times K_1(\mathfrak{c}^{\mathrm{red}}(X)) \to \Z$ is identically zero by \cref{prop:box_space_pairing_vanishes}.
\end{ex}

\section{Counterexample to the rational surjectivity of the coarse co-assembly map}
\label{sec:counterexample_coassembly}

In \cite{OpenAI2026}, a uniformly discrete metric space $X$ of bounded geometry was constructed for which the coarse Baum--Connes assembly map $\mu_X \colon \KX_1(X) \to K_1(C^*(X))$ fails to be rationally injective. We dualize that construction using the $\varprojlim^1$-pairings of \cref{sec:lim1_coarse_pairing} and show that on the same space $X$, the coarse co-assembly map $\mu_X^* \colon K_1(\mathfrak{c}^{\mathrm{red}}(X)) \to \KX^0(X)$ fails to be rationally surjective.

\subsection{Recapitulation of the spaces \texorpdfstring{$B$}{B}, \texorpdfstring{$D$}{D}, and \texorpdfstring{$X$}{X}}
\label{subsec:recap_openai_construction}

We briefly recall the geometric setup of \cite[Sections~3--6]{OpenAI2026}.
\begin{enumerate}
    \item \emph{The base discs $D$ and boundary circles $B$:} For each integer $j \ge 2$, let
    \[
    	D_j \coloneqq \{(a, b) \in \Z^2 \colon \rho(a,b) \coloneqq \max(\lvert a \rvert, \lvert b \rvert, \lvert a+b \rvert) \le j\}
    \]
be the finite disc of radius $j$ in the triangular lattice, equipped with its shortest-path graph metric $d_{D_j}$. Its boundary
\[
	C_j \coloneqq \{u \in D_j \colon \rho(u) = j\}
\]
is a cycle of length $6j$, which is equipped in $B$ with its intrinsic cycle metric $d_{C_j}$. The depth of a vertex $u \in D_j$ from the boundary is $k_j(u) \coloneqq j - \rho(u) \in \{0, \dots, j\}$.
    \item \emph{The congruence fiber graphs $X_j$:} Let $\Gamma \coloneqq \mathrm{SL}_3(\Z)$ with the finite symmetric generating set $S \coloneqq \{I \pm E_{ab} \colon 1 \le a \neq b \le 3\}$, and set $Q_0 \coloneqq \{1\}$ and $Q_k \coloneqq \mathrm{SL}_3(\Z / 2^k \Z)$ for $k \ge 1$.
Above each vertex $u \in D_j$ of depth $k = k_j(u)$, place the finite fiber $F_u \coloneqq \{u\} \times Q_k$. Within $F_u$, vertices $(u, q)$ and $(u, sq)$ (for $s \in S$) are joined by vertical Cayley edges. Along oriented base edges $(u, v)$ of $D_j$, fibers are connected by reduction modulo $2^k$ and right multiplication by powers $g_k^{a(u,v)}$ of a compatible 2-adic diagonal element $g_k \in Q_k$, where $a(u,v) \in \{-1, 0, 1\}$ is a signed ray-crossing cocycle of winding number $1$ around the origin. The resulting finite graph
\[
	X_j = \bigsqcup_{u \in D_j} F_u
\]
has uniformly bounded degree $\le \lvert S \rvert + 6 \cdot 2^9$. Since $k_j(u) = 0$ on $C_j$, the boundary fibers are singletons $F_u = \{(u, 1)\}$ for all $u \in C_j$.
    \item \emph{The separated unions $B$, $D$, and $X$:} Fixing basepoints $b_j \in C_j$, the spaces
    \begin{equation*}
        B \coloneqq \bigsqcup_{j \ge 2} C_j, \quad D \coloneqq \bigsqcup_{j \ge 2} D_j, \quad \text{and} \quad X \coloneqq \bigsqcup_{j \ge 2} X_j = \bigsqcup_{u \in D} F_u
    \end{equation*}
    are formed by joining the basepoints of successive components $j$ and $j+1$ by an auxiliary edge of length $M_j \coloneqq 100 + j^2$ (using $(b_j, 1)$ in $X_j$). Thus $B$, $D$, and $X$ are uniformly discrete proper metric spaces of bounded geometry, and the canonical maps
    \begin{equation}\label{eq_maps_e_i}
        e \colon B \hookrightarrow D, \quad u \longmapsto u, \qquad \text{and} \qquad i \colon B \hookrightarrow X, \quad u \longmapsto (u, 1),
    \end{equation}
    are proper $1$-Lipschitz coarse inclusions.
\end{enumerate}

At Rips scale $r = 1$, we have $M_j > 1$ for all $j \ge 2$, so $P_1(B) = \bigsqcup_{j \ge 2} C_j$ is the topological disjoint union of the circles $C_j$, and $P_1(X) = \bigsqcup_{j \ge 2} P_1(X_j)$. Let
\[
	\beta_1 \coloneqq ([C_j])_{j \ge 2} \in K_1(P_1(B)) \cong \prod_{j \ge 2} \Z
\]
be the family of fundamental classes, with direct-limit image $\beta \coloneqq [\beta_1] \in \KX_1(B)$, and we set $\alpha_r \coloneqq (i_r)_*(\beta_1) \in K_1(P_r(X))$ and $\alpha \coloneqq i_*(\beta) \in \KX_1(X)$. The main results of \cite[Sections~4--6]{OpenAI2026} are summarized as follows:
\begin{itemize}
    \item \emph{Small-loop cocycles (\cite[Proposition~4.1]{OpenAI2026}):} For every integer scale $r \ge 1$, there exists a threshold $J(3r) \ge 2$ such that for every $j \ge J(3r)$ with $M_{j-1} > r$, the Rips complex $P_r(X_j)$ is a finite clopen component of $P_r(X)$ supporting a unitary class $[f_{r, j}] \in K^1(P_r(X_j)) \subseteq K^1(P_r(X))$ whose pullback to $C_j \subseteq P_1(B)$ has winding number $1$, i.e.,
    \begin{equation}
    \label{eq:winding_one_test}
        \bigl\langle (i_r)_*([C_j]), [f_{r, j}] \bigr\rangle_r = \bigl\langle [C_j], i_r^*([f_{r, j}]) \bigr\rangle_1 = 1.
    \end{equation}
    In particular, $\alpha$ has infinite order in $\KX_1(X)$.
    \item \emph{Vanishing in $D$ (\cite[Section~6]{OpenAI2026}):} The inclusion $e_1 \colon P_1(B) = \bigsqcup_{j \ge 2} C_j \to P_1(D)$ factors through the topological disjoint union $W = \bigsqcup_{j \ge 2} W_j$ of the contractible filled triangulated discs $W_j$ underlying $D_j$, where $K_1(W) = \prod_{j \ge 2} K_1(W_j) = 0$. Therefore $(e_1)_*(\beta_1) = 0$ in $K_1(P_1(D))$ and $e_*(\beta) = 0$ in $\KX_1(D)$.
    \item \emph{Roe-algebra transfer (\cite[Section~5]{OpenAI2026}):} For $u \in D$, let
    \[
    	\xi_u \coloneqq \lvert F_u \rvert^{-1/2} \sum_{x \in F_u} \delta_x \in \ell^2(F_u)
    \]
    be the normalized constant vector, and define the isometry $V \colon \ell^2(D) \otimes W \to \ell^2(X) \otimes W$ by $V(\delta_u \otimes w) \coloneqq \xi_u \otimes w$. Conjugation by $V$ defines a $\ast$-homomorphism
	\begin{equation}\label{eq_ghost_Roe}
  	  \Phi \coloneqq \Ad V \colon C^*(D) \to C^*(X)
	\end{equation}
with $\Phi \circ e_{\mathrm{Roe}} = i_{\mathrm{Roe}}$ on $C^*(B)$, implying $\mu_X(\alpha) = \Phi_*\bigl(\mu_D(e_*(\beta))\bigr) = 0$ in $K_1(C^*(X))$.
\end{itemize}

\subsection{A dual ghost homomorphism on the stable Higson corona}
\label{subsec:dual_ghost_homomorphism}

Although there exists no coarse map $D \to X$, we now show that the fiber-averaging mechanism of \cite[Proposition~5.1]{OpenAI2026} dually induces a $\ast$-homomorphism $\Psi^* \colon \mathfrak{c}^{\mathrm{red}}(X) \to \mathfrak{c}^{\mathrm{red}}(D)$ on the reduced stable Higson coronas. On the level of compactifications, fiberwise averaging is only a completely positive contraction $\overline{\mathfrak{c}}^{\mathrm{red}}(X) \to \overline{\mathfrak{c}}^{\mathrm{red}}(D)$ and is not multiplicative on $\overline{\mathfrak{c}}^{\mathrm{red}}(X)$, but it becomes multiplicative modulo $C_0(D, \cK)$ thanks to Property~(T).

\begin{prop}[Corona transfer through finite fibers]
\label{prop:corona_transfer_criterion}
Let $D$ and $X$ be countable and uniformly discrete metric spaces of bounded geometry, and let $X = \bigsqcup_{u \in D} F_u$ be a partition into non-empty finite sets. For each $u \in D$, let $V_u \colon \C \to \ell^2(F_u) \subset \ell^2(X)$ be the isometry
\[
	1 \mapsto \xi_u \coloneqq \lvert F_u \rvert^{-1/2} \sum_{x \in F_u} \delta_x,
\]
let $P_u \coloneqq V_u V_u^* = \lvert \xi_u \rangle\langle \xi_u \rvert$, and let $P \coloneqq \bigoplus_{u \in D} P_u \in \cB(\ell^2(X))$. As in \cite[Proposition~5.1]{OpenAI2026}, assume:
\begin{enumerate}
    \item $P$ is an operator-norm limit of finite-propagation contractions $P_n$ on $\ell^2(X)$;
    \item for every $R < \infty$ exists $s_R < \infty$ such that whenever $d_D(u, v) \le R$, there is a contraction $O_{uv} \colon \ell^2(F_v) \to \ell^2(F_u)$ of propagation $\le s_R$ (with respect to $d_X$) satisfying $O_{uv} \xi_v = \xi_u$.
\end{enumerate}
Then the fiber-averaging linear map $\cA \colon \overline{\mathfrak{c}}^{\mathrm{red}}(X) \to \ell^\infty(D, \cB(V))$ defined by
\begin{equation}
\label{eq:fiber_averaging_formula}
    \cA(f)(u) \coloneqq \frac{1}{\lvert F_u \rvert} \sum_{x \in F_u} f(x) = (V_u^* \otimes \id_V) M_f (V_u \otimes \id_V)\colon \IC \otimes V \to \IC \otimes V \quad (\text{for }u \in D)
\end{equation}
maps $\overline{\mathfrak{c}}^{\mathrm{red}}(X)$ into $\overline{\mathfrak{c}}^{\mathrm{red}}(D)$, maps $C_0(X, \cK)$ into $C_0(D, \cK)$, and satisfies
\begin{equation}
\label{eq:averaging_almost_multiplicative}
    \cA(fg) - \cA(f)\cA(g) \in C_0(D, \cK) \quad \forall f, g \in \overline{\mathfrak{c}}^{\mathrm{red}}(X).
\end{equation}
Consequently, $\cA$ descends to a well-defined $\ast$-homomorphism
\begin{equation}\label{eq_ghost_Higson}
    \Psi^* \colon \mathfrak{c}^{\mathrm{red}}(X) \longrightarrow \mathfrak{c}^{\mathrm{red}}(D), \quad [f] \longmapsto [\cA(f)].
\end{equation}
\end{prop}

\begin{proof}
Let $f \in \overline{\mathfrak{c}}^{\mathrm{red}}(X)$. Clearly $\lVert \cA(f) \rVert_\infty \le \lVert f \rVert_\infty$. For $x_0 \in X$, we have $f(x) - f(x_0) \in \cK(V)$ for all $x \in X$, so
\[
	\cA(f)(u) - f(x_0) = \lvert F_u \rvert^{-1} \sum_{x \in F_u} (f(x) - f(x_0)) \in \cK(V)
\]
for every $u \in D$, and hence $\cA(f)(u) - \cA(f)(v) \in \cK(V)$ for all $u, v \in D$. Moreover, because the fibers $(F_u)_{u \in D}$ are pairwise disjoint, for any finite subset $K \subseteq X$ we get that the set $K_D \coloneqq \{u \in D \colon F_u \cap K \neq \emptyset\}$ is finite. Thus $\cA(C_0(X, \cK)) \subseteq C_0(D, \cK)$.

To check that $\cA(f)$ has vanishing variation on $D$, fix an $R > 0$ and let $u, v \in D$ satisfy $d_D(u, v) \le R$. By hypothesis b), there is a contraction $O_{uv} \colon \ell^2(F_v) \to \ell^2(F_u)$ of propagation at most $s_R$ in $X$ such that $O_{uv} \xi_v = \xi_u$, i.e., $O_{uv} V_v = V_u$. Since $\lVert O_{uv}^* \xi_u \rVert \le \lVert O_{uv}^* \rVert \lVert \xi_u \rVert \le 1$ and $\langle O_{uv}^* \xi_u, \xi_v \rangle = \langle \xi_u, O_{uv} \xi_v \rangle = 1$, equality in the Cauchy--Schwarz inequality forces $O_{uv}^* \xi_u = \xi_v$, which gives $V_u^* O_{uv} = V_v^*$. Therefore,
\begin{align*}
    \cA(f)&(u) - \cA(f)(v) \\
    &= (V_u^* \otimes \id_V) M_f (O_{uv} \otimes \id_V)(V_v \otimes \id_V) - (V_u^* \otimes \id_V)(O_{uv} \otimes \id_V) M_f (V_v \otimes \id_V) \\
    &= (V_u^* \otimes \id_V) \bigl[ M_f, O_{uv} \otimes \id_V \bigr] (V_v \otimes \id_V).
\end{align*}
Since $\operatorname{prop}(O_{uv}) \le s_R$ and $\lVert O_{uv} \rVert \le 1$, Schur's test on the bounded-geometry space $X$ yields
\begin{equation*}
    \lVert \cA(f)(u) - \cA(f)(v) \rVert_{\cB(V)} \le \bigl\lVert \bigl[ M_f, O_{uv} \otimes \id_V \bigr] \bigr\rVert \le N_X(s_R) \sup_{x \in F_u} (\Var_{s_R} f)(x).
\end{equation*}
Because $\Var_{s_R} f$ vanishes at infinity on $X$ and $F_u$ leaves every finite subset of $X$ as $u \to \infty$ in $D$, we conclude that $(\Var_R \cA(f))(u) \to 0$ as $u \to \infty$. Thus $\cA(f) \in \overline{\mathfrak{c}}^{\mathrm{red}}(D)$.

Finally, to prove \eqref{eq:averaging_almost_multiplicative}, let $f, g \in \overline{\mathfrak{c}}^{\mathrm{red}}(X)$. For each $u \in D$, we have $f(x) - \cA(f)(u) \in \cK(V)$ for all $x \in F_u$, so $\cA(fg)(u) - \cA(f)(u)\cA(g)(u) = \lvert F_u \rvert^{-1} \sum_{x \in F_u} (f(x) - \cA(f)(u)) g(x) \in \cK(V)$. Using $V_u V_u^* = P_u$ and $V_u^* (1 - P) = 0$, we rewrite this difference as
\begin{align}
    \cA(fg)(u) - \cA(f)(u)\cA(g)(u) &= (V_u^* \otimes \id_V) M_f \bigl(\id_{\ell^2(X) \otimes V} - P \otimes \id_V\bigr) M_g (V_u \otimes \id_V) \nonumber \\
    &= -(V_u^* \otimes \id_V) \bigl[ M_f, P \otimes \id_V \bigr] M_g (V_u \otimes \id_V). \label{eq:commutator_mult_defect}
\end{align}
Let $\varepsilon > 0$. By hypothesis a), we choose $n \in \N$ with $\lVert P - P_n \rVert < \varepsilon / (4(\lVert f \rVert_\infty + 1)(\lVert g \rVert_\infty + 1))$, where $P_n$ is a contraction on $\ell^2(X)$ of finite propagation $d_n < \infty$. By Schur's test, for every $u \in D$, we get
\begin{equation*}
    \bigl\lVert (V_u^* \otimes \id_V) \bigl[ M_f, P_n \otimes \id_V \bigr] \bigr\rVert \le N_X(d_n) \sup_{x \in F_u} (\Var_{d_n} f)(x) \xrightarrow{u \to \infty} 0.
\end{equation*}
Combining this with \eqref{eq:commutator_mult_defect} shows that $\lVert \cA(fg)(u) - \cA(f)(u)\cA(g)(u) \rVert < \varepsilon$ for all $u$ outside a finite subset of $D$, establishing \eqref{eq:averaging_almost_multiplicative}.
\end{proof}

\begin{rem}[Ghost morphisms and rigidity of Roe algebras and coronas]
\label{rem:rigidity_ghost_morphisms}
The homomorphisms $\Phi \colon C^*(D) \to C^*(X)$ in \eqref{eq_ghost_Roe} and $\Psi^* \colon \mathfrak{c}^{\mathrm{red}}(X) \to \mathfrak{c}^{\mathrm{red}}(D)$ constructed above are genuine ``ghost morphisms'' between coarse $C^*$-algebras that do not arise from any coarse map $D \to X$. It is instructive to contrast their existence with the extensive literature on rigidity of coarse $C^*$-algebras.

For \emph{isomorphisms} of uniform Roe algebras $C^*_u(X) \cong C^*_u(Y)$ of bounded-geometry metric spaces, the rigidity problem---originally posed and solved under geometric assumptions by {\v{S}}pakula and Willett \cite{SpakulaWillett2013Rigidity} and advanced in \cite{BragaFarah2021,BragaFarahVignati2022}---was completely resolved in the affirmative by Baudier, Braga, Farah, Khukhro, Vignati, and Willett \cite{BaudierEtAl2022}: an isomorphism $C^*_u(X) \cong C^*_u(Y)$ always implies that $X$ and $Y$ are coarsely equivalent to each other (for ordinary Roe algebras $C^*(X)$, rigidity is known in the absence of ghostly measured asymptotic expanders \cite{LiSpakulaZhang2022}, while the general case remains open). By contrast, non-surjective \emph{embeddings} $C^*_u(X) \hookrightarrow C^*_u(Y)$ or $C^*(X) \hookrightarrow C^*(Y)$ need not be induced by coarse maps---indeed, embeddings of uniform Roe algebras were studied systematically in \cite{BragaFarahVignati2020}, and $\Phi$ is an explicit example where Property~(T) produces a spatial embedding $C^*(D) \hookrightarrow C^*(X)$ that is not induced by a coarse map $D \to X$.

A similarly rich phenomenon occurs for \emph{corona} algebras (quotients modulo compact operators), where rigidity even for isomorphisms becomes sensitive to set-theoretic axioms. Braga, Farah, and Vignati \cite{BragaFarahVignati2021} have initiated the study of uniform Roe coronas $C^*_u(X) / \cK(\ell^2(X))$ and showed that assuming suitable set-theoretic forcing axioms (such as $\mathrm{OCA}$ and $\mathrm{MA}_{\aleph_1}$), isomorphisms between uniform Roe coronas are induced by coarse equivalences, whereas under the Continuum Hypothesis ($\mathrm{CH}$) rigidity can fail. Analogously, for the (unstable) Higson corona $C(\partial_\eta X)$, Vignati \cite{Vignati2025} has established rigidity under $\mathrm{OCA}$ and $\mathrm{MA}_{\aleph_1}$ while noting that under $\mathrm{CH}$ there can exist continuums of mutually non-coarsely equivalent spaces of asymptotic dimension one with homeomorphic Higson coronas. Notice that our ghost homomorphism $\Psi^* \colon \mathfrak{c}^{\mathrm{red}}(X) \to \mathfrak{c}^{\mathrm{red}}(D)$ (which also restricts to $C(\partial_\eta X) \to C(\partial_\eta D)$) is constructed entirely within $\mathrm{ZFC}$, showing that non-geometric homomorphisms between Higson coronas and stable Higson coronas arise naturally from Property~(T) fiber averaging.
\end{rem}

We next record compatibility of the ghost homomorphisms $\Phi = \Ad V \colon C^*(D) \to C^*(X)$ from \eqref{eq_ghost_Roe} and $\Psi^* \colon \mathfrak{c}^{\mathrm{red}}(X) \to \mathfrak{c}^{\mathrm{red}}(D)$ in \eqref{eq_ghost_Higson} with the boundary inclusions and with both the classical and $\varprojlim^1$-pairings.

\begin{prop}[Compatibility of the ghost homomorphisms]
\label{prop:ghost_maps_compatibility}
For the spaces $B$, $D$, $X$ of \cref{subsec:recap_openai_construction}, the ghost homomorphisms $\Phi \colon C^*(D) \to C^*(X)$ and $\Psi^* \colon \mathfrak{c}^{\mathrm{red}}(X) \to \mathfrak{c}^{\mathrm{red}}(D)$ satisfy the following properties:
\begin{enumerate}
    \item \emph{(Boundary restriction):} We have, for the maps $e$ and $i$ in \eqref{eq_maps_e_i},
    \[
    	e^* \circ \Psi^* = i^* \colon \mathfrak{c}^{\mathrm{red}}(X) \to \mathfrak{c}^{\mathrm{red}}(B),
    \]
    dual to $\Phi \circ e_{\mathrm{Roe}} = i_{\mathrm{Roe}} \colon C^*(B) \to C^*(X)$.
    \item \emph{(Adjointness for the classical pairing):} For all $a \in K_*(C^*(D))$ and $y \in K_{*+1}(\mathfrak{c}^{\mathrm{red}}(X))$, the pairing \eqref{eq:roe_corona_pairing} satisfies
    \begin{equation}
    \label{eq:ghost_classical_adjointness}
        \langle \Phi_*(a), y \rangle_X = \langle a, \Psi^*(y) \rangle_D.
    \end{equation}
    \item \emph{(Compatibility with the extended $\varprojlim^1$-pairings):} Let $y \in K_1(\mathfrak{c}^{\mathrm{red}}(X))$ satisfy
    \begin{align*}
    \mu_X^*(y) & \in {\varprojlim_{n \in \N}}^1 K^1(P_n(X)) \subseteq \KX^0(X) \text{ and}\\
    \mu_D^*(\Psi^*(y)) & \in {\varprojlim_{n \in \N}}^1 K^1(P_n(D)) \subseteq \KX^0(D),
    \end{align*}
    and $\varphi^X_{\mu_X^*(y)}$, $\varphi^D_{\mu_D^*(\Psi^*(y))}$ be the extended Roe-algebra $\varprojlim^1$-pairings from \cref{thm:extension_of_lim1_pairing_to_roe}.
    
    Then for all $x_B \in \KX_1(B)$ and $a_D \coloneqq (e_{\mathrm{Roe}})_*(\mu_B(x_B)) \in K_1(C^*(D))$ (where subspace decompositions on $B$, $D$, and $X$ are chosen compatibly under $i^*$ and $e^*$), we have
    \begin{equation}
    \label{eq:ghost_lim1_compatibility}
        \varphi^X_{\mu_X^*(y)}\bigl(\Phi_*(a_D)\bigr) = \bigl\langle x_B, i^*(\mu_X^*(y)) \bigr\rangle_{\lim^1, B} = \varphi^D_{\mu_D^*(\Psi^*(y))}(a_D).
    \end{equation}
\end{enumerate}
\end{prop}

\begin{proof}
a) For every $u \in B \subseteq D$, the fiber $F_u = \{(u, 1)\}$ is a singleton, so
\[
	\cA(f)(u) = f(u, 1) = (i^* f)(u)
\]
for all $f \in \overline{\mathfrak{c}}^{\mathrm{red}}(X)$, giving $e^* \circ \Psi^* = i^*$.

b) Set $\hat{V} \coloneqq V \otimes \id_V \colon \cH_D \otimes V \to \cH_X \otimes V$, where $V$ is the isometry used to define $\Phi$ in \eqref{eq_ghost_Roe}. For any $T \in C^*(D)$ and any $f \in \overline{\mathfrak{c}}^{\mathrm{red}}(X)$, we then have $\Phi(T) \otimes \id_V = \hat{V}(T \otimes \id_V)\hat{V}^*$, $(\Phi(T) \otimes \id_V)\hat{V}\hat{V}^* = \Phi(T) \otimes \id_V$, and $M_{\cA(f)} = \hat{V}^* M_f \hat{V}$. Hence,
\begin{align*}
    \hat{V}(T \otimes \id_V) M_{\cA(f)} \hat{V}^* &= (\Phi(T) \otimes \id_V) M_f \hat{V} \hat{V}^* \\
    &= (\Phi(T) \otimes \id_V) M_f + (\Phi(T) \otimes \id_V) M_f (\hat{V} \hat{V}^* - \id_{\cH_X \otimes V}) \\
    &= (\Phi(T) \otimes \id_V) M_f + \bigl[ \Phi(T) \otimes \id_V, M_f \bigr] (\hat{V} \hat{V}^* - \id_{\cH_X \otimes V}),
\end{align*}
where the last equality uses $(\Phi(T) \otimes \id_V)(\hat{V} \hat{V}^* - \id_{\cH_X \otimes V}) = 0$.
Since $\Phi(T) \in C^*(X)$ and $f \in \overline{\mathfrak{c}}^{\mathrm{red}}(X)$, the commutator $[\Phi(T) \otimes \id_V, M_f]$ lies in $\cK(\cH_X \otimes V)$. Thus $\hat{V}(T \otimes \id_V)M_{\cA(f)}\hat{V}^*$ and $(\Phi(T) \otimes \id_V)M_f$ agree modulo $\cK(\cH_X \otimes V)$. Because conjugation by the isometry $\hat{V}$ preserves the Fredholm index, \eqref{eq:ghost_classical_adjointness} follows.

c) Since $\Phi \circ e_{\mathrm{Roe}} = i_{\mathrm{Roe}}$ and $e^* \circ \Psi^* = i^*$, naturality of $\mu$, $\mu^*$, and the $\varprojlim^1$-pairing under the genuine coarse maps $i \colon B \hookrightarrow X$ and $e \colon B \hookrightarrow D$ together with \eqref{eq:extended_roe_lim1_pairing} gives
\begin{align*}
    &\varphi^X_{\mu_X^*(y)}\bigl(\Phi_*(a_D)\bigr)\\
    &\quad= \varphi^X_{\mu_X^*(y)}\bigl(\mu_X(i_*(x_B))\bigr) = \bigl\langle i_*(x_B), \mu_X^*(y) \bigr\rangle_{\lim^1, X} = \bigl\langle x_B, i^*(\mu_X^*(y)) \bigr\rangle_{\lim^1, B} \\
    &\quad= \bigl\langle x_B, \mu_B^*(i^*(y)) \bigr\rangle_{\lim^1, B} = \bigl\langle x_B, \mu_B^*(e^*(\Psi^*(y))) \bigr\rangle_{\lim^1, B} = \bigl\langle x_B, e^*(\mu_D^*(\Psi^*(y))) \bigr\rangle_{\lim^1, B} \\
    &\quad= \bigl\langle e_*(x_B), \mu_D^*(\Psi^*(y)) \bigr\rangle_{\lim^1, D} = \varphi^D_{\mu_D^*(\Psi^*(y))}\bigl(\mu_D(e_*(x_B))\bigr) = \varphi^D_{\mu_D^*(\Psi^*(y))}(a_D). \qedhere
\end{align*}
\end{proof}

\subsection{Non-surjectivity of the coarse co-assembly map}
\label{subsec:non_surjectivity_proof}

We will construct now a class $\lambda \in \varprojlim_{n \in \N}^1 K^1(P_n(X)) \subseteq \KX^0(X)$ pairing non-trivially with $\alpha \in \KX_1(X)$ defined in \cref{subsec:recap_openai_construction} and prove that no non-zero multiple of $\lambda$ lies in the image of the coarse co-assembly map $\mu_X^*$.

\begin{thm}
\label{thm:coassembly_not_surjective}
Let $X = \bigsqcup_{j \ge 2} X_j$ be the uniformly discrete metric space of bounded geometry from \cref{subsec:recap_openai_construction}. There is an element $\lambda \in \varprojlim_{n \in \N}^1 K^1(P_n(X)) \subseteq \KX^0(X)$ of infinite order such that:
\begin{enumerate}
    \item $\langle \alpha, \lambda \rangle_{\lim^1, X} = [(1, 1, 1, \dots)] \neq 0$ in $\prod_{m \in \N} \Q / \bigoplus_{m \in \N} \Q$;
    \item the restriction $i^*(\lambda) \in \KX^0(B)$ is non-trivial and lies in the image of the isomorphism $\mu_B^* \colon K_1(\mathfrak{c}^{\mathrm{red}}(B)) \stackrel{\cong}{\longrightarrow} \KX^0(B)$;
    \item for every non-zero integer $k \in \Z \setminus \{0\}$, the element $k\lambda \in \KX^0(X)$ does not lie in the image of the coarse co-assembly map $\mu_X^* \colon K_1(\mathfrak{c}^{\mathrm{red}}(X)) \to \KX^0(X)$.
\end{enumerate}
In particular, $\mu_X^*$ fails to be surjective both integrally and rationally.
\end{thm}

\begin{proof}
Work at base scale $k_0 = 1$, where $P_1(X) = \bigsqcup_{j \ge 2} P_1(X_j)$ and
\[
A_n(X) = K^1(P_n(X)) = \bigoplus_{\text{comp.}} K^1(\text{comp.}).\]
We construct an increasing sequence of component indices $(j_m)_{m \ge 2}$ and a cofinal sequence of Rips scales $(r_m)_{m \ge 1}$ with $r_1 = 1$ inductively as follows. Given $r_{m-1}$ ($m \ge 2$), choose $j_m > j_{m-1}$ large enough that $j_m \ge J(3 r_{m-1})$ and $M_{j_m - 1} > r_{m-1}$, where $J(3 r_{m-1})$ is the threshold from \cite[Proposition~4.1]{OpenAI2026}. By \eqref{eq:winding_one_test}, there exists a class
\[
	\tilde{c}^{(m)} \coloneqq [f_{r_{m-1}, j_m}] \in K^1(P_{r_{m-1}}(X_{j_m})) \subseteq K^1(P_{r_{m-1}}(X))
\]
supported on the clopen component $P_{r_{m-1}}(X_{j_m})$ whose restriction
\[
	c^{(m)} \coloneqq f_{r_{m-1}, 1}(\tilde{c}^{(m)}) \in K^1(P_1(X_{j_m})) \subseteq A_1(X)
\]
satisfies
\begin{equation*}
    \langle \alpha_1, c^{(m)} \rangle_1 = \bigl\langle (i_1)_*([C_{j_m}]), c^{(m)} \bigr\rangle_1 = 1.
\end{equation*}
Next, choose $r_m > \max\{r_{m-1}, \diam_X(X_{j_m})\}$. Because the vertex set $X_{j_m}$ has diameter at most $r_m$, the inclusion $P_1(X_{j_m}) \hookrightarrow P_{r_m}(X)$ factors through the contractible full simplex $\Delta(X_{j_m}) \subseteq P_{r_m}(X)$, where $K^1(\Delta(X_{j_m})) = 0$. Consequently, every element in
\[
	F_{r_m}^{(1)}(X) = f_{r_m, 1}(K^1(P_{r_m}(X))) \otimes_\Z \Q
\]
vanishes on $P_1(X_{j_m})$, so $c^{(m)} \otimes 1 \in F_{r_{m-1}}^{(1)}(X) \setminus F_{r_m}^{(1)}(X)$. Because the elements $c^{(m)} \otimes 1$ are supported on pairwise distinct components $P_1(X_{j_m})$, we may choose the complementary subspaces $W_m^{(1)}(X)$ (after reindexing along the cofinal scales $r_m$) so that $c^{(m)} \otimes 1 \in W_m^{(1)}(X)$ for all $m \ge 2$. Applying \cref{thm:general_lim1_coarse_pairing}.c) produces a class
\[
	\lambda \coloneqq [a] \in {\varprojlim_{n \in \N}}^1 K^1(P_n(X)) \subseteq \KX^0(X)
\]
satisfying part a):
\begin{equation*}
    \langle \alpha, \lambda \rangle_{\lim^1, X} = \Bigl[\bigl(\langle \alpha_1, c^{(m)} \rangle_1\bigr)_{m \ge 2}\Bigr] = [(1, 1, 1, \dots)] \neq 0 \text{ in } \frac{\prod_{m \in \N} \Q}{\bigoplus_{m \in \N} \Q}.
\end{equation*}

For part b), naturality of the $\varprojlim^1$-pairing under $i \colon B \hookrightarrow X$ gives
\begin{equation*}
    \bigl\langle \beta, i^*(\lambda) \bigr\rangle_{\lim^1, B} = \langle i_*(\beta), \lambda \rangle_{\lim^1, X} = \langle \alpha, \lambda \rangle_{\lim^1, X} \neq 0,
\end{equation*}
so $i^*(\lambda) \neq 0$ in $\KX^0(B)$. Since $B = \bigsqcup_{j \ge 2} C_j$ is a disjoint union of expanding discrete circles, $\mu_B^* \colon K_1(\mathfrak{c}^{\mathrm{red}}(B)) \stackrel{\cong}{\longrightarrow} \KX^0(B)$ is an isomorphism by \cref{prop:circles_assembly_coassembly_iso}, so $i^*(\lambda) \in \im(\mu_B^*)$.

To prove part c), suppose for contradiction that $k\lambda = \mu_X^*(y)$ for some $k \in \Z \setminus \{0\}$ and $y \in K_1(\mathfrak{c}^{\mathrm{red}}(X))$. We give two ways to deduce a contradiction:
\begin{itemize}
    \item \emph{Via the ghost homomorphism $\Psi^*$ on the stable Higson corona:} By \cref{prop:ghost_maps_compatibility}.a) and naturality of the coarse co-assembly map under $i \colon B \hookrightarrow X$ and $e \colon B \hookrightarrow D$, we have
    \begin{equation}
    \label{eq:factorization_through_D}
        k i^*(\lambda) = i^*\bigl(\mu_X^*(y)\bigr) = \mu_B^*\bigl(i^*(y)\bigr) = \mu_B^*\bigl(e^*(\Psi^*(y))\bigr) = e^*\bigl(\mu_D^*(\Psi^*(y))\bigr) \text{ in } \KX^0(B).
    \end{equation}
    Recall from \cref{subsec:recap_openai_construction} that at scale $k_0 = 1$, the map $e \colon P_1(B) \to P_1(D)$ factors through the disjoint union $W = \bigsqcup_{j \ge 2} W_j$ of compact contractible discs $W_j$, therefore $e^* \colon K^1(P_1(D)) \to K^1(P_1(B))$ is the zero map. Moreover, $\varprojlim_{n \in \N} K^0(P_n(D)) = 0$ by \cref{thm:no_go_box_space_sx_pairing}.a), so $\KX^0(D) = \varprojlim_{n \in \N}^1 K^1(P_n(D))$. This shows $\mu_D^*(\Psi^*(y)) \in \KX^0(D)$ is in the $\lim^1$-subgroup and hence the $\lim^1$-pairing exists. With $e_*(\beta) = 0 \in \KX_1(D)$, we obtain
    \begin{align*}
    \mathclap{
        0 \neq k \langle \alpha, \lambda \rangle_{\lim^1, X} = \bigl\langle \beta, k i^*(\lambda) \bigr\rangle_{\lim^1, B} = \bigl\langle \beta, e^*(\mu_D^*(\Psi^*(y))) \bigr\rangle_{\lim^1, B} = \bigl\langle e_*(\beta), \mu_D^*(\Psi^*(y)) \bigr\rangle_{\lim^1, D} = 0,
        }
    \end{align*}
    a contradiction.
    \item \emph{Directly via \cref{thm:extension_of_lim1_pairing_to_roe}:} Since $k\lambda = \mu_X^*(y) \in \im(\mu_X^*)$, \cref{thm:extension_of_lim1_pairing_to_roe}.b) provides a functional $\varphi_{k\lambda} \colon K_1(C^*(X)) \to \prod_{m \in \N} \Q / \bigoplus_{m \in \N} \Q$ with $\varphi_{k\lambda}(\mu_X(x)) = \langle x, k\lambda \rangle_{\lim^1, X}$ for all $x \in \KX_1(X)$. Evaluating on $x = \alpha$ and using $\mu_X(\alpha) = 0$ \cite[Theorem~1.1]{OpenAI2026} yields
    \begin{equation*}
        0 = \varphi_{k\lambda}\bigl(\mu_X(\alpha)\bigr) = \langle \alpha, k\lambda \rangle_{\lim^1, X} = k \langle \alpha, \lambda \rangle_{\lim^1, X} \neq 0,
    \end{equation*}
    again a contradiction. \qedhere
\end{itemize}
\end{proof}

\section{Higson's surjectivity counterexample, \texorpdfstring{$\varprojlim^1$}{lim1}-pairings, and obstructions to dualizing}
\label{sec:higson_counterexample_analysis}

The first bounded-geometry counterexamples to surjectivity of the coarse Baum--Connes assembly map were constructed by Higson \cite{Higson1999} and published in expanded form with Lafforgue and Skandalis \cite{HigsonLafforgueSkandalis2002}, using box spaces of Kazhdan Property~(T) groups to separate the Kazhdan projection from the range of $\mu_{X_\Gamma}$ via two asymptotic trace functionals $\tau_0$ and $\tau_1$ taking values in $\prod_{m \in \N} \R / \bigoplus_{m \in \N} \R$. Subsequently, counterexamples to surjectivity were substantially broadened: Oyono-Oyono and Yu \cite{OyonoOyonoYu2009} constructed expanders for which the maximal coarse Baum--Connes assembly map is an isomorphism while the reduced assembly map fails to be surjective, and Willett and Yu \cite{WillettYu2012,WillettYu2012II} proved that surjectivity fails for arbitrary sequences of (weak) expander graphs of large girth (as well as for the Baum--Connes conjecture with coefficients for Gromov monster groups), while also exhibiting obstructions to surjectivity even for the maximal coarse assembly map in the presence of Geometric Property~(T).

In this section, we will analyze Higson's functionals $\tau_0$ and $\tau_1$ through the lens of our $\varprojlim^1$-pairings from \cref{sec:lim1_coarse_pairing}. Because $\tau_0$ and $\tau_1$ coincide with each other on $\im(\mu_{X_\Gamma})$, their common restriction $\tau_{0,1} \coloneqq \tau_0 \circ \mu_{X_\Gamma} = \tau_1 \circ \mu_{X_\Gamma}$ on $\KX_0(X_\Gamma)$ is recovered by a $\varprojlim^1$-pairing with a single class $\lambda_0 \in \KX^1(X_\Gamma)$. While the abstract extension theorem (\cref{thm:extension_of_lim1_pairing_to_roe}) cannot by itself distinguish between $\tau_0$, $\tau_1$, or arbitrary extensions outside $\im(\mu_{X_\Gamma})$, we show that computing the coarse Emerson--Meyer and Higson--Roe exact sequences explicitly on a well-spaced ray $R$ and pulling back along the collapsing map $\pi \colon X_\Gamma \to R$ produces both a canonical corona lift $\theta_0 \in K_0(\mathfrak{c}^{\mathrm{red}}(X_\Gamma))$ of $\lambda_0$ (and, after alternating signs, a lift in the unstable Higson corona $K_0(C(\partial_\eta X_\Gamma))$) and an \emph{explicit} extension of the $\varprojlim^1$-pairing to $K_0(C^*(X_\Gamma))$---and indeed to $K_0(C^*_{\mathrm{ql}}(X_\Gamma))$---that coincides everywhere with $\tau_0$. By contrast, $\tau_1$ does not factor through $R$, and we establish two general structural obstructions on box spaces showing that neither a second lift of $\lambda_0$ nor the difference functional $\tau_0 - \tau_1$ can arise from the $\varprojlim^1$-part of $K_0(\overline{\mathfrak{c}}^{\mathrm{red}}(\cP_{X_\Gamma}))$. We conclude by isolating the resulting open problems regarding rational injectivity of coarse co-assembly and persistence of Higson's counterexample in $K_0(C^*_{\mathrm{ql}}(X_\Gamma))$.

\subsection{Higson's space \texorpdfstring{$X_\Gamma$}{X\_Gamma} and the functionals \texorpdfstring{$\tau_0$}{tau\_0} and \texorpdfstring{$\tau_1$}{tau\_1}}
\label{subsec:higson_recap}

Let $\Gamma$ be an infinite, torsion-free, residually finite, finitely generated group with Kazhdan's Property~(T) and of linear type in the sense of \cite[Section~2.1]{Higson1999} (for instance, a uniform lattice in a higher-rank semisimple Lie group). Fix a finite symmetric generating set $S \subseteq \Gamma$ and a decreasing sequence of finite-index normal subgroups $\Gamma_1 \supseteq \Gamma_2 \supseteq \cdots$ with $\bigcap_{m=1}^\infty \Gamma_m = \{e\}$. For each $m \ge 1$, let $X_m \coloneqq \Gamma / \Gamma_m$ equipped with the right-invariant word metric $d_m$ induced by $S$, and let
\begin{equation*}
    X_\Gamma \coloneqq \bigsqcup_{m=1}^\infty X_m
\end{equation*}
be a coarse disjoint union (a box space) of the finite connected Cayley graphs $X_m$, with separation $\dist(X_m, X_{m'}) \to \infty$ as $m + m' \to \infty$ ($m \neq m'$). Since any two separation metrics with $\dist(X_m, X_{m'}) \to \infty$ define the same metric coarse structure on $X_\Gamma$, we may fix strictly increasing positive real numbers $(M_k)_{k \ge 1}$ satisfying
\begin{equation}
\label{eq:separation_growth}
    M_k > \sum_{j=1}^{k-1} M_j + \sum_{j=1}^{k+1} \diam(X_j) + k \quad \forall k \ge 1,
\end{equation}
and equip $X_\Gamma$ with the metric restricting to $d_m$ on every $X_m$ and on different components given by $d_{X_\Gamma}(x, y) \coloneqq \sum_{j = \min(m, m')}^{\max(m, m') - 1} M_j$ for $x \in X_m$ and $y \in X_{m'}$ with $m \neq m'$. (The condition $M_k > \diam(X_k) + \diam(X_{k+1})$ ensures that the triangle inequality holds.)

Let $p_0 \in C^*(X_\Gamma)$ denote the Kazhdan projection associated to $\Gamma$ (i.e., the image of the Kazhdan projection in $C^*_{\max}(\Gamma)$ on $\ell^2(X_\Gamma)$, tensored with a rank-one projection on $W$), so that $p_0$ acts on each $\ell^2(X_m; W)$ as the rank-one projection onto the constant vectors tensored with a rank-one projection. Let $P_m \coloneqq \chi_{X_m} \in \cB(\cH_{X_\Gamma})$ be the orthogonal projection onto $\ell^2(X_m; W)$, and set $\R_{[\infty]} \coloneqq \prod_{m=1}^\infty \R / \bigoplus_{m=1}^\infty \R$ and $\Q_{[\infty]} \coloneqq \prod_{m=1}^\infty \Q / \bigoplus_{m=1}^\infty \Q$. Recall from \cite[Section~5]{Higson1999} that Higson defines two homomorphisms
\begin{equation*}
    \tau_0, \tau_1 \colon K_0(C^*(X_\Gamma)) \longrightarrow \R_{[\infty]}
\end{equation*}
as follows:
\begin{enumerate}
    \item For a projection $p \in M_r(C^*(X_\Gamma))$, because $\lim_{m \to \infty} \lVert [P_m, p] \rVert = 0$, the compression $P_m p P_m$ is within $1/4$ of a projection for all sufficiently large $m$, and $\tau_0([p])$ is the class in $\R_{[\infty]}$ of the sequence $\bigl(\operatorname{rank}(\operatorname{proj}(P_m p P_m))\bigr)_{m \ge 1}$, where $\operatorname{proj}(q) \coloneqq \chi_{(1/2, \infty)}(q)$. In particular, $\tau_0$ takes values in $\Z_{[\infty]} \subseteq \Q_{[\infty]}$ and satisfies $\tau_0([p_0]) = [(1, 1, 1, \dots)]$.
    \item Using the linear-type lifting principle, see \cite[Lemma~5.4]{Higson1999}, a finite-propagation approximant $p' \in M_r(\C[X_\Gamma])$ of $p$ (with propagation $\le R$ and $\lVert p - p' \rVert < 1/(1000 C)$) lifts on each sufficiently large component $X_m$ (such that $\Gamma_m$ contains no non-trivial element of length $\le CR$) to a $\Gamma_m$-equivariant operator $\widetilde{P_m p' P_m} \in M_r(C^*(\Gamma)^{\Gamma_m})$, and $\tau_1([p])$ is the sequence in $\R_{[\infty]}$ of von Neumann $\Gamma_m$-traces $\bigl(\operatorname{tr}_{\Gamma_m}(\operatorname{proj}(\widetilde{P_m p' P_m}))\bigr)_{m \ge 1}$.
\end{enumerate}
By \cite[Propositions~5.6 and 5.7]{Higson1999}, $\tau_0$ and $\tau_1$ coincide on the image of the assembly map $\im(\mu_{X_\Gamma} \colon \KX_0(X_\Gamma) \to K_0(C^*(X_\Gamma)))$, but $\tau_1([p_0]) = 0 \neq \tau_0([p_0])$, showing $[p_0] \notin \im(\mu_{X_\Gamma})$. We denote the common restriction of $\tau_0$ and $\tau_1$ pulled back to coarse $K$-homology by
\begin{equation}
\label{eq:tau_01_def}
    \tau_{0,1} \coloneqq \tau_0 \circ \mu_{X_\Gamma} = \tau_1 \circ \mu_{X_\Gamma} \colon \KX_0(X_\Gamma) \longrightarrow \Q_{[\infty]}.
\end{equation}

\subsection{The well-spaced ray, explicit extension of \texorpdfstring{$\tau_0$}{tau\_0}, and corona lifts}
\label{subsec:realizing_tau0}

Let $R \coloneqq (\N, d_R)$ be the well-spaced ray with the metric $d_R(m, m') \coloneqq \sum_{j = \min(m, m')}^{\max(m, m') - 1} M_j$ \eqref{eq:separation_growth} (for $m \neq m'$), and consider the collapse $\pi \colon X_\Gamma \to R$ sending each finite component $X_m$ to $m \in R$. By our choice of metric on $X_\Gamma$, $\pi$ is a proper $1$-Lipschitz coarse map that preserves distances between distinct components. Define the cofinal sequence of Rips scales $r_1 \coloneqq 1$ and $r_k \coloneqq \sum_{j=1}^{k-1} M_j$ for $k \ge 2$, and let $\delta, \Lambda \colon \Q_{[\infty]} \to \Q_{[\infty]}$ be the difference operators
\begin{equation}\label{eq_difference}
    \delta\bigl([(s_m)_{m \ge 2}]\bigr) \coloneqq \bigl[(s_{m+1} - s_m)_{m \ge 2}\bigr], \quad \Lambda\bigl([(s_m)_{m \ge 2}]\bigr) \coloneqq \bigl[((-1)^{m+1} s_{m+1} - (-1)^m s_m)_{m \ge 2}\bigr].
\end{equation}

We first compute the coarse Higson--Roe and Emerson--Meyer exact sequences explicitly on $R$, showing in particular that the $\varprojlim^1$-pairing on $R$ has both a unique corona lift and a unique, explicit extension to $K_0(C^*(R))$.

\begin{prop}[Explicit calculation on the well-spaced ray $R$]
\label{prop:well_spaced_ray_emerson_meyer}
Let $R = (\N, d_R)$ be the well-spaced ray with Rips scales $r_1 = 1$ and $r_k = \sum_{j=1}^{k-1} M_j$ (for $k \ge 2$). Let $P_m^R \coloneqq \chi_{\{m\}}$ and $Q_{m-1}^R \coloneqq \sum_{j=1}^{m-1} P_j^R$ on $\cH_R = \ell^2(R; W)$. Then:
\begin{enumerate}
    \item For every $k \ge 1$ we have $P_{r_k}(R) = \Delta^{k-1} \sqcup \bigsqcup_{m = k+1}^\infty \{m\}$, where $\Delta^{k-1}$ is the full simplex on $\{1, \dots, k\}$. We have $\KX_1(R) = 0$ and
    \begin{equation*}
        \KX_0(R) \cong \frac{\prod_{m=1}^\infty \Z}{\bigl(\bigoplus_{m=1}^\infty \Z\bigr)_0}, \quad \text{where } \Bigl(\bigoplus_{m=1}^\infty \Z\Bigr)_0 \coloneqq \Bigl\{(d_m)_{m \ge 1} \in \bigoplus_{m=1}^\infty \Z \colon \sum_{m=1}^\infty d_m = 0\Bigr\},
    \end{equation*}
    and the coarse assembly map $\mu_R \colon \KX_*(R) \stackrel{\cong}{\longrightarrow} K_*(C^*(R)) = K_*(C^*_{\mathrm{ql}}(R))$ is an isomorphism.
    \item Writing $u_k^R \coloneqq [1_{\Delta^{k-1}}]$ and $e_m^R \coloneqq [1_{\{m\}}]$ inside $K^0(P_{r_k}(R)) = \Z u_k^R \oplus \bigoplus_{m = k+1}^\infty \Z e_m^R$, the cumulative sums $w_m^R \coloneqq e_1^R + \cdots + e_{m-1}^R = f_{m-1, 1}(u_{m-1}^R)$ (for $m \ge 2$) form a $\Z$-basis of $K^0(P_{r_1}(R))$ satisfying $H_k^R \coloneqq f_{k, 1}(K^0(P_{r_k}(R))) = \bigoplus_{m = k+1}^\infty \Z w_m^R$ for every $k \ge 1$. Consequently, $\KX^0(R) = 0$ and \cref{thm:lim1_quotient_representation} yields an isomorphism
    \begin{equation}
    \label{eq:kx1_ray_iso}
        \Phi_1^R \colon \KX^1(R) = \varprojlim_{k \ge 1}\nolimits^1 K^0(P_{r_k}(R)) \stackrel{\cong}{\longrightarrow} \frac{\prod_{m=2}^\infty \Z w_m^R}{\bigoplus_{m=2}^\infty \Z w_m^R} \cong \frac{\prod_{m=2}^\infty \Z}{\bigoplus_{m=2}^\infty \Z}.
    \end{equation}
    \item We have $K_*(\overline{\mathfrak{c}}^{\mathrm{red}}(\cP_R)) = 0$ for $* \in \Z/2\Z$. In particular, the coarse Emerson--Meyer exact sequence \eqref{eq:dual_higson_roe_seq} reduces to isomorphisms $K_1(\mathfrak{c}^{\mathrm{red}}(R)) = \KX^0(R) = 0$ and
    \begin{equation*}
        \mu_R^* \colon K_0(\mathfrak{c}^{\mathrm{red}}(R)) \cong \frac{\prod_{m=1}^\infty \Z}{\Z \cdot (1, 1, \dots) + \bigoplus_{m=1}^\infty \Z} \stackrel{\cong}{\longrightarrow} \KX^1(R) \cong \frac{\prod_{m=2}^\infty \Z}{\bigoplus_{m=2}^\infty \Z},
    \end{equation*}
    sending a sequence of projections of ranks $(r_m)_{m \ge 1}$ to the class $\pm [(r_m - r_{m-1})_{m \ge 2}]$ (where the sign depends only on the sign conventions for the $K$-theory and Milnor connecting maps).
    \item Let $\lambda_{0, R} \in \KX^1(R)$ be represented by $a_k^R \coloneqq -u_k^R$ ($k \ge 1$), so that $\Phi_1^R(\lambda_{0, R}) = [(w_m^R)_{m \ge 2}]$. Then $\lambda_{0, R}$ has a \emph{unique} lift $\theta_{0, R} \coloneqq (\mu_R^*)^{-1}(\lambda_{0, R}) \in K_0(\mathfrak{c}^{\mathrm{red}}(R))$ (represented, up to the universal sign in c), by projections of rank $m$ on $\{m\}$), and the extended Roe-algebra functional $\varphi_{\lambda_{0, R}}^R \colon K_0(C^*(R)) \to \Q_{[\infty]}$ of \cref{thm:extension_of_lim1_pairing_to_roe} is \emph{uniquely determined} on all of $K_0(C^*(R))$ and coincides with the partial-sum trace $\Sigma_{0, R} \colon K_0(C^*(R)) \to \Q_{[\infty]}$, which on any projection $p \in M_r(C^*(R))$ is given explicitly by
    \begin{equation}
    \label{eq:ray_explicit_partial_sum}
        \varphi_{\lambda_{0, R}}^R([p]) = \Sigma_{0, R}([p]) \coloneqq \Bigl[\bigl(\operatorname{rank}(\operatorname{proj}(Q_{m-1}^R p Q_{m-1}^R))\bigr)_{m \ge 2}\Bigr],
    \end{equation}
    and whose discrete difference is $\delta \circ \varphi_{\lambda_{0, R}}^R = \tau_{0, R}$ (given on projections $p \in M_r(C^*(R))$ by $\tau_{0, R}([p]) = \bigl[\bigl(\operatorname{rank}(\operatorname{proj}(P_m^R p P_m^R))\bigr)_{m \ge 1}\bigr]$).
\end{enumerate}
\end{prop}

\begin{proof}
a) For $k = 1$, \eqref{eq:separation_growth} gives $M_1 > 1 = r_1$, so that $P_{r_1}(R) = R = \Delta^0 \sqcup \bigsqcup_{m=2}^\infty \{m\}$. For $k \ge 2$, \eqref{eq:separation_growth} gives $\diam_R(\{1, \dots, k\}) = r_k < M_k \le \dist_R(\{1, \dots, k\}, \{m\})$ and $d_R(m, m') > r_k$ for all distinct $m, m' > k$, yielding the claimed decomposition of $P_{r_k}(R)$. Thus $K_1(P_{r_k}(R)) = 0$ and
\begin{equation*}
    K_0(P_{r_k}(R)) \cong \Z \times \prod_{m=k+1}^\infty \Z,
\end{equation*}
with transition map $(i_{r_1, r_k})_*$ sending $(d_1, d_2, \dots) \mapsto (d_1 + \cdots + d_k, d_{k+1}, \dots)$. Each $(i_{r_1, r_k})_*$ is surjective (lifting $(c, d_{k+1}, \dots)$ to $(c, 0, \dots, 0, d_{k+1}, \dots)$), and an element of $\prod_{m=1}^\infty \Z$ lies in $\ker((i_{r_1, r_k})_*)$ for some $k \ge 1$ precisely when it lies in $(\bigoplus_{m=1}^\infty \Z)_0$, proving the formula for $\KX_0(R)$. Since $\asdim(R) = 0$, $R$ has Property~A, so $C^*(R) = C^*_{\mathrm{ql}}(R)$ (by \cref{thm:quasilocal_pairings_overview}.a)) and $\mu_R$ is an isomorphism by \cite[Theorem~7.1]{Yu1998}.

b) Since $K^1(P_{r_k}(R)) = 0$ and $\varprojlim_k K^0(P_{r_k}(R)) = 0$ (as in \cref{thm:no_go_box_space_sx_pairing}a) below), Milnor's sequence \eqref{eq:milnor_seq_coarse_k} gives $\KX^0(R) = 0$ and $\KX^1(R) = \varprojlim_k^1 K^0(P_{r_k}(R))$. Because $e_1^R = w_2^R$ and $e_m^R = w_{m+1}^R - w_m^R$ for all $m \ge 2$, the family $(w_m^R)_{m \ge 2}$ is a $\Z$-basis of $K^0(P_{r_1}(R)) = \bigoplus_{m=1}^\infty \Z e_m^R$. For each $k \ge 1$, the pullback $f_{k, 1} \colon K^0(P_{r_k}(R)) \to K^0(P_{r_1}(R))$ is injective and maps elements $u_k^R \mapsto e_1^R + \cdots + e_k^R = w_{k+1}^R$ and $e_m^R \mapsto w_{m+1}^R - w_m^R$ (for all $m > k$), so its image is precisely $H_k^R = \bigoplus_{m = k+1}^\infty \Z w_m^R$. Thus
\begin{equation*}
    Q_k^{(1)}(R) = K^0(P_{r_1}(R)) / H_k^R \cong \bigoplus_{m=2}^k \Z w_m^R \quad (k \ge 2)
\end{equation*}
with coordinate-dropping transition maps, and \cref{thm:lim1_quotient_representation} gives the isomorphism \eqref{eq:kx1_ray_iso}.

c) For each $k \ge 1$, linearly contracting the compact clopen simplex $\Delta^{k-1}$ to the vertex~$k$ defines a strong deformation retraction of $P_{r_k}(R)$ onto the discrete tail $R_k \coloneqq \{k, k+1, \dots\}$, inducing a homotopy equivalence of $C^*$-algebras $\overline{\mathfrak{c}}^{\mathrm{red}}(P_{r_k}(R)) \simeq \overline{\mathfrak{c}}^{\mathrm{red}}(R_k)$. Since every bounded function on $R_k$ has vanishing variation, evaluation modulo $\cK(V)$ yields a short exact sequence
\begin{equation*}
    0 \longrightarrow \ell^\infty(R_k, \cK) \longrightarrow \overline{\mathfrak{c}}^{\mathrm{red}}(R_k) \longrightarrow \cQ(V) \longrightarrow 0.
\end{equation*}
Using $K_0(\ell^\infty(R_k, \cK)) \cong \prod_{m \ge k} \Z$, $K_1(\ell^\infty(R_k, \cK)) = 0$ (since every unitary in $1_r + M_r(\cK)$ has the form $\exp(\mathrm{i} h)$ for a self-adjoint $h \in M_r(\cK)$ with $\lVert h \rVert \le \pi$, yielding a uniform homotopy to $1_r$ in $1_r + M_r(\ell^\infty(R_k, \cK))$), $K_0(\cQ(V)) = 0$, $K_1(\cQ(V)) = \Z$, and $\partial(1) = \pm (1, 1, \dots)$, the six-term exact sequence gives $K_1(\overline{\mathfrak{c}}^{\mathrm{red}}(P_{r_k}(R))) = 0$ and
\begin{equation*}
    K_0\bigl(\overline{\mathfrak{c}}^{\mathrm{red}}(P_{r_k}(R))\bigr) \cong \frac{\Z \times \prod_{m=k+1}^\infty \Z}{\Z \cdot (1, 1, 1, \dots)} \cong \prod_{m=k+1}^\infty \Z,
\end{equation*}
where the last isomorphism normalizes the coordinate on $\Delta^{k-1}$ to $0$. Since the inclusion $P_{r_k}(R) \hookrightarrow P_{r_{k+1}}(R)$ sends both $\Delta^{k-1}$ and $\{k+1\}$ into $\Delta^k$, normalizing the $\Delta$-coordinate to $0$ identifies the restriction map $\overline{\varphi}_k \colon K_0(\overline{\mathfrak{c}}^{\mathrm{red}}(P_{r_{k+1}}(R))) \to K_0(\overline{\mathfrak{c}}^{\mathrm{red}}(P_{r_k}(R)))$ with the tail inclusion $\prod_{m=k+2}^\infty \Z \hookrightarrow \prod_{m=k+1}^\infty \Z$ inserting $0$ in the $(k+1)$-st coordinate.
Therefore $\varprojlim_k K_0(\overline{\mathfrak{c}}^{\mathrm{red}}(P_{r_k}(R))) = 0$, and moreover, for $(a_k)_{k \ge 1}$ with $a_k = (a_{k, m})_{m \ge k+1} \in \prod_{m=k+1}^\infty \Z$, setting $x_{k, m} \coloneqq \sum_{j=k}^{m-1} a_{j, m}$ for every $m \ge k+1$ defines $x_k = (x_{k, m})_{m \ge k+1} \in \prod_{m=k+1}^\infty \Z$ solving $x_k - \overline{\varphi}_k(x_{k+1}) = a_k$ for every $k \ge 1$. Thus $\varprojlim_k^1 K_0(\overline{\mathfrak{c}}^{\mathrm{red}}(P_{r_k}(R))) = 0$ as well, hence \eqref{eq:milnor_seq_higson_comp} gives $K_*(\overline{\mathfrak{c}}^{\mathrm{red}}(\cP_R)) = 0$ for $* = 0, 1$.

Applying now the six-term exact sequence to $0 \to C_0(R, \cK) \to \overline{\mathfrak{c}}^{\mathrm{red}}(R) \to \mathfrak{c}^{\mathrm{red}}(R) \to 0$ yields $K_1(\mathfrak{c}^{\mathrm{red}}(R)) = 0$ and $K_0(\mathfrak{c}^{\mathrm{red}}(R)) \cong \prod_{m=1}^\infty \Z / \bigl(\Z \cdot (1, 1, \dots) + \bigoplus_{m=1}^\infty \Z\bigr)$.
Furthermore, since $K_1(\mathfrak{c}^{\mathrm{red}}(P_{r_k}(R))) \cong K_1(\mathfrak{c}^{\mathrm{red}}(R)) = 0$ and $K^1(P_{r_k}(R)) = 0$ for all $k \ge 1$, the short exact sequence of inverse systems $0 \to C_0(P_{r_\bullet}(R), \cK) \to \overline{\mathfrak{c}}^{\mathrm{red}}(P_{r_\bullet}(R)) \to \mathfrak{c}^{\mathrm{red}}(P_{r_\bullet}(R)) \to 0$ induces a short exact sequence of inverse systems of abelian groups
\begin{equation*}
    0 \longrightarrow K^0(P_{r_\bullet}(R)) \longrightarrow K_0\bigl(\overline{\mathfrak{c}}^{\mathrm{red}}(P_{r_\bullet}(R))\bigr) \longrightarrow K_0\bigl(\mathfrak{c}^{\mathrm{red}}(P_{r_\bullet}(R))\bigr) \longrightarrow 0,
\end{equation*}
where the right-hand side is constant with value $K_0(\mathfrak{c}^{\mathrm{red}}(R))$. Its $\varprojlim$--$\varprojlim^1$ connecting map $\varprojlim_{k \ge 1} K_0(\mathfrak{c}^{\mathrm{red}}(P_{r_k}(R))) \to \varprojlim_{k \ge 1}^1 K^0(P_{r_k}(R))$ agrees with $\mu_R^* \colon K_0(\mathfrak{c}^{\mathrm{red}}(R)) \to \KX^1(R)$ up to a fixed universal sign $\pm 1$. Lifting a projection sequence $(p_m)_{m \ge 1}$ of ranks $(r_m)_{m \ge 1}$ to $\bar{p}_k \in \overline{\mathfrak{c}}^{\mathrm{red}}(P_{r_k}(R))$ vanishing on $\Delta^{k-1}$ gives $a_k = [\bar{p}_k] - [\bar{p}_{k+1}|_{P_{r_k}(R)}] = r_{k+1} e_{k+1}^R \in K^0(P_{r_k}(R))$, and summation by parts in \eqref{eq:lim1_map_formula} yields
\begin{align}
\label{eq:summation_by_parts_ray}
    -\sum_{i=1}^{k-1} & f_{i, 1}(a_i) = -\sum_{j=2}^k r_j e_j^R\\
    & = r_2 w_2^R + \sum_{m=3}^k (r_m - r_{m-1}) w_m^R - r_k w_{k+1}^R \equiv r_2 w_2^R + \sum_{m=3}^k (r_m - r_{m-1}) w_m^R \pmod{H_k^R},\notag
\end{align}
giving the explicit formula for $\mu_R^*$.

d) Uniqueness of $\theta_{0, R}$ and $\varphi_{\lambda_{0, R}}^R$ follows immediately from bijectivity of $\mu_R^*$ and $\mu_R$, and taking $r_m = m$ in \eqref{eq:summation_by_parts_ray} produces $\Phi_1^R(\mu_R^*(\theta_{0, R})) = \pm [(2w_2^R, w_3^R, w_4^R, \dots)] = \pm \Phi_1^R(\lambda_{0, R})$. Since $\lim_{m \to \infty} \lVert [Q_{m-1}^R, T] \rVert = 0$ and $Q_{m-1}^R T Q_{m-1}^R \in \cK(Q_{m-1}^R \cH_R)$ for every $T \in C^*(R)$, the assignment $T \mapsto [(Q_{m-1}^R T Q_{m-1}^R)_{m \ge 2}]$ defines a $\ast$-homomorphism
\begin{equation*}
    \Psi_Q \colon C^*(R) \longrightarrow \frac{\prod_{m=2}^\infty \cK(Q_{m-1}^R \cH_R)}{\bigoplus_{m=2}^\infty \cK(Q_{m-1}^R \cH_R)},
\end{equation*}
whose induced map on $K_0$ (composed with the isomorphism $K_0(\prod \cK / \bigoplus \cK) \cong \Z_{[\infty]} \subseteq \Q_{[\infty]}$) is a well-defined homomorphism $\Sigma_{0, R} \colon K_0(C^*(R)) \to \Q_{[\infty]}$ satisfying \eqref{eq:ray_explicit_partial_sum} on projections $p \in M_r(C^*(R))$.

Given $x = [(d_m)_{m \ge 1}] \in \KX_0(R)$, we write $d_m = d_m^+ - d_m^-$ with $d_m^\pm \in \Z_{\ge 0}$ and choose diagonal projections $p^\pm = \bigoplus_{m=1}^\infty p_m^\pm \in \ell^\infty(R, \cK(W)) \subseteq C^*(R)$ with $\operatorname{rank}(p_m^\pm) = d_m^\pm$. Then $\mu_R(x) = [p^+] - [p^-]$ and $Q_{m-1}^R p^\pm Q_{m-1}^R$ is an exact projection of rank $d_1^\pm + \cdots + d_{m-1}^\pm$, whence
\begin{equation*}
    \Sigma_{0, R}\bigl(\mu_R(x)\bigr) = \Bigl[\bigl(d_1 + \cdots + d_{m-1}\bigr)_{m \ge 2}\Bigr] = \langle x, \lambda_{0, R} \rangle_{\lim^1, R}.
\end{equation*}
By uniqueness of the extension, $\varphi_{\lambda_{0, R}}^R = \Sigma_{0, R}$. Last, since $Q_m^R = Q_{m-1}^R + P_m^R$ with $Q_{m-1}^R \perp P_m^R$, we have $\operatorname{rank}(\operatorname{proj}(Q_m^R p Q_m^R)) - \operatorname{rank}(\operatorname{proj}(Q_{m-1}^R p Q_{m-1}^R)) = \operatorname{rank}(\operatorname{proj}(P_m^R p P_m^R))$ for all large $m$, so $\delta \circ \varphi_{\lambda_{0, R}}^R = \tau_{0, R}$ under the identification $\prod_{m=2}^\infty \Q / \bigoplus_{m=2}^\infty \Q \cong \prod_{m=1}^\infty \Q / \bigoplus_{m=1}^\infty \Q$.
\end{proof}

Returning to Higson's space $X_\Gamma = \bigsqcup_{m=1}^\infty X_m$, by \eqref{eq:separation_growth} we have for every $k \ge 2$ that $\diam_{X_\Gamma}(\bigsqcup_{j=1}^k X_j) = r_k < M_k$, so the Rips complex decomposes as
\begin{equation*}
    P_{r_k}(X_\Gamma) = B_k \sqcup \bigsqcup_{m = k+1}^\infty P_{r_k}(X_m),
\end{equation*}
where $B_k \coloneqq \Delta(\bigsqcup_{j=1}^k X_j)$ is a single contractible full simplex and each $P_{r_k}(X_m)$ is finite and connected (since $X_m$ is a connected Cayley graph and $r_k \ge 1$). Consequently, the collapsing map $\pi \colon X_\Gamma \to R$ induces a splitting of inverse systems
\begin{equation}
\label{eq:k0_box_splitting}
    K^0(P_{r_k}(X_\Gamma)) = \pi_k^*\bigl(K^0(P_{r_k}(R))\bigr) \oplus \widetilde{K}^0(P_{r_k}(X_\Gamma)),
\end{equation}
where $\pi_k^*\bigl(K^0(P_{r_k}(R))\bigr) = \Z u_k \oplus \bigoplus_{m = k+1}^\infty \Z e_m$ (with $u_k \coloneqq [1_{B_k}]$ and $e_m \coloneqq [1_{P_{r_k}(X_m)}]$) and $\widetilde{K}^0(P_{r_k}(X_\Gamma))$ is the kernel of the componentwise rank map. Setting
\[
	w_m \coloneqq \pi_1^*(w_m^R) = e_1 + \cdots + e_{m-1} \text{ for } m \ge 2
\]
and choosing any exhaustive complement decomposition $(\widetilde{W}_m)_{m \ge 2}$ of the $\widetilde{K}^0$-summand in \eqref{eq:k0_box_splitting} yields a decomposition $W_m \coloneqq \Q w_m \oplus \widetilde{W}_m$ of $K^0(P_{r_1}(X_\Gamma)) \otimes_\Z \Q$ compatible with $\pi_1^*$.

Let $Q_{m-1} \coloneqq \sum_{j=1}^{m-1} P_j \in \cB(\cH_{X_\Gamma})$ be the orthogonal projection onto $\ell^2(\bigsqcup_{j=1}^{m-1} X_j; W)$. We can now clarify the exact relationship between our $\varprojlim^1$-pairing, the common restriction $\tau_{0,1}$, and the functionals $\tau_0$ and $\tau_1$.

\begin{thm}[Realization of $\tau_{0,1}$, explicit extension to $\tau_0$, and corona lifts]
\label{thm:tau0_from_lim1_pairing}
With the notation and decomposition $(W_m)_{m \ge 2}$ above, set
\[
	\lambda_0 \coloneqq \pi^*(\lambda_{0, R}) \in \varprojlim_{k \in \N}^1 K^0(P_{r_k}(X_\Gamma)) \subseteq \KX^1(X_\Gamma)
\]
(represented by $a_k \coloneqq -u_k$), see \cref{prop:well_spaced_ray_emerson_meyer}.d) for $\lambda_{0, R}$.
\begin{enumerate}
    \item \emph{(Realization of $\tau_{0,1}$ and ambiguity of abstract extensions):} For every $x \in \KX_0(X_\Gamma)$, we have (see \eqref{eq_difference} for $\delta$)
    \begin{equation}
    \label{eq:tau0_lim1_identity}
        \delta\bigl(\langle x, \lambda_0 \rangle_{\lim^1}\bigr) = \tau_{0,1}(x) = \tau_0\bigl(\mu_{X_\Gamma}(x)\bigr) = \tau_1\bigl(\mu_{X_\Gamma}(x)\bigr).
    \end{equation}
    Since $\lambda_0 \in \im(\mu_{X_\Gamma}^*)$, \cref{thm:extension_of_lim1_pairing_to_roe} yields an extension $\varphi_{\lambda_0} \colon K_0(C^*(X_\Gamma)) \to \Q_{[\infty]}$ of $\langle \blank, \lambda_0 \rangle_{\lim^1}$, but because $[p_0] \notin \im(\mu_{X_\Gamma})$, the abstract theorem alone does not determine $\delta \circ \varphi_{\lambda_0}$ outside $\im(\mu_{X_\Gamma})$ (where it could agree with $\tau_0$, $\tau_1$, or take arbitrary values).
    \item \emph{(Explicit extension via $R$ coincides with $\tau_0$ and extends to $C^*_{\mathrm{ql}}(X_\Gamma)$):} Choosing for each $m \ge 1$ a unitary isomorphism $U_m \colon \ell^2(X_m; W) \stackrel{\cong}{\longrightarrow} \ell^2(\{m\}; W)$, the block-diagonal unitary $U \coloneqq \bigoplus_{m=1}^\infty U_m \colon \cH_{X_\Gamma} \stackrel{\cong}{\longrightarrow} \cH_R$ covers $\pi \colon X_\Gamma \to R$ and induces $\ast$-homomorphisms
    \begin{equation*}
        \Ad U \colon C^*(X_\Gamma) \longrightarrow C^*(R) \quad \text{and} \quad \Ad U \colon C^*_{\mathrm{ql}}(X_\Gamma) \longrightarrow C^*_{\mathrm{ql}}(R) = C^*(R).
    \end{equation*}
    Pulling now back the unique extension $\varphi_{\lambda_{0, R}}^R$ of \cref{prop:well_spaced_ray_emerson_meyer}.d) along $\pi_* \coloneqq (\Ad U)_*$ produces an \emph{explicit} extension
    \begin{equation*}
        \varphi_{\lambda_0}^{\mathrm{expl}} \coloneqq \varphi_{\lambda_{0, R}}^R \circ \pi_* \colon K_0(C^*_{\mathrm{ql}}(X_\Gamma)) \longrightarrow \Q_{[\infty]}
    \end{equation*}
    of $\langle \blank, \lambda_0 \rangle_{\lim^1}$ across $\mu_{X_\Gamma}$ that is given on every $[p] \in K_0(C^*_{\mathrm{ql}}(X_\Gamma))$ by
    \[
    	\Sigma_0([p]) \coloneqq \bigl[\bigl(\operatorname{rank}(\operatorname{proj}(Q_{m-1} p Q_{m-1}))\bigr)_{m \ge 2}\bigr]
    \]
    and satisfies
    \begin{equation}
    \label{eq:explicit_extension_is_tau0}
        \delta \circ \varphi_{\lambda_0}^{\mathrm{expl}} = \tau_0 \quad \text{on all of } K_0(C^*_{\mathrm{ql}}(X_\Gamma)) \text{ (and } K_0(C^*(X_\Gamma))\text{)}.
    \end{equation}
    In contrast, $\tau_1$ does \emph{not} factor through $\pi_* \colon K_0(C^*(X_\Gamma)) \to K_0(C^*(R))$.
    \item \emph{(Stable and unstable Higson corona lifts):} Pulling back the unique $\theta_{0, R} \in K_0(\mathfrak{c}^{\mathrm{red}}(R))$ yields an explicit lift $\theta_0 \coloneqq \pi^*(\theta_{0, R}) \in K_0(\mathfrak{c}^{\mathrm{red}}(X_\Gamma))$ of $\lambda_0$ under $\mu_{X_\Gamma}^*$ (which does not lift to the unstable Higson corona $K_0(C(\partial_\eta X_\Gamma))$ because its componentwise ranks are unbounded).
    
    But on the other hand, the alternating-sign scalar projection $\tilde{p}_R \in C(\eta R)$ given by $\tilde{p}_R(m) \coloneqq 1$ for $m$ odd and $0$ for $m$ even pulls back to $\tilde{p} \coloneqq \pi^*(\tilde{p}_R) \in C(\eta X_\Gamma)$, defining a class $[\tilde{p}] \in K_0(C(\partial_\eta X_\Gamma))$ in the unstable Higson corona whose image
    \[
    	\lambda_{\mathrm{alt}} \coloneqq \mu_{X_\Gamma}^*([\tilde{p}]) = \pi^*(\mu_R^*([\tilde{p}_R]))
    \]
    does also admits an explicit extension $\varphi_{\lambda_{\mathrm{alt}}}^{\mathrm{expl}} \coloneqq \varphi_{\lambda_{\mathrm{alt}, R}}^R \circ \pi_*$ to $K_0(C^*_{\mathrm{ql}}(X_\Gamma))$ satisfying $\Lambda \circ \varphi_{\lambda_{\mathrm{alt}}}^{\mathrm{expl}} = \pm \tau_0$ everywhere.
\end{enumerate}
\end{thm}

\begin{proof}
a) By naturality of the $\varprojlim^1$-pairing under $\pi \colon X_\Gamma \to R$ (using $\pi_1^*(w_m^R) = w_m$) and \cref{prop:well_spaced_ray_emerson_meyer}.d), for every $x \in \KX_0(X_\Gamma)$ we have
\begin{equation*}
    \langle x, \lambda_0 \rangle_{\lim^1} = \langle \pi_*(x), \lambda_{0, R} \rangle_{\lim^1, R} = \Sigma_{0, R}\bigl(\mu_R(\pi_*(x))\bigr) = \Sigma_{0, R}\bigl(\pi_*(\mu_{X_\Gamma}(x))\bigr).
\end{equation*}
Applying $\delta$ and using \eqref{eq:explicit_extension_is_tau0} yields $\delta(\langle x, \lambda_0 \rangle_{\lim^1}) = \tau_0(\mu_{X_\Gamma}(x)) = \tau_{0,1}(x)$, while the non-uniqueness of the abstract extension outside $\im(\mu_{X_\Gamma})$ is immediate from \cref{rem:non_constructive_hom_extension}.

b) Since $\pi \colon X_\Gamma \to R$ preserves distances between distinct components, for any subsets $A, B \subseteq R$ with $d_R(A, B) > L$ we have $\dist_{X_\Gamma}(\pi^{-1}(A), \pi^{-1}(B)) > L$ and
\[
	\chi_A^R (U T U^*) \chi_B^R = U \chi_{\pi^{-1}(A)} T \chi_{\pi^{-1}(B)} U^*.
\]
Moreover, $\chi_{\{m\}}^R (U T U^*) = U_m (\chi_{X_m} T) U^*$ is compact whenever $T$ is locally compact (as $X_m$ is finite). Hence, $\Ad U$ maps $C^*_{\mathrm{ql}}(X_\Gamma)$ into $C^*_{\mathrm{ql}}(R) = C^*(R)$, and restricts to $C^*(X_\Gamma) \to C^*(R)$. Because $U Q_{m-1} U^* = Q_{m-1}^R$ and $U P_m U^* = P_m^R$ for all $m$, unitary invariance of the rank yields $\varphi_{\lambda_{0, R}}^R(\pi_*([p])) = \Sigma_0([p])$ and $\delta(\varphi_{\lambda_0}^{\mathrm{expl}}([p])) = \tau_0([p])$ for all $[p] \in K_0(C^*_{\mathrm{ql}}(X_\Gamma))$. By part a), $\varphi_{\lambda_0}^{\mathrm{expl}}$ extends $\langle \blank, \lambda_0 \rangle_{\lim^1}$ across $\mu_{X_\Gamma}$.

To see that $\tau_1$ does not factor through $\pi_*$, let $x_{\mathrm{pt}} \in \KX_0(X_\Gamma)$ be the class of a single point in each component $X_m$. Then
\[
	\pi_*(\mu_{X_\Gamma}(x_{\mathrm{pt}})) = \mu_R(\pi_*(x_{\mathrm{pt}})) = [1_R \otimes e_0] \in K_0(C^*(R)).
\]
On the other hand, on each $X_m$ the Kazhdan projection $p_0$ acts as a rank-one projection, so $U p_0 U^*$ is unitarily equivalent in $C^*(R)$ to $1_R \otimes e_0$, giving
\[
	\pi_*([p_0]) = [1_R \otimes e_0] = \pi_*(\mu_{X_\Gamma}(x_{\mathrm{pt}})).
\]
Hence $[p_0] - \mu_{X_\Gamma}(x_{\mathrm{pt}}) \in \ker(\pi_*)$, whereas
\[
	\tau_1([p_0] - \mu_{X_\Gamma}(x_{\mathrm{pt}})) = 0 - [(1, 1, 1, \dots)] = [(-1, -1, -1, \dots)] \neq 0.
\]

c) Naturality of $\mu^*$ under $\pi$ gives
\[
	\mu_{X_\Gamma}^*(\theta_0) = \pi^*(\mu_R^*(\theta_{0, R})) = \lambda_0.
\]
Every class in $K_0(C(\partial_\eta X_\Gamma))$ is represented by a difference of projections in $M_N(C(\partial_\eta X_\Gamma))$ for some finite $N$, whose componentwise rank sequence is bounded by $N$ and thus cannot agree with $(m)_{m \ge 1}$ modulo $\Z \cdot (1, 1, \dots) + \bigoplus_{m=1}^\infty \Z$; hence $\lambda_0$ does not lift to $K_0(C(\partial_\eta X_\Gamma))$. For $\tilde{p}_R \in C(\eta R)$, evaluating \eqref{eq:summation_by_parts_ray} on $r_m = \tilde{p}_R(m)$ gives $r_m - r_{m-1} = (-1)^{m+1}$ for $m \ge 3$, so
\[
	\varphi_{\lambda_{\mathrm{alt}, R}}^R([p]) = \pm \bigl[((-1)^m \Sigma_{0, R}([p])_m)_{m \ge 2}\bigr]
\]
on $K_0(C^*(R))$, and pulling back along $\pi_*$ gives $\Lambda \circ \varphi_{\lambda_{\mathrm{alt}}}^{\mathrm{expl}} = \pm \tau_0$ on $K_0(C^*_{\mathrm{ql}}(X_\Gamma))$.
\end{proof}

\begin{rem}[Ghost corona splitting for $X_\Gamma$]
\label{rem:higson_ghost_splitting}
The fiber-averaging transfer criterion of \cref{prop:corona_transfer_criterion} applies directly to the collapsing map $\pi \colon X_\Gamma \to R$ with fibers $F_m = X_m$: the constant-fiber projection $P = \bigoplus_{m=1}^\infty \lvert \xi_m \rangle\langle \xi_m \rvert$ is a norm limit of some finite-propagation contractions by Property~(T) of $\Gamma$, and since only finitely many distinct pairs $(m, m')$ satisfy $d_R(m, m') \le S$, hypothesis~b) of \cref{prop:corona_transfer_criterion} holds trivially. Thus we obtain dual ghost homomorphisms $\Phi = \Ad V \colon C^*(R) \to C^*(X_\Gamma)$ (mapping $[1_R \otimes e_0]$ to Higson's Kazhdan projection $[p_0]$ and satisfying $\pi_* \circ \Phi_* = \id_{K_0(C^*(R))}$) and $\Psi^* \colon \mathfrak{c}^{\mathrm{red}}(X_\Gamma) \to \mathfrak{c}^{\mathrm{red}}(R)$ satisfying $\Psi^* \circ \pi^* = \id_{\mathfrak{c}^{\mathrm{red}}(R)}$. Together with the \cref{prop:well_spaced_ray_emerson_meyer} and \cref{thm:tau0_from_lim1_pairing}.b), this reinforces that $\theta_0 = \pi^*(\theta_{0, R})$ is canonically tied to $\tau_0$ rather than $\tau_1$.
\end{rem}

\subsection{Structural obstructions to realizing \texorpdfstring{$\tau_0 - \tau_1$}{tau\_0 - tau\_1} via \texorpdfstring{$\varprojlim^1$}{lim1}-pairings}
\label{subsec:obstructions_box_spaces}

Because $\tau_0$ and $\tau_1$ agree on $\im(\mu_{X_\Gamma})$ but differ on $[p_0] \in K_0(C^*(X_\Gamma))$, it is natural to ask whether $\lambda_0 \in \KX^1(X_\Gamma)$ admits a \emph{second} distinct lift $\theta_1 \in K_0(\mathfrak{c}^{\mathrm{red}}(X_\Gamma))$ corresponding to $\tau_1$---which would provide a counterexample to rational injectivity of $\mu_{X_\Gamma}^*$---and whether the difference $\tau_0 - \tau_1$ (which vanishes on $\im(\mu_{X_\Gamma}) = \ker(\partial)$ and therefore factors through $\partial \colon K_0(C^*(X_\Gamma)) \to \SX_1(X_\Gamma)$) can be realized by the $\varprojlim^1$-pairing $\langle \blank, \blank \rangle_{\SX, \lim^1}$ of \cref{subsec:sx_lim1_pairing_and_compatibility} with an element of $\varprojlim_{n \in \N}^1 K_1(\overline{\mathfrak{c}}^{\mathrm{red}}(P_n(X_\Gamma))) \subseteq K_0(\overline{\mathfrak{c}}^{\mathrm{red}}(\cP_{X_\Gamma}))$.

The following theorem shows that, for \emph{any} box space of finite metric spaces, both of these mechanisms encounter fundamental structural obstructions.

\begin{thm}[No-go theorem for $\varprojlim^1$-detection on box spaces]
\label{thm:no_go_box_space_sx_pairing}
Let $X = \bigsqcup_{m=1}^\infty X_m$ be any coarse disjoint union of non-empty finite metric spaces of bounded geometry satisfying $\dist(X_m, X_{m'}) \to \infty$ as $m + m' \to \infty$ (for $m \neq m'$). Then for every $* \in \Z / 2\Z$:
\begin{enumerate}
    \item $\varprojlim_{n \in \N} K^*(P_n(X)) = 0$, and hence $\KX^*(X) = \varprojlim_{n \in \N}^1 K^{*+1}(P_n(X))$.
    \item In the coarse Emerson--Meyer exact sequence \eqref{eq:dual_higson_roe_seq}, the $\varprojlim^1$-subgroup of $K_*(\overline{\mathfrak{c}}^{\mathrm{red}}(\cP_X))$ maps to zero in $K_*(\mathfrak{c}^{\mathrm{red}}(X))$:
    \begin{equation}
    \label{eq:ker_pi_equals_lim1}
        \ker\Bigl(\pi_* \colon K_*(\overline{\mathfrak{c}}^{\mathrm{red}}(\cP_X)) \longrightarrow K_*(\mathfrak{c}^{\mathrm{red}}(X))\Bigr) = \im(\iota_*) = \varprojlim_{n \in \N}\nolimits^1 K_{*+1}\bigl(\overline{\mathfrak{c}}^{\mathrm{red}}(P_n(X))\bigr).
    \end{equation}
    Consequently, the kernel of the coarse co-assembly map is identified entirely with the $\varprojlim$-quotient of $K_*(\overline{\mathfrak{c}}^{\mathrm{red}}(\cP_X))$:
    \begin{equation}
    \label{eq:ker_coassembly_box}
        \ker\Bigl(\mu_X^* \colon K_*(\mathfrak{c}^{\mathrm{red}}(X)) \longrightarrow \KX^{*+1}(X)\Bigr) = \im(\pi_*) \cong \varprojlim_{n \in \N} K_*\bigl(\overline{\mathfrak{c}}^{\mathrm{red}}(P_n(X))\bigr).
    \end{equation}
    \item For every $a \in K_{*+1}(C^*(X))$ and every Rips scale $k_0 \in \N$, the structure group pairing
    \[
    	\langle \partial_{k_0}(a_{k_0}), \blank \rangle_{\SX, k_0} \colon K_*(\overline{\mathfrak{c}}^{\mathrm{red}}(P_{k_0}(X))) \to \Z
    \]
    vanishes identically. In particular, both the classical pairing $\langle \blank, \blank \rangle_{\SX}$ of \eqref{eq:sx_higson_pairing} and the $\varprojlim^1$-pairing $\langle \blank, \blank \rangle_{\SX, \lim^1}$ of \eqref{eq:sx_lim1_pairing_def} (for any choice of complement decomposition) vanish identically on $\im\bigl(\partial \colon K_{*+1}(C^*(X)) \to \SX_*(X)\bigr)$.
\end{enumerate}
\end{thm}

\begin{proof}
a) Let $(u_n)_{n \in \N} \in \varprojlim_{n \in \N} K^*(P_n(X))$, fix $n_0 \in \N$. Since $\dist(X_m, X_{m'}) \to \infty$, every connected component of $P_{n_0}(X)$ is a finite complex. As $K^*(P_{n_0}(X)) = K_*(C_0(P_{n_0}(X)))$ is compactly supported, $u_{n_0}$ is supported on a clopen union $K$ of finitely many connected components of $P_{n_0}(X)$ and vanishes on $P_{n_0}(X) \setminus K$. Choose $m \in \N$ large enough that $P_{n_0}(X_m)$ is a clopen component of $P_{n_0}(X)$ disjoint from $K$, and choose $n_1 \ge n_0$ larger than the diameter in $X$ of the finite vertex set of $K \sqcup P_{n_0}(X_m)$. Then $K \sqcup P_{n_0}(X_m)$ is contained in a single contractible full simplex $\Delta \subseteq P_{n_1}(X)$, so the restriction $u_{n_0}|_{K \sqcup P_{n_0}(X_m)}$ factors through $K^*(\Delta) \cong K^*(\pt)$. If $* = 1$, then $K^1(\Delta) = 0$ forces that $u_{n_0}|_K = 0$. If $* = 0$, then $u_{n_0}|_{K \sqcup P_{n_0}(X_m)} = c \cdot [1_{K \sqcup P_{n_0}(X_m)}]$ for some $c \in \Z$; because $u_{n_0}$ vanishes on $P_{n_0}(X_m)$, we must then have $c = 0$ and hence $u_{n_0}|_K = 0$. Thus $u_{n_0} = 0$ for all $n_0 \in \N$. The equality $\KX^*(X) = \varprojlim_{n \in \N}^1 K^{*+1}(P_n(X))$ follows from \eqref{eq:milnor_seq_coarse_k}.

b) Applying the naturality of Phillips's Milnor $\varprojlim^1$-sequence \cite[Theorem~3.2]{Phillips1989} to the short exact sequence of $\sigma$-$C^*$-algebras \eqref{eq:coassembly_ses} gives a commutative diagram with exact columns and exact middle row:
\begin{equation*}
\begin{tikzcd}[column sep=small]
    0 \arrow[d] & 0 \arrow[d] & 0 \arrow[d] \\
    \varprojlim_n\nolimits^1 K^{*+1}(P_n(X)) \arrow[r, "\iota_{\lim^1}"] \arrow[d, "\cong"'] & \varprojlim_n\nolimits^1 K_{*+1}(\overline{\mathfrak{c}}^{\mathrm{red}}(P_n(X))) \arrow[r] \arrow[d, hook] & \varprojlim_n\nolimits^1 K_{*+1}(\mathfrak{c}^{\mathrm{red}}(P_n(X))) = 0 \arrow[d] \\
    \KX^*(X) \arrow[r, "\iota_*"] \arrow[d] & K_*(\overline{\mathfrak{c}}^{\mathrm{red}}(\cP_X)) \arrow[r, "\pi_*"] \arrow[d, two heads] & K_*(\mathfrak{c}^{\mathrm{red}}(X)) \arrow[d, "\cong"] \\
    \varprojlim_n K^*(P_n(X)) = 0 \arrow[d] \arrow[r] & \varprojlim_n K_*(\overline{\mathfrak{c}}^{\mathrm{red}}(P_n(X))) \arrow[r, "\pi_{\lim}"] \arrow[d] & \varprojlim_n K_*(\mathfrak{c}^{\mathrm{red}}(P_n(X))) \arrow[d] \\
    0 & 0 & 0
\end{tikzcd}
\end{equation*}
Here the top-right group vanishes because $\mathfrak{c}^{\mathrm{red}}(P_n(X)) \cong \mathfrak{c}^{\mathrm{red}}(X)$ is a constant inverse system of isomorphisms, and the bottom-left group vanishes by the part a). Commutativity of the upper-right square shows
\[
	{\varprojlim_n}^1 K_{*+1}(\overline{\mathfrak{c}}^{\mathrm{red}}(P_n(X))) \subseteq \ker(\pi_*),
\]
while commutativity of the upper-left square together with $\varprojlim_n K^*(P_n(X)) = 0$ shows the inclusion
\[
	\im(\iota_*) \subseteq {\varprojlim_n}^1 K_{*+1}(\overline{\mathfrak{c}}^{\mathrm{red}}(P_n(X))).
\]
Since $\ker(\pi_*) = \im(\iota_*)$ by exactness, we obtain \eqref{eq:ker_pi_equals_lim1}. Dividing $K_*(\overline{\mathfrak{c}}^{\mathrm{red}}(\cP_X))$ by $\ker(\pi_*)$ identifies $\im(\pi_*) = \ker(\mu_X^*)$ isomorphically with $\varprojlim_n K_*(\overline{\mathfrak{c}}^{\mathrm{red}}(P_n(X)))$, yielding \eqref{eq:ker_coassembly_box}.

c) Let $a \in K_{*+1}(C^*(X))$ and $k_0 \in \N$, and let $a_{k_0} \in K_{*+1}(C^*(P_{k_0}(X)))$ correspond to $a$ under the coarse equivalence $X \hookrightarrow P_{k_0}(X)$. By the compatibility of the scale-$k_0$ pairings (\cref{thm:duality_pairing}.c), i.e., \cite[Lemma~3.10]{WulffZeidler2025}), for every $\bar{v} \in K_*(\overline{\mathfrak{c}}^{\mathrm{red}}(P_{k_0}(X)))$ we have
\begin{equation*}
    \bigl\langle \partial_{k_0}(a_{k_0}), \bar{v} \bigr\rangle_{\SX, k_0} = \pm \bigl\langle a_{k_0}, \pi_{k_0, *}(\bar{v}) \bigr\rangle_{C^*(P_{k_0}(X))} = \pm \bigl\langle a, y \bigr\rangle_{C^*(X)} = 0,
\end{equation*}
where $y \in K_*(\mathfrak{c}^{\mathrm{red}}(X))$ corresponds to $\pi_{k_0, *}(\bar{v})$ and the final equality with $0$ holds by the Emerson--Meyer's vanishing theorem on box spaces (\cref{prop:box_space_pairing_vanishes}). Since both $\langle \blank, \blank \rangle_{\SX}$ and $\langle \blank, \blank \rangle_{\SX, \lim^1}$ are built by evaluating $\langle \partial_{k_0}(a_{k_0}), \blank \rangle_{\SX, k_0}$ on elements of $K_*(\overline{\mathfrak{c}}^{\mathrm{red}}(P_{k_0}(X)))$, both pairings vanish identically on $\im(\partial)$.
\end{proof}

\subsection{Open questions for future research}
\label{subsec:open_problems_higson}

The combination of \cref{thm:tau0_from_lim1_pairing} and \cref{thm:no_go_box_space_sx_pairing} clarifies what succeeds and what remains open in dualizing Higson's surjectivity counterexample and extending it to the quasi-local setting:

\begin{enumerate}
    \item \emph{Rational injectivity of coarse co-assembly on $X_\Gamma$:} By \cref{thm:no_go_box_space_sx_pairing}.b), a second lift of $\lambda_0$ under $\mu_{X_\Gamma}^* \colon K_0(\mathfrak{c}^{\mathrm{red}}(X_\Gamma)) \to \KX^1(X_\Gamma)$ (and hence a counterexample to rational injectivity of $\mu_{X_\Gamma}^*$) cannot come from $\varprojlim_n^1 K_1(\overline{\mathfrak{c}}^{\mathrm{red}}(P_n(X_\Gamma)))$, and exists if and only~if
    \begin{equation*}
        \varprojlim_{n \in \N} K_0\bigl(\overline{\mathfrak{c}}^{\mathrm{red}}(P_n(X_\Gamma))\bigr) \neq 0
    \end{equation*}
    (rationally). An element $(\bar{z}_n)_{n \in \N}$ of this inverse limit must restrict to $0$ in $\widetilde{K}^0(P_n(X_m))$ on every individual finite component $X_m$ (since $P_n(X_m)$ becomes contractible inside $P_R(X_\Gamma)$ for $R \ge \diam(X_m)$). Determining whether $\varprojlim_{n \in \N} K_0(\overline{\mathfrak{c}}^{\mathrm{red}}(P_n(X_\Gamma)))$ contains non-trivial classes---i.e., sequences of almost-flat projections that are trivial on each finite component $P_n(X_m)$ yet fail to vanish uniformly with vanishing variation---remains open. Note also that by Property~(T) in Hilbert--Schmidt norm, the ghost retraction $\Psi^*$ of \cref{rem:higson_ghost_splitting} necessarily vanishes on any such element coming from the \emph{unstable} Higson compactification $C(\eta P_n(X_\Gamma))$.

    \item \emph{Extending $\tau_1$ and persistence of Higson's counterexample in $K_0(C^*_{\mathrm{ql}}(X_\Gamma))$:} By \cref{thm:tau0_from_lim1_pairing}.b), $\tau_0$ extends explicitly to $K_0(C^*_{\mathrm{ql}}(X_\Gamma))$ via the collapsing map $\pi \colon X_\Gamma \to R$, which immediately shows that the Kazhdan projection class $[p_0]$ remains non-zero in $K_0(C^*_{\mathrm{ql}}(X_\Gamma))$. However, $\tau_0([p_0]) = [(1, 1, 1, \dots)]$ coincides with $\tau_0(\mu_{X_\Gamma}(x_{\mathrm{pt}}))$, where $x_{\mathrm{pt}} \in \KX_0(X_\Gamma)$ is the class of a single point in each component $X_m$; thus $\tau_0$ alone does not rule out $[p_0] \in \im(\mu_{X_\Gamma, \mathrm{ql}} \colon \KX_0(X_\Gamma) \to K_0(C^*_{\mathrm{ql}}(X_\Gamma)))$.
On the other hand, Higson's definition of $\tau_1$ relies crucially on approximating operators in $C^*(X_\Gamma)$ by finite-propagation operators and lifting them to $C^*(\Gamma)$ via \cite[Lemma~5.4]{Higson1999}, a step that breaks down on $C^*_{\mathrm{ql}}(X_\Gamma) \setminus C^*(X_\Gamma)$ (which is non-empty by \cite[Theorem~A]{FuLiZhang2026}, since $X_\Gamma$ fails Property~A). Moreover, $\tau_1$ does not factor through $R$ (\cref{thm:tau0_from_lim1_pairing}.b)), and by \cref{thm:no_go_box_space_sx_pairing}.c), $\tau_0 - \tau_1$ cannot be reconstructed from the $\varprojlim^1$-pairing with the stable (or unstable) Higson compactification either. Since Li, Zhang, and Zhu \cite{LiZhangZhu2026} have recently shown that the inclusion of the \emph{uniform} Roe algebra into the uniform quasi-local algebra can fail to induce a surjection on $K_0$ for large-girth expanders, it remains an intriguing open question whether $\tau_1$ admits an extension to $K_0(C^*_{\mathrm{ql}}(X_\Gamma))$ and whether Higson's surjectivity counterexample $[p_0] \notin \im(\mu_{X_\Gamma})$ persists in $K_0(C^*_{\mathrm{ql}}(X_\Gamma))$.
\end{enumerate}

\printbibliography[heading=bibintoc]

\end{document}